%% file: main.tex
\documentclass{article}

\usepackage{geometry}
\input{config/others}
\input{config/math}
\input{config/code}

\input{config/cite}
\title{A Very Waisted Complex Hyperbolic Cylinder}

\author{
 Mengmeng Xu \\
  \small{\emph{School of Mathematical Sciences}} \\
  \small{\emph{Huaqiao University}} \\
  \small{\emph{362021 Quanzhou, China}} \\
  \small{\emph{email:}} \tt{mengmengxu@hqu.edu.cn}
\and 
 Yibo Zhang \\
  \small{\emph{School of Mathematics}} \\
  \small{\emph{Sun Yat-sen University}} \\
  \small{\emph{510275 Guangzhou, China}} \\
  \small{\emph{email:}} \tt{zhangyibo12342000@gmail.com}
}

\date{}

\begin{document}

%%%%%%%%%%%%%%%%%%%%%%%%%%%%%%%%%%%%%%%%%%%%%%%%%%%%%%%%%%%%%%%%%%%%%%%%%%%%%%

\maketitle

\centerline{\emph{This article is dedicated to Greg McShane in celebration of his 60th birthday.}}

\input{text/abstract}

\input{text/introduction}

\tableofcontents

\input{text/preliminary}

\input{text/spherocylinder}

\input{text/sphere_sphere}
\input{text/sphere_cylinder}

\input{text/cylinder_cylinder}
\input{text/triangle}

\sloppy
\printbibliography[
    heading=bibintoc,
    title={References}
]

\end{document}

%% file: config/others.tex
\usepackage{hyperref}
\usepackage{indentfirst}

\usepackage{graphicx,wrapfig,lipsum}
\usepackage{color}
\usepackage{transparent}
\usepackage{subcaption}

\usepackage{amsthm}
\usepackage{amssymb}
\usepackage{amsfonts}
\usepackage{amsmath}
\usepackage{mathtools}
\usepackage{enumitem}

\usepackage{multirow}

\usepackage{adjustbox}
\usepackage{url} % insert url via \url{}
\usepackage[T1]{fontenc}

\usepackage{float}

\usepackage{tikz} 
\usepackage{tikz-cd}
\usetikzlibrary{positioning}
\usetikzlibrary{arrows}

\usepackage{diagbox}

\usepackage{titlesec}
\titleformat{\subsection}[runin]
  {\normalfont\bfseries}
  {\thesubsection}
  {0.5em}
  {}
  [.]
\usepackage{titlesec}
\titleformat{\subsubsection}[runin]
  {\normalfont\bfseries}
  {\thesubsubsection}
  {0.5em}
  {}
  [.]
\allowdisplaybreaks

%% file: config/math.tex
\usepackage{mathrsfs}

\usepackage{stmaryrd}
\usepackage{old-arrows}

\usepackage{leftindex}

\usepackage{mathdots}

\DeclareFontFamily{U}{mathx}{}
\DeclareFontShape{U}{mathx}{m}{n}{<-> mathx10}{}
\DeclareSymbolFont{mathx}{U}{mathx}{m}{n}
\DeclareMathAccent{\widehat}{0}{mathx}{"70}
\DeclareMathAccent{\widecheck}{0}{mathx}{"71}

\newcommand{\C}{\mathbb{C}}
\newcommand{\R}{\mathbb{R}}
\newcommand{\Z}{\mathbb{Z}}

\newcommand{\Ball}{\mathbb{B}}
\newcommand{\Torus}{\mathbb{T}^2}
\newcommand{\Hyperbolic}{\mathbb{H}}

\newcommand{\RNum}[1]{\lowercase\expandafter{\romannumeral #1\relax}}
\newcommand{\URNum}[1]{\uppercase\expandafter{\romannumeral #1\relax}}

\theoremstyle{definition}
\newtheorem*{defx*}{Definition}
\newtheorem{definition}{Definition}[section]

\theoremstyle{plain}
\newtheorem{thmx}{Theorem}

\newtheorem{colx}[thmx]{Corollary}
\newtheorem{prox}[thmx]{Proposition}
\newtheorem{factx}[thmx]{Fact}

\newtheorem{theorem}[definition]{Theorem}
\newtheorem{lemma}[definition]{Lemma}
\newtheorem{corollary}[definition]{Corollary}

\newtheorem{proposition}[definition]{Proposition}

\newtheorem{claim}[definition]{Claim}

\theoremstyle{remark}
\newtheorem{remark}[definition]{Remark}

\DeclareMathOperator{\Real}{Re}
\DeclareMathOperator{\Image}{Im}
\renewcommand{\Re}{\Real}
\renewcommand{\Im}{\Image}
\DeclareMathOperator{\trace}{tr}

\DeclareMathOperator{\GL}{GL}
\DeclareMathOperator{\Unitary}{U}

\DeclareMathOperator{\PU}{PU}
\DeclareMathOperator{\SU}{SU}

\DeclareMathOperator{\Isom}{Isom}

\DeclareMathOperator{\Cyg}{Cyg}
\newcommand{\hc}{\Hyperbolic_\C^2}

\usepackage{calc}

\usepackage{accents}

\usepackage{amsmath}

\usepackage{stmaryrd}
\SetSymbolFont{stmry}{bold}{U}{stmry}{m}{n}

\renewcommand{\bf}{\boldsymbol}

\newcommand{\fp}{p}

%% file: config/code.tex
\usepackage{listings}

\usepackage{algorithm}
 \usepackage{algpseudocode}
 \usepackage{algorithmicx}
 \algdef{SE}[DOWHILE]{Do}{doWhile}{\algorithmicdo}[1]{\algorithmicwhile\ #1}%

\algrenewcommand\algorithmicrequire{\textbf{Input:}}
\algrenewcommand\algorithmicensure{\textbf{Output:}}


\NewDocumentCommand\vvec{mg}{\overrightarrow{#1}}

%% file: config/cite.tex
\usepackage[backend=biber,style=alphabetic,sorting=nyt,maxbibnames=10,maxalphanames=10,url=true,doi=false,giveninits=true,backref=true]{biblatex}

\renewbibmacro{in:}{}
\DeclareFieldFormat[article]{journaltitle}{\mkbibemph{#1}}

\DefineBibliographyStrings{english}{%
  backrefpage = {},%
  backrefpages = {}%
}

\renewbibmacro*{finentry}{\iflistundef{pageref}{}{}\finentry}
\renewbibmacro*{pageref}{%
  \iflistundef{pageref}
    {}
    {
      \setunit{\adddot\addspace}\printtext{%
        \ifnumgreater{\value{pageref}}{1}
          {\bibstring{backrefpages}\ppspace}
          {\bibstring{backrefpage}\ppspace}%
        \printlist[pageref][-\value{listtotal}]{pageref}\adddot
      }
    }
}

\usepackage{xurl}

%% file: text/abstract.tex
\begin{abstract}
Identifying an $\mathbb{R}$-circle in the boundary of the complex hyperbolic plane with $\mathbb{R}\sqcup\{\infty\}$, we study the union of all Cygan spheres centered at $x\in\mathbb{R}$ with radius $\sqrt{1+x^2}$.  
The lateral boundary of this union is contained in a surface that we call the \emph{complex hyperbolic cylinder}.
It is very waisted: its projection to $\mathbb{R}$ lies in $(-0.8,+0.8)$.
Using this cylinder as the geometric foundation of our method, we prove that a complex hyperbolic \((n,\infty,\infty)\)-triangle group \(\langle I_1,I_2,I_3\rangle\) is discrete and faithful, and that its Ford domain has the same cellular structure as in the \(\mathbb R\)-Fuchsian case, if and only if \(W_A\) is loxodromic and the isometric spheres \(I(W_B)\) and \(I(W_B^{-1})\) are disjoint, where \(W_A=I_1I_3I_2I_3\) and \(W_B=I_1I_2I_3\).
The Ford domain is required to be centred at the unique common fixed point of \(I_1\) and \(I_2\).
\end{abstract}

\iffalse
\begin{abstract}
Identifying the ideal boundary of a Lagrangian plane in the complex hyperbolic plane with the one-point compactification of the real line $\R$, we study the union of all Cygan spheres centered at $x \in \R$ with radius $\sqrt{1+x^2}$.
The boundary of this union is a surface we call the \emph{complex hyperbolic cylinder}. The cylinder is very waisted: its projection onto the $\R$-axis is contained in $[-1,1]$.
%It is also tangent to the Ford domain of $\langle f \rangle$ for each $n \ge 3$, where $f$ is a real elliptic isometry of order $n$ preserving the Lagrangian plane.
We show that the cylinder is disjoint from part of its image under a certain Heisenberg translation. Using this disjointness, we prove that a complex hyperbolic $(n, \infty, \infty)$-triangle group $\langle I_1, I_2, I_3 \rangle$ is discrete and faithful whenever $W_A$ is non-elliptic and the isometric spheres $I(W_B)$ and $I(W_B^{-1})$ do not intersect transversally, where $W_A \coloneqq I_1 I_3 I_2 I_3$ and $W_B \coloneqq I_1 I_2 I_3$.
%In particular, we prove Schwartz's conjecture for all \emph{type A} $(n, \infty, \infty)$-triangle groups except the $(9, \infty, \infty)$ case, which remains open.
\end{abstract}
\fi

%% file: text/introduction.tex
\section{Introduction}

The complex hyperbolic plane $\hc$ is, up to holomorphic isometry, the unique complete, simply connected Kähler manifold of complex dimension $2$ with constant holomorphic sectional curvature $-1$. It is biholomorphic to the open unit ball $\Ball^2 \subset \C^2$ and $d_{\hc}$ denotes the distance induced by its Kähler metric (see \cite{Goldman1999,parker-2003-NCHG,Parker-Platis-CHQF}). Its group of holomorphic isometries, denoted by $\Isom(\hc)$, is isomorphic to the \emph{projective unitary group} $\PU(2,1)$, defined as the quotient of $\mathrm{U}(2,1)$ by its centre. Here $\mathrm{U}(2,1)$ is the group of complex linear transformations preserving a Hermitian form of signature $(2,1)$.

The space $\hc$ has no totally geodesic submanifolds of real dimension $3$. The absence of geodesic hypersurfaces leaves the fundamental domain of a discrete group of isometries pathological, with no natural side-pairing or cell structure.

We investigate the Ford domain of a group of isometries $\Gamma \le \Isom(\hc)$. This domain, denoted by $D_{\Gamma}$, arises as the limit of Dirichlet domains of $\Gamma$ when the centre point approaches a boundary point $q_{\infty} \in \partial \hc$.
When the stabiliser of the centre point $q_{\infty}$ in $\Gamma$ is trivial, $D_{\Gamma}$ is indeed a fundamental domain for $\Gamma$.
Ford domains have been well studied in \cite[Section 9.3]{Goldman1999} and in \cite{PW2017}.

Let $\phi \in \Isom(\hc)$ be a regular elliptic isometry, i.e., one with a unique interior fixed point $\fp_{\phi} \in \hc$. In the unit ball model of the complex hyperbolic plane, $\phi$ is conjugate to an isometry represented by a diagonal matrix of the form $\operatorname{diag}\{e^{i \alpha}, e^{i \beta}, 1\}$. We call $\phi$ \emph{real elliptic} if $\beta = 2\pi - \alpha$.

A regular elliptic isometry $\phi$ is real if and only if there exists a Lagrangian plane $L$, which must contain $\fp_{\phi}$, such that $\phi(L)=L$. 
Moreover, for a fixed real elliptic $\phi$, the ideal boundaries (i.e., $\R$-circles) of all such Lagrangian planes are disjoint and their union is homeomorphic to a torus. We call this union the \emph{fixed torus} of $\phi$ and denote it by $\Torus_{\phi} \subset \partial \hc$. We further have $\Torus_{\phi} = \Torus_{\phi^k}$ for any positive integer $k$ unless $\phi^k$ is the identity or fails to be regular.

Suppose that $q_{\infty}$ belongs to the ideal boundary $\partial_{\infty} \overline{L}$ of some Lagrangian plane $L$.
Let $\phi$ be a torsion real elliptic isometry of order $n \ge 3$ that preserves $L$.
The Ford domain $D_{\langle \phi \rangle}$ is therefore bounded by the isometric spheres $I(\phi), I(\phi^2), \dots, I(\phi^{n-1})$.
By applying a suitable holomorphic isometry, the $\R$-circle $\partial_{\infty} \overline{L}$ is mapped to the one-point compactification of the real axis in the Heisenberg group $\mathcal{N}$.
Under this identification, after relabelling the nontrivial powers, \(I(\phi^k)\) becomes the Cygan sphere centred at \(-\cot(\pi k / n)\) with radius \(1 / \sin(\pi k / n)\).
We observe that, regardless of the order $n = \operatorname{ord}(\phi)$, any Cygan sphere that appears in this way is centred at some $x \in \R$ and has radius $\sqrt{1+x^2}$.

We thus arrive at the main object that appears within our study.

\subsection{Complex hyperbolic capsule and complex hyperbolic cylinder}

We identify $\overline{\hc} \coloneqq \hc \sqcup \partial \hc$ with $\mathcal{N} \times \R_{\ge 0} \sqcup \{q_{\infty}\}$, where $\mathcal{N}$ is the Heisenberg group.
Points in $\mathcal{N}$ are expressed as $[z, t] \in \C \times \R$ and correspond to all boundary points in $\partial \hc \setminus \{q_{\infty}\}$.
The real axis is given by the points $[x,0]$.
Points in $\overline{\hc} \setminus \{q_{\infty}\}$ are expressed as $[z,t,u] \in \mathcal{N} \times \R_{\ge 0} = \C \times \R \times \R_{\ge 0}$.

For $-\infty \le a < b \le +\infty$, we define the \emph{complex hyperbolic capsule} as the union of Cygan balls:
\[
\Omega_{[a,b]} \coloneqq \bigcup_{x \in [a,b]} B_{[x,0]}(\sqrt{1+x^2}).
\]
Here, the Cygan ball $B_{[x,0]}(\sqrt{1+x^2})$ centered at $[x,0]$ consists of all points in $\overline{\hc}$ whose extended Cygan distance from $[x,0]$ is at most $\sqrt{1+x^2}$.
Its boundary is the Cygan sphere $S_{[x,0]}(\sqrt{1+x^2})$.

\begin{figure}[t]
\centering
\includegraphics[width=\linewidth]{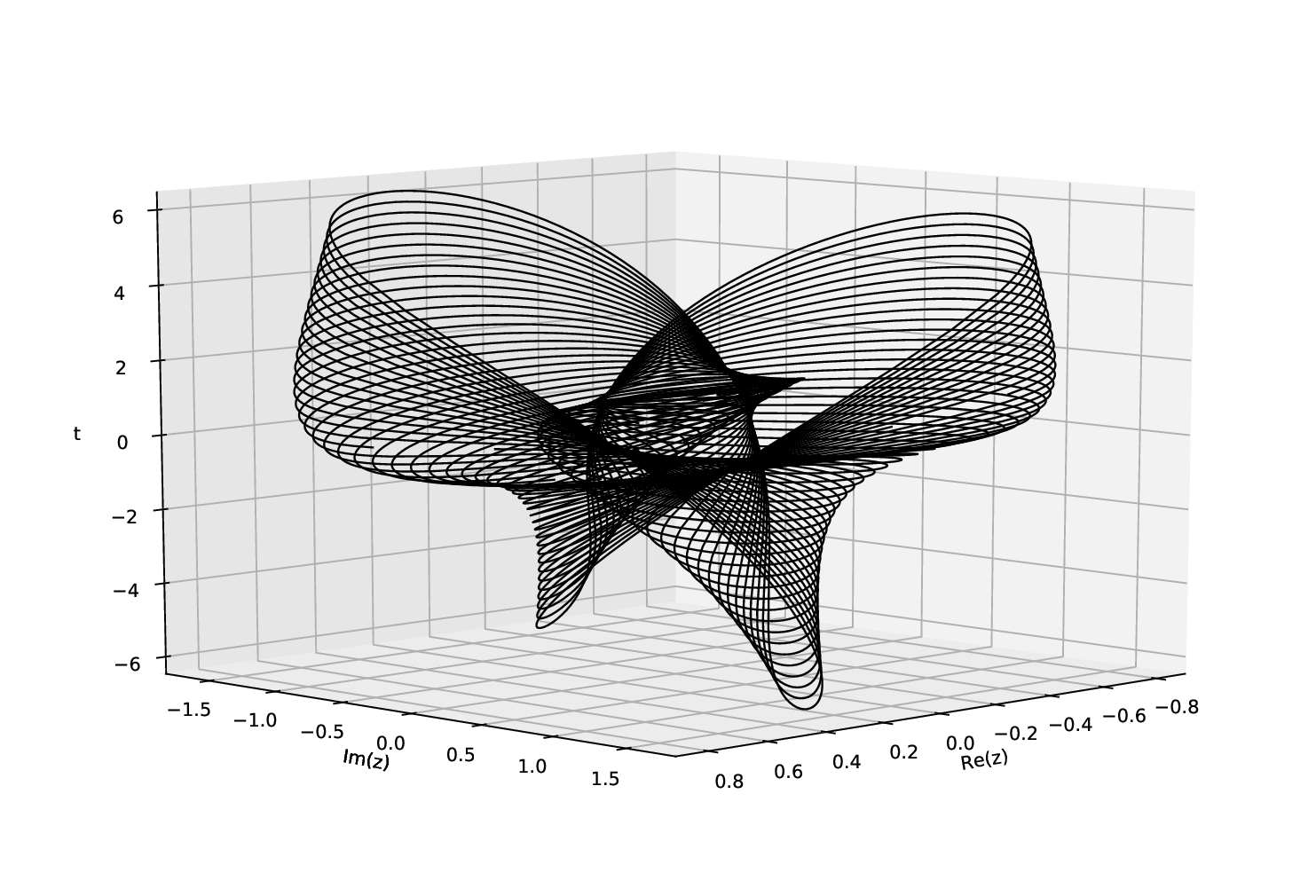}

\caption[]{%
The ideal boundary \(\partial_{\infty}\mathcal{X}_{(a,b)}\) of the complex hyperbolic cylinder, with \((a,b)=(-\cot(\pi/9),+\cot(\pi/9))\), depicted in the Heisenberg group \(\mathcal{N}\).
It consists of a collection of disjoint slices \(C_x\) for \(a<x<b\), each of which is an immersion of the circle. The figure shows \(50\) such slices, with \(x\) sampled uniformly in \((a,b)\).}

\label{figure::ideal_cylinder}
\end{figure}

We further define the \emph{complex hyperbolic cylinder} $\mathcal{X}_{(a,b)}$ as the set of points $q \in \overline{\hc} \setminus \{q_{\infty}\}$ for which there exists some $x \in (a, b)$ such that
\[
d_{\Cyg}(q, [x,0]) = \sqrt{1 + x^2}
\quad
\text{and}
\quad
\frac{d}{dx}\!\left(
\frac{d_{\Cyg}\left(q,[x,0]\right)^4}{(1+x^2)^2}
\right)
= 0.
\]
The cylinder $\mathcal{X}_{(a,b)}$ is a hypersurface that contains the lateral boundary of the capsule $\Omega_{[a,b]}$.
The ideal boundary \(\partial_{\infty} \mathcal{X}_{(a,b)}\) is an embedded copy of the Euclidean (open) cylinder in the Heisenberg group \(\mathcal{N}\) (see Figure \ref{figure::ideal_cylinder} and Proposition \ref{proposition::slices}).
The precise relationship between $\Omega_{[a,b]}$ and $\mathcal{X}_{(a,b)}$ is stated in the following proposition.

\begin{prox}
\label{prox::cylinder}
For any $-\infty \le a < b \le +\infty$, every boundary point $q \in \partial \Omega_{[a,b]}$ that lies on neither $S_{[a,0]}(\sqrt{1+a^2})$ nor $S_{[b,0]}(\sqrt{1+b^2})$
(i.e., every lateral boundary point)
must lie on the cylinder $\mathcal{X}_{(a,b)}$.
\end{prox}

As the following theorem shows, the complex hyperbolic cylinder is, in a sense, very waisted.

\begin{thmx}
\label{thmx::boundedness}
For all \(-\infty \le a < b \le +\infty\), every ideal boundary point  
\(
q=[X+iY,T]\in \partial_\infty \mathcal{X}_{(a,b)}
\)
of the complex hyperbolic cylinder satisfies the following sharp bounds:
\[
|X|\le \sqrt{\dfrac{14\sqrt{7}-20}{27}}<\dfrac{4}{5},\qquad |Y|<\sqrt{3},\qquad \left|Y+\frac{XT}{2}\right|\le 1.
\]
\end{thmx}

\subsection{Heisenberg translations arising from triangle groups}

The study of real elliptic isometries is motivated by a series of works on complex hyperbolic triangle groups (cf. \cite{GP1992,Schwartz2002,PW2017}).
Recall that a complex hyperbolic $(n,\infty,\infty)$-triangle group for $n \ge 3$ is the image of a representation $\rho: T_{n,\infty,\infty} \rightarrow \PU(2,1)$, where
\[
T_{n,\infty,\infty} = \langle \sigma_1,\sigma_2,\sigma_3 \mid
\sigma_1^2 = \sigma_2^2 = \sigma_3^2 = (\sigma_2 \sigma_3)^n = 1\rangle
\]
is the abstract triangle group of type $(n, \infty, \infty)$.
We require $\rho$ to send each $\sigma_i$ to a complex reflection $I_i$ about a complex geodesic $C_i$.
We further require that $C_2$ and $C_3$ meet at angle $\pi/n$, while $C_3$ and $C_1$, as well as $C_1$ and $C_2$, meet at angle $0$.

Set $A \coloneqq I_1 I_2$, $B \coloneqq I_2 I_3$, $W_A \coloneqq I_1 I_3 I_2 I_3$ and $W_B \coloneqq I_1 I_2 I_3$.

By \cite[Proposition~1]{Anna2005}, the space of all complex hyperbolic $(n,\infty,\infty)$-triangle groups up to holomorphic isometry is parameterized by the \emph{angular invariant} $\mathcal{A} \in [0, 2\pi)$.  
Moreover, the groups corresponding to $\mathcal{A}$ and $2\pi - \mathcal{A}$ are conjugate via an anti-holomorphic isometry.  
The $\mathbb{R}$-Fuchsian representation occurs at $\mathcal{A} = \pi$.  
We restrict our attention to $\mathcal{A} \in (0, \pi]$.

Set $\mathcal{A}_0 = \pi / n$.
The isometry $B = I_2 I_3$ is a real elliptic isometry (see \cite[Proposition 4]{PW2013}).
For $\mathcal{A} \in (0, \pi]$, there exists a representative $\rho_{\mathcal{A}}(T_{n,\infty,\infty}) = \langle I_1, I_2, I_3 \rangle$ such that the isometric sphere of $A^k B^j A^{-k}$ is
\[
I_{j,k} \coloneqq I(A^k B^j A^{-k}) = T_{\mathcal{A}_0}(k, \mathcal{A}) \bigl( S_{[-\cot(\pi j / n), 0]}(1 / \sin(\pi j / n)) \bigr),
\]
where $T_{\mathcal{A}_0}(k, \mathcal{A}) = T(k, \mathcal{A}) = T_{[u+iv,0]}$ denotes the Heisenberg translation by $[u+iv,0]$ with
\[
u = \frac{-2k}{\sin \mathcal{A}_0} (\cos \mathcal{A}_0 - \cos \mathcal{A}),
\qquad
v = \frac{-2k}{\sin \mathcal{A}_0} \sin \mathcal{A}
\]
(see Corollary \ref{corollary::nice_representation}).
We observe that the spheres $I_{1,0}$ and $I_{n-1,0}$ are precisely the top and bottom boundary spheres of the capsule $\Omega_{[-\cot \mathcal{A}_0, +\cot \mathcal{A}_0]}$.
We prove the following theorem:

\begin{thmx}
\label{thmx::kick_a_leg}
For \(\mathcal{A}_0 \in (0, \pi/3]\), \(\mathcal{A} \in (\mathcal{A}_0, \pi]\) and \(k \in \Z \setminus \{0\}\), the ideal boundaries of the infinite cylinder \(\mathcal{X}_{(-\infty,+\infty)}\) and of the image of
\(\mathcal{X}_{(-\cot \mathcal{A}_0,+\cot \mathcal{A}_0)}\) under \(T_{\mathcal{A}_0}(k, \mathcal{A})\) are disjoint, i.e.,
\[
\partial_{\infty} \mathcal{X}_{(-\infty,+\infty)}
\cap T_{\mathcal{A}_0}(k,\mathcal{A})\left(
\partial_{\infty} \mathcal{X}_{(-\cot \mathcal{A}_0,+\cot \mathcal{A}_0)}
\right) = \emptyset.
\]
In the limiting case \(\mathcal{A} = \mathcal{A}_0\) and \(|k| = 1\), these ideal boundaries are tangent along an open interval of the ideal boundary.
\end{thmx}

\begin{remark}
The ideal boundaries of the infinite cylinder and of its image under \(T_{\mathcal{A}_0}(k,\mathcal{A})\) may intersect for some \(\mathcal{A}\in(\mathcal{A}_0,\pi]\).
\end{remark}

\subsection{Discrete and faithful complex hyperbolic triangle groups}

Fix $\mathcal{A}_0 = \pi/n \in (0, \pi/3]$.
For every \(k\in\mathbb Z\), since \(A^k B A^{-k}\) is a real elliptic isometry, the isometric spheres \(I_{1,k}, I_{2,k}, \ldots, I_{n-1,k}\) have a stable intersection pattern, described in \cite[Theorem B]{XZ2026}, which is independent of \(k\) and of the choice of \(\mathcal{A}\).
Moreover, for every \(k\in\mathbb Z\), the isometric spheres \(I_{1,k}\) and \(I_{n-1,k+1}\) have exactly one intersection point. This point lies on the ideal boundary, where the spheres are tangent (see Corollary~\ref{corollary::top-bottom-tangency}).

Suppose that \(I_{j,k}\) and \(I_{j',k'}\) are disjoint for all \(j,j'\) and all \(k<k'\), except when \((k',j',j)=(k+1,n-1,1)\).
By the argument in \cite[Proposition~5.2]{XZ2026}, we can apply the Poincaré polyhedron theorem (cf.\ \cite[Theorem~5.1]{PW2017}) to conclude that the complex hyperbolic triangle group \(\rho_{\mathcal A}(T_{n,\infty,\infty})=\langle I_1,I_2,I_3\rangle\) is discrete and faithful.
Moreover, the Ford domain \(D_{\langle A, B\rangle}\) of the even subgroup \(\langle A, B \rangle = \langle I_1 I_2, I_2 I_3\rangle\le \langle I_1,I_2,I_3\rangle\) is bounded by all the spheres \(I_{j,k}\).

We first present the following fact, which will be proved together with the main theorem.

\begin{factx}
\label{factx::cell-st-RFuchsian}
For \(n\ge 3\) and \(\mathcal A=\pi\), the isometric spheres \(I_{j,k}\) and \(I_{j',k'}\) are disjoint for all \(j,j'\) and all \(k<k'\), except when \((k',j',j)=(k+1,n-1,1)\).
\end{factx}

This fact describes the cellular structure of the Ford domain \(D_{\langle A,B\rangle}\) in the \(\mathbb R\)-Fuchsian case. For \(\mathcal A\in(0,\pi)\), we say that the Ford domain \(D_{\langle A,B\rangle}\) is \emph{the same} as in the \(\mathbb R\)-Fuchsian case if and only if the spheres \(I_{j,k}\) have the same intersection pattern as that described in Fact~\ref{factx::cell-st-RFuchsian}. Moreover, for any \(\mathcal A\in(0,\pi)\), the representations \(\rho_{\mathcal A'}\) with \(\mathcal A'\in[\mathcal A,\pi]\) describe a continuous deformation from the \(\mathbb R\)-Fuchsian triangle group to the complex hyperbolic triangle group of angular invariant \(\mathcal A\). We further say that the Ford domain \(D_{\langle A,B\rangle}\) is \emph{isotopic} to that in the \(\mathbb R\)-Fuchsian case if and only if, for every \(\mathcal A'\in[\mathcal A,\pi]\), the spheres \(I_{j,k}\) have the same intersection pattern as that described in Fact~\ref{factx::cell-st-RFuchsian}.

\iffalse
We summarize this characterization in the following proposition.

\begin{prox}[Proposition 5.2 in \cite{XZ2026}]
\label{prox::triangle_group}
For \(n \ge 3\) and \(\mathcal{A} \in (0,\pi]\), the following are equivalent:
\begin{enumerate}[label=(\arabic*)]
\item For all \(j,j'\) and all \(k<k'\), the isometric spheres \(I_{j,k}\) and \(I_{j',k'}\) are either disjoint or tangent at a single ideal point, with tangency occurring precisely when \((k',j',j)=(k+1,n-1,1)\).

\item The group \(\langle I_1,I_2,I_3\rangle\) is discrete and faithful; moreover, the Ford domain \(D_{\langle I_1 I_2,I_2 I_3\rangle}\) has the same cellular structure as in the \(\mathbb{R}\)-Fuchsian case.
\end{enumerate}
\end{prox}
\fi

For every \(k \in \mathbb{Z}\), the spheres \(I_{1,k},\ldots,I_{n-1,k}\) are contained in the complex hyperbolic capsule
\(T(k, \mathcal{A}) \bigl( \Omega_{[-\cot \mathcal{A}_0, +\cot \mathcal{A}_0]} \bigr)\).
Recall that the spheres \(I_{j,k}\) and \(I_{j',k'}\) are disjoint (or tangent at a single point) if and only if their ideal boundaries \(\partial_{\infty} I_{j,k}\) and \(\partial_{\infty} I_{j',k'}\) are disjoint (or tangent at a single point); see Proposition \ref{proposition::tangency_of_two_cygan_spheres}.
Consequently, the capsule \(\Omega_{[-\cot \mathcal{A}_0, +\cot \mathcal{A}_0]}\) and its image under \(T(k, \mathcal{A})\) are disjoint (or tangent at a single point) if and only if their ideal boundaries are.
For convenience, we set
\[
\mathcal{X} \coloneqq
\partial_{\infty} \mathcal{X}_{(-\cot \mathcal{A}_0,+\cot\mathcal{A}_0)},
\quad
S_{\sigma} \coloneqq
\partial_{\infty} S_{[\sigma \cot\mathcal{A}_0,0]}\left(
\dfrac{1}{\sin \mathcal{A}_0}
\right)
\quad
\text{for $\sigma = \pm 1$}.
\]
Using Proposition \ref{prox::cylinder}, to describe the intersection pattern between
\(\partial_{\infty} \Omega_{[-\cot \mathcal{A}_0,+\cot \mathcal{A}_0]}\) and its image, we introduce the benchmarks
\(\mathcal{A}^{\mathcal{X}}\), \(\mathcal{A}^{\sigma}\), \(\mathcal{A}^{\times}\) and \(\mathcal{A}^{\dagger, \sigma}\),
with \(\sigma = \pm 1\), defined as the minimum angles in \((0, \pi]\) satisfying the following conditions:
\begin{itemize}[label=-]
\item \(\mathcal{X} \cap T(k,\mathcal{A})(\mathcal{X}) = \emptyset\)
for \(k \in \mathbb{Z} \setminus \{0\}\) and \(\mathcal{A} \in (\mathcal{A}^{\mathcal{X}}, \pi]\).

\item \(S_{\sigma} \cap T(k,\mathcal{A})(S_{\sigma})
= \emptyset\)
for \(k \in \mathbb{Z} \setminus \{0\}\) and \(\mathcal{A} \in (\mathcal{A}^{\sigma}, \pi]\).

\item \(
S_{-} \cap
T(k,\mathcal{A})(S_{+})
= \emptyset
\)
for \(k \in \mathbb{Z} \setminus \{0,1\}\) and \(\mathcal{A} \in (\mathcal{A}^{\times}, \pi]\).

\item \(
\mathcal{X}
\cap
T(k,\mathcal{A})(S_{\sigma})
= \emptyset
\)
for \(k \in \mathbb{Z} \setminus \{0\}\) and \(\mathcal{A} \in (\mathcal{A}^{\dagger,\sigma}, \pi]\).
\end{itemize}

We thus arrive at the main theorem of this article. Its proof follows.

\begin{thmx}
\label{thmx::triangle}
For \(n\ge 3\) and \(\mathcal A\in(0,\pi]\), the following statements are equivalent:
\begin{enumerate}[label=(\arabic*)]
\item The cellular structure of the Ford domain \(D_{\langle A,B\rangle}\) is the same as that of the \(\mathbb R\)-Fuchsian case.
\item The isometry \(W_A\) is loxodromic, and the isometric spheres \(I(W_B)\) and \(I(W_B^{-1})\) are disjoint.
\end{enumerate}
\end{thmx}

\begin{remark}
By \cite[Proposition 5.2]{XZ2026}, under the statements in Theorem~\ref{thmx::triangle}, the complex hyperbolic triangle group \(\langle I_1,I_2,I_3\rangle\) is discrete and faithful.
\end{remark}

\begin{proof}[Proof of Theorem~\ref{thmx::triangle} and Fact~\ref{factx::cell-st-RFuchsian}]
The benchmarks provide the sufficient condition
\[
\max\left\{
\mathcal A^{\mathcal X},
\mathcal A^{\pm1},
\mathcal A^{\times},
\mathcal A^{\dagger,\pm1}
\right\}<\mathcal A
\]
for the cellular structure of \(D_{\langle A,B\rangle}\) to be isotopic to that in the \(\mathbb R\)-Fuchsian case; hence \(D_{\langle A,B\rangle}\) has the same cellular structure as in the \(\mathbb R\)-Fuchsian case, as described in (1).

By the trace formula (cf.\ \cite[Theorem 6.2.4]{Goldman1999}), the isometry \(W_A\) is loxodromic if and only if \(\mathcal A>\mathcal A_0\) (cf.\ Subsection~\ref{subsection::type_change}). Meanwhile, by Corollary~\ref{corollary::A_sigma}, we require \(\mathcal A>\mathcal A^{+1}\), which equals \(\mathcal A^{-1}\), in order to avoid undesired intersections between the spheres. Thus we obtain the necessary condition
\[
\max\{\mathcal A^{+},\mathcal A^{-},\mathcal A^{\times}\}<\mathcal A
\]
for (1).

We have
\[
\mathcal A^{\times}=\mathcal A_0
\quad\text{(Corollary~\ref{corollary::A_times})},
\]
\[
\mathcal A^{+1}=\mathcal A^{-1}<\pi
\quad\text{(Corollary~\ref{corollary::A_sigma})},
\]
\[
\mathcal A^{\dagger,\sigma}
\le \max\{\mathcal A_0,\mathcal A^{\pm1}\}
\quad\text{for }\sigma=\pm1
\quad\text{(Corollary~\ref{corollary::A_dagger})},
\]
and
\[
\mathcal A^{\mathcal X}=\mathcal A_0
\quad\text{(Theorem~\ref{thmx::kick_a_leg})}.
\]
Therefore, the sufficient condition coincides with the necessary condition.

This necessary and sufficient condition, now written as
\[
\max\{\mathcal A_0,\mathcal A^{\pm}\}<\mathcal A,
\]
is furthermore equivalent to \(W_A\) being loxodromic and the isometric spheres \(I(W_B)\) and \(I(W_B^{-1})\) being disjoint. Recall that \(W_A\) is loxodromic if and only if \(I(W_A)\) and \(I(W_A^{-1})\) are disjoint, but the analogous statement for \(W_B\) is not true. Since \(\max\{\mathcal A_0,\mathcal A^{\pm1}\}<\pi\), we have also proved Fact~\ref{factx::cell-st-RFuchsian}.
\end{proof}

\begin{remark}
As a critical step in the above proof, Corollary \ref{corollary::A_dagger} analyzes the intersection pattern between the cylinder and a Cygan sphere. This reduces to verifying an inequality involving two real variables (see Lemma \ref{lemma::fct2variables-20261012}). A purely analytic proof of this inequality over the full admissible parameter domain remains elusive. We therefore combine analytic estimates near the boundary with a rigorous computer-assisted verification on the remaining compact region.
\end{remark}

The isometric spheres $I(W_B)$ and $I(W_B^{-1})$ may intersect even when $W_B$ is loxodromic.
A conjectural description of all discrete, faithful complex hyperbolic triangle groups was proposed by Richard Schwartz.
He conjectured \cite[Conjecture~5.1]{Schwartz2002} that $\langle I_1, I_2, I_3 \rangle$ is discrete and faithful if and only if both $W_A$ and $W_B$ are non‑elliptic. We confirm this conjecture for  the first several $(n, \infty, \infty)$-triangle groups.

\begin{colx}
\label{colx::triangle_groups_(8,inf,inf)}
For $n \in \{3, 4, \ldots, 8\}$, a complex hyperbolic $(n, \infty, \infty)$-triangle group $\langle I_1, I_2, I_3 \rangle$ is discrete and faithful if and only if $W_A = I_1 I_3 I_2 I_3$ is non‑elliptic.
\end{colx}

Very recently, Gongopadhyay and Pratoussevitch \cite{Gongopadhyay-Pratoussevitch-2026} presented a proof of Schwartz’s conjecture for all $(n,\infty,\infty)$-triangle groups.

\subsection*{Outline}

Section~\ref{section::preliminary} introduces the complex hyperbolic space $\hc$, the Cygan metric and isometric spheres. Section~\ref{section::capsule} constructs the complex hyperbolic capsule and the complex hyperbolic cylinder, together with a parameterisation of their ideal boundaries. The proof of Theorem~\ref{thmx::boundedness} then follows. We carefully describe the technical difficulty arising in later arguments in Subsection~\ref{subsection::docking}, which we call the \emph{docking} of complex hyperbolic capsules. Sections~\ref{section::sphere_sphere}, \ref{section::sphere_cylinder} and \ref{section::cylinder_cylinder} address the docking problems in three different cases, corresponding to the benchmarks $\mathcal A^{\pm 1}$ and $\mathcal A^{\times}$, the benchmarks $\mathcal A^{\dagger,\pm 1}$ and the benchmark $\mathcal A^{\mathcal X}$, respectively.
Section~\ref{section::triangle} investigates complex hyperbolic $(n,\infty,\infty)$-triangle groups and provides Corollary~\ref{colx::triangle_groups_(8,inf,inf)}.

\subsection*{Acknowledgments}

The first author is supported by the Research Start-up Fund of Huaqiao University (605-50Y25017).

\subsection*{AI Statement}

AI tools were used to assist with symbolic computation, code development, mathematical and bibliographic verification, and language refinement. The authors take full responsibility for the accuracy of the results, analysis, and final text.

%% file: text/preliminary.tex
\section{Geometric preliminaries}
\label{section::preliminary}

\input{text/preliminary/siegel}

\input{text/preliminary/heisenberg}

\input{text/preliminary/isometric_spheres}

%% file: text/preliminary/siegel.tex
\subsection{Siegel domain model of the complex hyperbolic plane}

Let $\mathbb{C}^{2,1}$ denote $\mathbb{C}^3$ equipped with the non-degenerate, indefinite Hermitian form $\langle z, w\rangle \coloneqq w^* H z$ of signature $(2,1)$, where
\[
H = \begin{pmatrix}
 & & 1 \\
 & 1 & \\
 1 & &
\end{pmatrix}.
\]
Points $\bf{p} \in \mathbb{C}^{2,1} \setminus \{0\}$ with $\langle \bf{p}, \bf{p} \rangle < 0$, $\langle \bf{p}, \bf{p} \rangle=0$ and $\langle \bf{p}, \bf{p} \rangle>0$ form the negative cone $V^-$, the null cone $V^0$ and the positive cone $V^+$, respectively. 
Thus $\mathbb{C}^{2,1} \setminus \{0\} = V^- \sqcup V^0 \sqcup V^+$.
We identify the complex hyperbolic space $\hc$ with $\mathbb{P}(V^-)$, which is the \emph{Siegel domain model} of the complex hyperbolic plane. Here $\mathbb{P}: \mathbb{C}^3 \to \mathbb{C}\mathbb{P}^2$ denotes projectivization.
The ideal boundary $\partial \hc$ is identified with $\mathbb{P}(V^0)$.
For $U \subset \overline{\hc} \coloneqq \hc \sqcup \partial \hc$, let $\overline{U}$ be its closure in $\overline{\hc}$ and define its \emph{ideal boundary} by $\partial_{\infty} U \coloneqq U \cap \partial \hc$.
We adopt the convention that a vector $\bf{p} = (z_1,z_2,z_3)^t \in \mathbb{C}^3$ is a lift of $p = [z_1,z_2,z_3]^t \in \mathbb{C}\mathbb{P}^2$.

Every point in $\hc$ can be written as $[z_1, z_2, 1]^t$ with $2\,\Re(z_1) + |z_2|^2 < 0$. The boundary $\partial \hc$ consists of points $[z_1,z_2,1]^t$ satisfying $2\,\Re(z_1) + |z_2|^2 = 0$, together with the exceptional point $q_{\infty} = [1,0,0]^t$.
We call $\bf{p} = (z_1,z_2,1)^t$ the \emph{standard lift} of $p = [z_1,z_2,1]^t$ and the standard lift of $q_{\infty}$ is $\bf{q}_{\infty} = (1,0,0)^t$.

The complex hyperbolic distance $d_{\hc}$ comes from the Bergman metric and is given by
\[
\cosh^2\!\left(\frac{d_{\hc}(p, q)}{2}\right)
= \frac{\langle \bf{p}, \bf{q}\rangle \langle \bf{q}, \bf{p}\rangle}{\langle \bf{p}, \bf{p}\rangle \langle \bf{q}, \bf{q}\rangle}.
\]
Every isometry of $(\hc, d_{\hc})$ is either holomorphic or anti‑holomorphic (cf.\ \cite[Theorem~3.5]{parker-2003-NCHG}).
Consider the
unitary group $\Unitary(2,1) \coloneqq \{A \in \GL(3,\C) \mid A^* H A = H\}$.
The full group of holomorphic isometries is the projective unitary group $\mathrm{Isom}(\hc) = \mathrm{PU}(2,1) = \Unitary(2,1) / \Unitary(1)$.
Alternatively, consider the
special unitary group $\SU(2,1) \coloneqq \{A \in \GL(3,\C) \mid A^* H A = H,\ \det(A) = 1\}$.
Then, the full group of holomorphic isometries is $\PU(2,1) = \SU(2,1)/\{I, \omega I, \omega^2 I\}$, where $\omega$ is a primitive cube root of unity.
We write $(\cdots)$ for a matrix in $\Unitary(2,1)$ or $\SU(2,1)$.
We write $[\cdots]$ for its projective class in $\mathrm{PU}(2,1)$.
Every anti‑holomorphic isometry is a composition of an element of $\mathrm{PU}(2,1)$ with complex conjugation.

Elements of $\mathrm{PU}(2,1)$ are classified as \emph{loxodromic} (fixing exactly two points on $\partial \hc$), \emph{parabolic} (fixing exactly one point on $\partial \hc$), or \emph{elliptic} (fixing at least one point in $\hc$).
Each elliptic isometry is conjugate to an element of the form $E_{\alpha,\beta}$ with $\alpha,\beta \in [0,2\pi]$, where
\begin{equation*}
E_{\alpha,\beta} = \dfrac{1}{2}
\left[
\begin{array}{ccc}
e^{i (2\alpha-\beta) / 3} + e^{-i (\alpha+\beta) / 3}
& 0 &
e^{i (2\alpha-\beta) / 3} - e^{-i (\alpha+\beta) / 3}
\\
0 & 2 e^{i (2\beta - \alpha) / 3} & 0 \\
e^{i (2\alpha-\beta) / 3} - e^{-i (\alpha+\beta) / 3}
& 0 &
e^{i (2\alpha-\beta) / 3} + e^{-i (\alpha+\beta) / 3}
\\
\end{array}
\right].
\end{equation*}
The fixed point of every $E_{\alpha,\beta}$ is $\fp_E = [-1,0,1]^t$.
An elliptic isometry is called \emph{regular} if and only if it is conjugate to $E_{\alpha,\beta}$ with $0 < \alpha \neq \beta < 2\pi$. It is called \emph{real elliptic} if $\beta = 2\pi - \alpha$.
Using the function $f(z) = |z|^4 - 8\,\Re(z^3) + 18|z|^2 - 27$, a matrix $A \in \mathrm{SU}(2,1)$ represents a loxodromic isometry if and only if $f(\operatorname{tr}(A)) > 0$;
it represents a regular elliptic isometry if and only if $f(\operatorname{tr}(A)) < 0$ (cf.\ \cite[Theorem~6.2.4]{Goldman1999}).

%% file: text/preliminary/heisenberg.tex
\subsection{Heisenberg group and Cygan metric}

The Heisenberg group $\mathcal{N}$ is the nilpotent Lie group with underlying space $\C \times \R$ equipped with the group law
\[
[z,t] \cdot [z',t']
=
[z+z', t+t'+2 \Im(z \overline{z'})]
\]
for $[z,t], [z',t'] \in \C \times \R$.
We identify the closure $\overline{\hc}$ with $\mathcal{N} \times \R_{\ge 0} \sqcup \{q_{\infty}\}$ as follows.
The point $q = [z,t,u] \in \mathcal{N} \times \R_{\ge 0}$ is the point in $\overline{\hc}$ with standard lift $\bf{q} = \left( (-|z|^2-u+it)/2, z, 1 \right)$.
The coordinates $[z,t,u]$ are called the \emph{horospherical coordinates} of $\overline{\hc}$.
The point $[z,t,u]$ lies on $\partial \hc$ if and only if $u = 0$, in which case we also denote it by $[z,t]$.

The stabilizer of $q_{\infty}$ in $\PU(2,1)$ is generated by Heisenberg translations $T_{[z,t]}$, Heisenberg rotations $R_{\theta}$ and Heisenberg dilations $D_{\lambda}$,
with $[z,t] \in \mathcal{N}$, $\theta \in [0, 2\pi)$ and $\lambda>0$.
They are given by the following actions on $\mathcal{N} \times \R_{\ge 0}$:
\begin{align*}
T_{[z,t]}: &
[\zeta, \nu, u] \mapsto
([z,t] \cdot [\zeta, \nu], u) =
[z+\zeta, t+\nu+2 \Im(z \bar{\zeta}), u], 
\\
R_{\theta}: &
[\zeta,\nu,u] \mapsto [e^{i\theta}\zeta, \nu, u],
\\
D_{\lambda}: &
[\zeta,\nu,u] \mapsto
[\lambda \zeta,\lambda^2 \nu,\lambda^2 u].
\end{align*}
We also consider the complex conjugation $j$, which is an anti‑holomorphic isometry sending $[z,t,u]$ to $[\overline{z}, -t, u]$.

The Heisenberg group $\mathcal{N}$ and the space $\mathcal{N} \times \R_{\ge 0}$ are equipped with another metric, known as the (extended) \emph{Cygan metric} $d_{\Cyg}$ (cf.\ \cite[Section~4.2]{Parker-1992-Shimizu}).
The (extended) Cygan distance between $p = [z,t,u]$ and $q = [z',t',u']$ is given by
\[
d_{\Cyg}(p,q) =
\bigl|
|z-z'|^2
+ |u-u'|
- i \,
\bigl( t - t' + 2 \Im(z \overline{z'}) \bigr)
\bigr|^{1/2}.
\]
In particular, if $u u' = 0$, then $d_{\Cyg}(p,q) = \left| 2 \langle \mathbf{p}, \mathbf{q} \rangle \right|^{1/2}$.

A Cygan sphere in $\overline{\hc}$ centered at $[z_0, t_0] \in \mathcal{N}$ with radius $r > 0$ is defined as the set of points in $\mathcal{N} \times \R_{\ge 0}$ that have Cygan distance $r$ from the center.
Note that $S_{[z_0,t_0]}(r)$ is the image of $S_{[0,0]}(r)$ under the Heisenberg translation $T_{[z_0,t_0]}$.
Moreover, the actions of Heisenberg translations, rotations and dilatations on a Cygan sphere $S_c(r)$ are given by the following:
\[
T_{[z,t]}\left(S_c(r)\right) = S_{T_{[z,t]}(c)}(r),
\quad
R_{\theta}\left(S_c(r)\right) = S_{R_{\theta}(c)}(r),
\quad
D_{\lambda}\left(S_c(r)\right) = S_{D_{\lambda}(c)}(\lambda r).
\]
The complex conjugation $j$ sends $S_c(r)$ to $S_{j(c)}(r)$.

The Cygan sphere $S_{[0,0]}(r)$ with $r > 0$ is parameterised by $(\alpha, \beta, w) \in \mathcal{GEO}$, where the parameter set is defined by
\[
\mathcal{GEO} \coloneqq
\left\{
(\alpha, \beta, w)
\;\middle|\;
\alpha \in \left[-\frac{\pi}{2},\frac{\pi}{2}\right],\;
\beta \in [0, \pi),\;
w \in \bigl[-\sqrt{\cos \alpha},\sqrt{\cos\alpha}\,\bigr]
\right\}.
\]
The coordinates $q(\alpha,\beta,w)$ of a point $q \in S_{[0,0]}(r)$ are called the \emph{geographic coordinates}.
The standard lift and the horospherical coordinates of $q$ are given by
\begin{align*}
q = q(\alpha,\beta,w) &=
\bigl[ -r^2 e^{-i\alpha}/2,\; r w e^{i(-\alpha/2+\beta)},\; 1 \bigr]^t \\
&=
\bigl[ r w e^{i(-\alpha/2+\beta)},\; r^2 \sin \alpha,\; r^2 (\cos \alpha - w^2) \bigr].
\end{align*}
In horospherical coordinates, the interior of a Cygan sphere \(S_{[0,0]}(r)\) is strictly convex. Hence we obtain the following proposition.

\begin{proposition}
\label{proposition::tangency_of_two_cygan_spheres}
Let \(S_{[z_1,t_1]}(r_1)\) and \(S_{[z_2,t_2]}(r_2)\) be Cygan spheres with \(r_1,r_2>0\).
Then they intersect if and only if their ideal boundaries intersect.
Moreover, they are tangent if and only if their intersection consists of exactly one ideal point.
Furthermore, if their ideal boundaries intersect at a single point, then they intersect only at this ideal point.
\end{proposition}

%% file: text/preliminary/isometric_spheres.tex
\subsection{Isometric spheres}

Suppose that $g \in \PU(2,1)$ does not fix $q_{\infty}$. The \emph{isometric sphere} of $g$, denoted by $I(g)$, is defined as
\[
I(g) = \left\{
p \in \overline{\hc}
\;\middle|\;
\left|
\langle \mathbf{p}, \mathbf{q}_{\infty} \rangle
\right|
=
\left|
\langle \mathbf{p}, \mathbf{g}^{-1}(\mathbf{q}_{\infty}) \rangle
\right|
\right\},
\]
where $\mathbf{p}$ is the standard lift of $p$, $\mathbf{q}_{\infty}$ is the standard lift of $q_{\infty}$ and $\mathbf{g} \in \SU(2,1)$ is a lift of $g$.
If $(g_{i,j})_{i,j=1}^3 \in \SU(2,1)$ represents $g$, then $I(g)$ is the Cygan sphere $S_{c_g}(r_g)$ with
\[
c_g = \left[
\dfrac{\overline{g_{3,2}}}{\overline{g_{3,1}}},\;
2\,\Im\!\left(
\dfrac{\overline{g_{3,3}}}{\overline{g_{3,1}}}
\right)
\right],
\qquad
r_g = \sqrt{\dfrac{2}{|g_{3,1}|}}.
\]
The \emph{exterior} of $I(g)$ is the set
\[
I_+(g) = \left\{
p \in \overline{\hc}
\;\middle|\;
\left|
\langle \mathbf{p}, \mathbf{q}_{\infty} \rangle
\right|
<
\left|
\langle \mathbf{p}, \mathbf{g}^{-1}(\mathbf{q}_{\infty}) \rangle
\right|
\right\}.
\]

If $g' \in \PU(2,1)$ fixes $q_{\infty}$ and the corresponding eigenvalue has unit modulus (e.g., $g'$ is elliptic or unipotent), then $I(g) = I(g' g)$.
If $g$ is elliptic or parabolic, then every fixed point of $g$ lies on $I(g) \cap I(g^{-1})$.  
If $g$ is loxodromic, however, neither $I(g)$ nor $I(g^{-1})$ contains any fixed point of $g$ (cf.\ \cite[Proposition~1.2]{Kamiya-2000-isometricspheres}).

Isometric spheres are used to define the \emph{Ford domain}. For a discrete subgroup $\Gamma \le \PU(2,1)$, the Ford domain of $\Gamma$ centered at $q_{\infty}$ is defined by
\[
D_{\Gamma} \coloneqq \bigcap_{g \in \Gamma \setminus \Gamma_{\infty}} \bigl( I_+(g) \cup I(g) \bigr) \;\setminus\; \partial \hc \;\subset\; \hc,
\]
where $\Gamma_{\infty}$ is the stabilizer of $q_{\infty}$ in $\Gamma$.
The Ford domain is a $4$‑dimensional cellular complex.

%% file: text/spherocylinder.tex
\section{Formation of a capsule from Cygan balls}
\label{section::capsule}

\subsection{Boundary of capsule}

Consider the real axis in the Heisenberg group.
Its one-point compactification is an \(\mathbb R\)-circle in the boundary of the complex hyperbolic plane. For \(x \in \mathbb R\), let \(B_{[x,0]}(\sqrt{1+x^2})\) denote the \emph{Cygan ball} centered at \([x,0]\) on this axis with radius \(\sqrt{1+x^2}\). This ball is the union of all Cygan spheres \(S_{[x,0]}(r)\) for \(r \le \sqrt{1+x^2}\). For any subset \(I \subset \mathbb R\), define the \emph{capsule} (also called a \emph{spherocylinder}) \(\Omega_I\) by
\[
\Omega_I = \bigcup_{x \in I} B_{[x,0]}\left(\sqrt{1+x^2}\right).
\]

Consider either a closed interval \([a,b]\) with \(a<b\), or the whole line \((-\infty,+\infty)\). Define \(\mathcal{X}_{(a,b)}\) to be the set of points \(q \in \overline{\hc}\setminus\{q_\infty\}\) for which there exists \(x_0\in(a,b)\) such that
\[
d_{\Cyg}(q,[x_0,0]) = \sqrt{1+x_0^2}
\quad\text{and}\quad
\left.
\frac{d}{dx}\left(
\frac{d_{\Cyg}(q,[x,0])^4}{(1+x^2)^2}
\right)
\right|_{x=x_0}
=0.
\]
We call \(\mathcal{X}_{(a,b)}\) a \emph{cylinder}. The following proposition partitions the boundary of the capsule into three parts, which restates Proposition \ref{prox::cylinder}.

\begin{proposition}
For any closed interval $[a,b] \subset \mathbb R$ with $a < b$, the boundary of the capsule $\Omega_{[a,b]}$ satisfies
\[
\partial \Omega_{[a,b]}
\subset S_{[a,0]}\bigl(\sqrt{1+a^2}\bigr)
\cup
S_{[b,0]}\bigl(\sqrt{1+b^2}\bigr)
\cup
\mathcal{X}_{(a,b)} .
\]
\end{proposition}

\begin{proof}
If $q \in \partial \Omega_{[a,b]}$, then necessarily $q \in S_{[x,0]}(\sqrt{1+x^2})$ for some $x \in [a,b]$. 
For such an $x$ in the open interval $(a,b)$, the point $q$ cannot lie in the interior of $B_{[x',0]}(\sqrt{1+x'^2})$ for $x'$ sufficiently close to $x$; otherwise $q$ would be an interior point of the union. Equivalently, the function
\[
f_{q}(x') := \frac{d_{\mathrm{Cyg}}(q, [x',0])}{\sqrt{1+x'^2}}
\]
must attain a local minimum at $x' = x$.
Hence its derivative with respect to $x'$ vanishes at $x$.
The points satisfying this criticality condition are precisely those in $\mathcal{X}_{(a,b)}$.
Therefore the desired inclusion follows.
\end{proof}

%%%
\subsection{Ideal boundary of cylinder}

For $q = [X + iY, T] \in \partial \hc$, define
\begin{align*}
E_{(X,Y,T)}(y) \coloneqq&\,
d_{\Cyg}([X+iY,T], [y,0])^4 - (1+y^2)^2 \\
=&\,
\left(
\left( X - y \right)^2 + Y^2
\right)^2
+
\left(
T + 2 Y \cdot y
\right)^2
-
(1 + y^2)^2 \\
=&\,
-4X y^3
+ \big(6(X^2+Y^2)-2\big) y^2
+ 4\big( YT - X(X^2+Y^2) \big) y
+ \big( (X^2+Y^2)^2 +T^2 - 1 \big),
\end{align*}
which is a cubic polynomial in $y$.
We use the following lemma to detect if a boundary point lies on the (ideal boundary of the) cylinder $\mathcal{X}_{(a,b)}$.

\begin{lemma}
\label{lemma::cubic_polynomial_E}
For \(a<b\), an ideal point \(q = [X+iY,T] \in\partial\hc\) lies on \(\partial_\infty\mathcal{X}_{(a,b)}\) if and only if the cubic polynomial \(E_{(X,Y,T)}(y)\) has a double root in the interval \((a,b)\).
\end{lemma}

\begin{proof}
Recall $E_{(X,Y,T)}(y) = d_{\Cyg}([X+iY,T],[y,0])^4 - (1+y^2)^2$.
By the definition of $\mathcal{X}_{(a,b)}$, the point $q$ belongs to $\partial_{\infty} \mathcal{X}_{(a,b)}$ exactly when there exists $x \in (a,b)$ such that
\[
E_{(X,Y,T)}(x) = 0
\quad\text{and}\quad
\left.
\frac{d}{dy}\!\left(\frac{d_{\Cyg}(q,[y,0])^4}{(1+y^2)^2}\right)
\right|_{y=x}
= 0.
\]
If $E_{(X,Y,T)}(x)=0$, then $d_{\Cyg}(q,[x,0])^4 = (1+x^2)^2$ and the derivative  reduces to
$E_{(X,Y,T)}'(x)=0$.
Thus $q \in \partial_{\infty} \mathcal{X}_{(a,b)}$ if and only if $E_{(X,Y,T)}(x)=E_{(X,Y,T)}'(x)=0$ for some $x \in (a,b)$, i.e., $E_{(X,Y,T)}$ has the double root $x \in (a,b)$.
\end{proof}

For \(x\in\mathbb R\), let \(C_x\) denote the set of ideal points \(q\in\partial\hc\) such that \(x\) is a double root of the cubic polynomial \(E_q(y)\). We call \(C_x\) the \emph{slice} at \(x\). 
The following proposition gives explicit coordinates for the points in \(C_x\).

\begin{proposition}
\label{proposition::cylinder_parameterisation}
For $x \in \R$,
the slice $C_x$
consists of the points $q = [X+iY, T]$ parameterised by
\(
|\alpha| \le \arccos\!\left(\frac{x^2}{1+x^2}\right)
\)
and
\(\epsilon = \pm 1\),
where
\(
R = \sqrt{(1+x^2)\cos\alpha - x^2}
\)
and
\[
\begin{aligned}
X &= \epsilon \, R \, \sin\alpha + x(1-\cos\alpha),\\
Y &= \epsilon \, R \, \cos\alpha + x\sin\alpha,\\
T &= (1-x^2)\sin\alpha - 2x\,\epsilon\,R\,\cos\alpha.
\end{aligned}
\]
\end{proposition}

\begin{proof}
Write $q = T_{[x,0]}(q')$ with $q' \in S_{[0,0]}(\sqrt{1+x^2})$ given in geographic coordinates $q'(\alpha,\beta,w)$.
The horospherical coordinates of $q'$ and $q=[X+iY,T]$ are
\[
\begin{aligned}
q' &= \bigl[\, r w e^{i(-\alpha/2+\beta)},\; r^2\sin\alpha,\; r^2(\cos\alpha - w^2) \,\bigr],\\
q  &= \bigl[\, x + r w e^{i(-\alpha/2+\beta)},\; r^2\sin\alpha + 2x r w \sin(\tfrac{\alpha}{2}-\beta),\; r^2(\cos\alpha - w^2) \,\bigr],
\end{aligned}
\]
where $r = \sqrt{1+x^2}$.

The condition \(q \in \partial_{\infty} S_{[x,0]}(r)\) forces \(w = \pm\sqrt{\cos\alpha}\).
We first assume that \(|\alpha| \neq \pi/2\), so that \(w \neq 0\); the case \(|\alpha| = \pi/2\) will be treated separately.
Since \(q \in C_x\), the basepoint \(x\) is also a double root of \(E_{(X,Y,T)}(y)\).
A direct computation gives
\[
\left.\frac{d}{dy}\left( \frac{d_{\Cyg}(q,[y,0])^4}{(1+y^{2})^{2}} \right)\right|_{y=x}
= -\frac{4}{1+x^{2}}\Bigl( x + w\sqrt{1+x^{2}}\,\cos\!\bigl(\tfrac{\alpha}{2}+\beta\bigr) \Bigr).
\]
Thus the tangency condition becomes
\(
\cos\left(\dfrac{\alpha}{2}+\beta\right)
= -\dfrac{x}{w\sqrt{1+x^{2}}}
\).

Fix \(\alpha\). For either choice of \(w \in \{\pm\sqrt{\cos\alpha}\}\), the tangency condition admits a solution for \(\beta \in [0, \pi)\) if and only if
\(
\cos\alpha \ge \dfrac{x^{2}}{1+x^{2}}
\),
or equivalently,
\(
|\alpha| \le \arccos\left(\dfrac{x^{2}}{1+x^{2}}\right)
\).
In this case, the solutions are given by
\[
\beta_{\epsilon}(w)
= \epsilon \arccos\!\left(-\frac{x}{w\sqrt{1+x^{2}}}\right)
- \frac{\alpha}{2}
\pmod{2\pi},
\qquad \epsilon=\pm1,
\]
where \(\arccos\) takes values in \([0,\pi]\).
Observe that \(\beta_{\epsilon}(w) = \beta_{-\epsilon}(-w)+\pi \pmod{2\pi}\), although one of the two angles lies outside \([0,\pi)\). Thus the corresponding points coincide, namely
\(q_{\epsilon}(w)=q_{-\epsilon}(-w)\).
We may therefore restrict ourselves to \(w=\sqrt{\cos\alpha}\) and let \(\beta\) range over \([0,2\pi)\), obtaining at most two distinct points, denoted by \(q_{\epsilon}\) for \(\epsilon=\pm1\).

Substituting $w = \sqrt{\cos\alpha}$ and $\beta = \beta_{\epsilon}(w)$ back into the horospherical coordinates yields
\[
\begin{aligned}
X_{\epsilon} &=
\epsilon \sin\alpha \sqrt{(1+x^{2})\cos\alpha - x^{2}} \;+\; x(1-\cos\alpha),\\
Y_{\epsilon} &=
\epsilon \cos\alpha \sqrt{(1+x^{2})\cos\alpha - x^{2}} \;+\; x\sin\alpha,\\
T_{\epsilon} &=
(1-x^{2})\sin\alpha \;-\; 2 x \epsilon \cos\alpha \sqrt{(1+x^{2})\cos\alpha - x^{2}}.
\end{aligned}
\]
Introducing $R = \sqrt{(1+x^{2})\cos\alpha - x^{2}}$, we obtain exactly the parameterisation in the statement.

The case $|\alpha| = \pi/2$ forces $x=0$ and $w=0$, giving $q = [0,\pm 1]$.
This also matches the formulas above with the understanding that $R=0$ and $\epsilon$ distinguishes the two points.  This completes the proof.
\end{proof}

\begin{remark}
We point out a geometric subtlety that is not easy to notice: in general, the slice \(C_x\) is a proper subset of the intersection
\[
\partial_{\infty} \mathcal{X}_{(a,b)} \cap \partial_{\infty} S_{[x,0]}(\sqrt{1+x^2}).
\]
An explicit example is given by taking \((a,b)=(-1,1)\) and \(q=\big[\frac{\sqrt6}{4}+i\frac{\sqrt2}{4},\,\frac{\sqrt3}{2}\big]\), for which \(E_q(y)=y^2(1-\sqrt6\,y)\).
So \(q\) belongs to the cylinder with double root \(x=0\).
The point \(q\) also lies on the ideal boundary of the Cygan sphere \(S_{[x',0]}(\sqrt{1+x'^2})\) with \(x'=1/\sqrt6\), but \(x'\) is not a double root of \(E_q(y)\).
\end{remark}

\begin{remark}
\label{remark::lines_L(0,1)}
Setting \(\alpha=0\), the ideal cylinder \(\partial_{\infty}\mathcal{X}_{(a,b)}\) contains the vertical segments
\[
\{[-i,T]\mid T\in(2a,2b)\}
\quad\text{and}\quad
\{[i,T]\mid T\in(-2b,-2a)\}.
\]
In particular, the infinite ideal cylinder \(\partial_{\infty}\mathcal{X}_{(-\infty,+\infty)}\) contains the vertical lines
\[
L_{(0,-1)}\coloneqq\{[-i,T]\mid T\in\R\}
\quad\text{and}\quad
L_{(0,1)}\coloneqq\{[i,T]\mid T\in\R\}.
\]
\end{remark}

\begin{remark}
\label{remark::reflection_on_cylinder}
For \(a>0\), there is a reflection symmetry on \(\partial_\infty \mathcal{X}_{(-a,a)}\) that sends the point \([X+iY,T]\), parametrized by \((x,\alpha,\epsilon)\), to \([-X-iY,T]\), parametrized by \((-x,\alpha,-\epsilon)\).
\end{remark}

\begin{remark}
\label{remark::upperbound_XYT_1+x^2}
Every point $[X+iY,T] \in C_x$ satisfies
\[
(X - x)^2 + Y^2 = (1+x^2) \cos \alpha \le 1+x^2
\quad
\text{and}
\quad
Y^2 + (T + x Y)^2 \le 1+x^2.
\]
Moreover, by Lemma \ref{lemma::cubic_polynomial_E}, the point $[X+iY,T]$ satisfies $E_{(X,Y,T)}(x) = E'_{(X,Y,T)}(x) = 0$.
Expanding $E'_{(X,Y,T)}(x) = 0$ and $E_{(X,Y,T)}(x) - x E'_{(X,Y,T)}(x) = 0$ gives
\begin{align}
YT =&\,
X(X^2 + Y^2) - (3(X^2 + Y^2) - 1)x + 3X x^2,
\label{equation::YT_from_E'(x)=0} \\
T^2 =&\,
1 - (X^2 + Y^2)^2 + (6(X^2 + Y^2) - 2)x^2 - 8X x^3.
\label{equation::T^2_from_E(x)-xE'(x)=0}
\end{align}
\end{remark}

The slices \(C_x\), for \(x\in\mathbb R\), have the following topological properties, which imply that the slices \(C_x\) form a foliation of the ideal cylinder
\[
\partial_\infty\mathcal{X}_{(a,b)}=\bigsqcup_{x\in(a,b)} C_x.
\]

\begin{proposition}
\label{proposition::slices}
For each \(x \in \mathbb{R}\), the slice \(C_x\) is homeomorphic to a circle and is an unknot in the Heisenberg group \(\mathcal{N}\). Moreover, if \(x,y \in \mathbb{R}\) with \(x \neq y\), then the slices \(C_x\) and \(C_y\) are disjoint and linked, together forming a Solomon's knot (which, despite the name, is classified as a link).
\end{proposition}

\begin{figure}[t]
\centering
\includegraphics[width=0.3\linewidth]{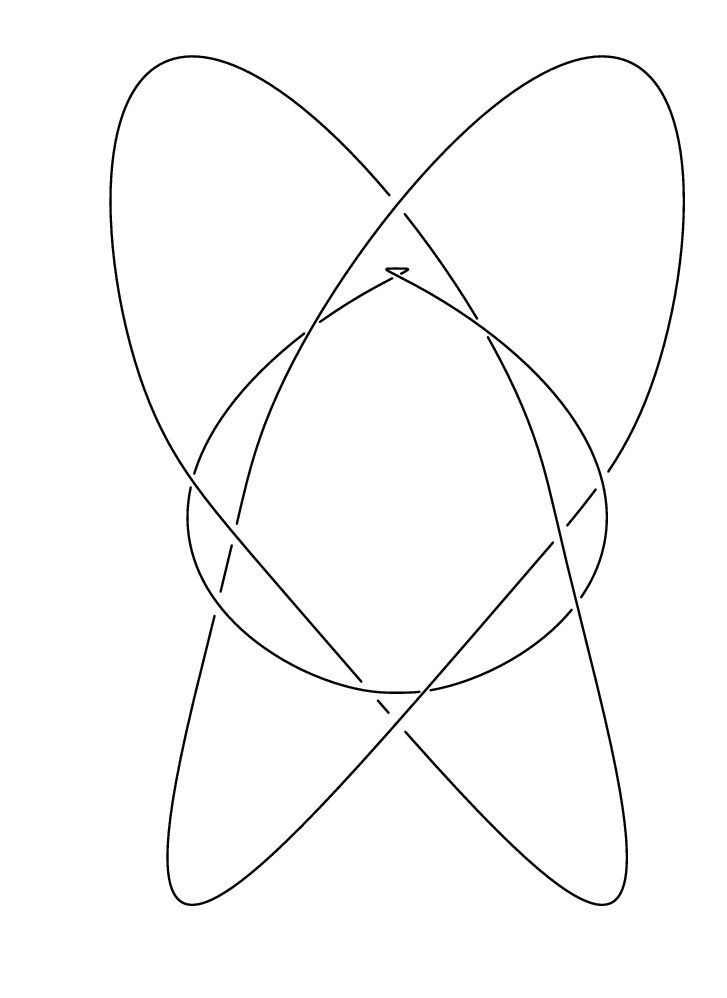}

\caption[]{%
The link formed by the three slices \(C_{-1}\), \(C_0\) and \(C_1\), each an unknot, shown in the projection obtained from the viewing direction  
\((\mathrm{elev},\mathrm{azim})=(0^\circ,15^\circ)\).  
Crossings follow the standard knot-theoretic convention: at every crossing the under-strand is interrupted so that the over-strand is drawn continuously.}

\label{figure::slices}
\end{figure}

\begin{proof}
First of all, the points of \(C_x\) parametrized by \((\alpha,+1)\) and \((\alpha,-1)\) with 
\(
|\alpha|=\arccos\!\left(\frac{x^2}{1+x^2}\right)
\)
coincide.
Hence \(C_x\) is an immersion of the circle.

Assume that \([X+iY,T]\in C_x\) is represented by both \((\alpha,\epsilon)\) and \((\alpha',\epsilon')\). Then
\[
(X-x)^2+Y^2=(1+x^2)\cos\alpha=(1+x^2)\cos\alpha',
\]
so \(|\alpha|=|\alpha'|\) and the quantity \(R\) is the same for both parametrizations. If \(\alpha=\alpha'=0\), then \(R=1\) and \(Y=\epsilon=\epsilon'\). If \(R=0\), then \(\cos\alpha=x^2/(1+x^2)\) and the quantity
\(
T+2xY=(1+x^2)\sin\alpha=(1+x^2)\sin\alpha'
\)
gives \(\alpha=\alpha'\). From now on, we assume that \(\alpha\neq0\) and \(R\neq0\). From
\[
X-x=\epsilon\sin\alpha\,R-x\cos\alpha
=\epsilon'\sin\alpha'\,R-x\cos\alpha',
\]
we get \(\epsilon\operatorname{sgn}\alpha=\epsilon'\operatorname{sgn}\alpha'\). From
\[
Y=\epsilon\cos\alpha\,R+x\sin\alpha
=\epsilon'\cos\alpha'\,R+x\sin\alpha',
\]
we get either \(\epsilon=\epsilon'\) or \(Y=0\). Hence the only remaining case is \(\epsilon\neq\epsilon'\), \(\alpha\neq\alpha'\) and \(Y=0\). Then
\[
T=(1-x^2)\sin\alpha-2x\epsilon\cos\alpha\,R
=(1-x^2)\sin\alpha'-2x\epsilon'\cos\alpha'\,R
\]
also gives \(T=0\). Therefore
\(
0=T+2xY=(1+x^2)\sin\alpha
\),
so \(\alpha=0\), a contradiction. Thus \((\alpha,\epsilon)=(\alpha',\epsilon')\) in all cases and \(C_x\) is an embedding of the circle.

For every \([X+iY,T]\in C_x\), Lemma \ref{lemma::cubic_polynomial_E} implies that the base \(x\) is a double root of the polynomial \(E_{(X,Y,T)}\), which is uniquely determined by \([X+iY,T]\). Hence any two slices \(C_x\) and \(C_y\) with \(x\neq y\) are disjoint, so the ideal cylinder \(\partial_\infty\mathcal{X}_{(a,b)}\) is embedded as a Euclidean (open) cylinder. Since \(C_0\) is an unknot and \((C_0,C_1)\) forms a Solomon's knot (see Figure \ref{figure::slices}), it follows that every slice \(C_x\) is an unknot and every pair of slices \((C_x,C_y)\) with \(x\neq y\) forms a Solomon's knot.
\end{proof}

Thus the ideal cylinder \(\partial_{\infty} \mathcal{X}_{(a,b)}\) is a disjoint union of slices. To illustrate \(\partial_{\infty} \mathcal{X}_{(a,b)}\) in Figure \ref{figure::ideal_cylinder}, we sample \(x\) uniformly in \((a,b)\) and draw the resulting slices \(C_x\) together.
We also give a projection of \(C_{-1}\), \(C_0\) and \(C_1\) in Figure \ref{figure::slices}.

\begin{corollary}
\label{corollary::cylinder_is_connected}
For $a < b$, the ideal cylinder $\partial_{\infty} \mathcal{X}_{(a,b)}$ is connected.
\end{corollary}

\begin{proof}
This follows from Proposition \ref{proposition::slices}.
\end{proof}

%%%
\subsection{Boundedness}

In this subsection, we first prove the sharp bounds stated in Theorem~\ref{thmx::boundedness}. We then present further conditional bounds.

\begin{lemma}
Under the projection \([X+iY,T]\mapsto X\), the image of \(\partial_{\infty}\mathcal{X}_{(-\infty,+\infty)}\) is the closed interval \([-X_{\max},X_{\max}]\), where
\[
X_{\max}=\sqrt{\frac{14\sqrt{7}-20}{27}}\approx 0.794<\frac45.
\]
\end{lemma}

\begin{proof}
By Proposition \ref{proposition::cylinder_parameterisation}, every point \([X+iY,T]\in C_x\subset \partial_{\infty}\mathcal{X}_{(-\infty,+\infty)}\) satisfies
\begin{align*}
X^2
&=\left(\varepsilon R\sin\alpha+x(1-\cos\alpha)\right)^2\\
&=\left((\varepsilon R)\sin\alpha+\left(x\sqrt{1-\cos\alpha}\right)\sqrt{1-\cos\alpha}\right)^2\\
&\le \left((\varepsilon R)^2+x^2(1-\cos\alpha)\right)
\left(\sin^2\alpha+1-\cos\alpha\right)\\
&=\cos\alpha\,(1-\cos\alpha)(2+\cos\alpha).
\end{align*}
Here the inequality is Cauchy-Schwarz, where the equality holds if and only if
\(
\varepsilon R=x\sin\alpha
\),
equivalently,
\(
x^2\bigl(1+\sin^2\alpha-\cos\alpha\bigr)=\cos\alpha
\).
The function \(c\mapsto c(1-c)(2+c)\) attains its maximum value
\(
\dfrac{14\sqrt7-20}{27}
\)
at
\(
c=\dfrac{\sqrt7-1}{3}\approx 0.549
\).
Therefore \(|X|\le X_{\max}\), with equality if and only if
\[
\cos\alpha=\frac{\sqrt7-1}{3},
\qquad
|x|=\frac{\sqrt{2\sqrt7-1}}{3},
\]
together with \(\varepsilon R=x\sin\alpha\).
\end{proof}

\begin{lemma}
Under the projection $[X+iY,T] \mapsto Y$, the image of $\partial_{\infty} \mathcal{X}_{(-\infty,+\infty)}$ is the open interval $(-\sqrt{3},+\sqrt{3})$.
\end{lemma}

\begin{proof}
If \(\cos\alpha=1\), then \(R^2=\cos\alpha=1\) and hence
\(Y^2=1<3\).
From now on, we assume that \(0\le \cos\alpha<1\).
Cauchy–Schwarz gives
\begin{align*}
Y^2
&=\left(\varepsilon R\cos\alpha+x\sin\alpha\right)^2\\
&=\left((\varepsilon R)\cos\alpha+\left(x\sqrt{1-\cos\alpha}\right)
\frac{\sin\alpha}{\sqrt{1-\cos\alpha}}\right)^2\\
&\le \left((\varepsilon R)^2+x^2(1-\cos\alpha)\right)
\left(\cos^2\alpha+\frac{\sin^2\alpha}{1-\cos\alpha}\right)\\
&=\cos\alpha\left(1+\cos\alpha+\cos^2\alpha\right)<3.
\end{align*}
Thus \(Y^2<3\) in all cases.
Now let \(x\to+\infty\). For each \(x>0\), choose \(\alpha\) such that
\(
\cos\alpha=\frac{1/3+x^2}{1+x^2}
\),
\(\sin\alpha\ge 0\)
and take \(\varepsilon=1\).
Then the parametrisation relation gives \(R^2=1/3\). Moreover,
\[
x\sin\alpha\to \frac{2}{\sqrt3},
\qquad
R\cos\alpha\to \frac{1}{\sqrt3},
\]
so \(
Y=\varepsilon R\cos\alpha+x\sin\alpha\to \sqrt3
\).
The reflection symmetry from Remark \ref{remark::reflection_on_cylinder} therefore also gives a sequence along which \(Y\to-\sqrt3\).
\end{proof}

%%%

Define $W \coloneqq \{ [X+iY, T] \in \mathcal{N} \mid g(X, Y, T) = 0 \}$, where $g(X, Y, T) \coloneqq Y + \dfrac{X T}{2} - 1$. We call $W$ the \emph{wall}.
By Proposition~\ref{proposition::cylinder_parameterisation}, for a point $[X + iY, T] \in \partial_{\infty} \mathcal{X}_{(-\infty,+\infty)}$ corresponding to parameters $(x,\alpha)$ and $\epsilon$, we have
\[
g(X, Y, T) = \frac{\epsilon R}{2}\, A(\cos \alpha, R) + \frac{x \sin \alpha}{2}\, B(\cos \alpha, R) - 1,
\]
where
\(
A(c, r) \coloneqq -4c^{2} + (3r^{2}+1)c + (1+r^{2})
\),
\(
B(c, r) \coloneqq (1-r^{2}) + 2(1+r^{2})(1-c)
\).
We define
\[
M(c, r) \coloneqq \frac{r}{2}\,\bigl| A(c, r) \bigr| + \frac{\sqrt{(c-r^{2})(1+c)}}{2}\, B(c, r) - 1,
\]
with $0 \le r \le 1$ and $c \in [r^{2}, 1]$.

\begin{lemma}
\label{lemma::M(c,r)<0}
$M(c, r) < 0$ whenever $r < 1$.
\end{lemma}

We note that $-(M(\cos \alpha, R)+1)-1 \le g(X, Y, T) \le M(\cos \alpha, R)$.
By Lemma~\ref{lemma::M(c,r)<0}, we obtain $g(X, Y, T) \in [-2, 0]$, and $g(X, Y, T) \in \{-2, 0\}$ only if $R = 1$.
Thus $|Y + XT/2| \le 1$.

We split the proof of Lemma~\ref{lemma::M(c,r)<0} into three cases.

%%%
\begin{proof}[Proof of Lemma \ref{lemma::M(c,r)<0} when $A(c, r) \ge 0$ and $0\le r \le \sqrt{1/2}$]
Take $\lambda = \sqrt{(1 - r^2)/2}$. We obtain
\[
\sqrt{(c-r^2) (1+c)} \le \dfrac{1}{2}\Bigl( \dfrac{c-r^2}{\lambda} + \lambda (1 + c)\Bigr)
= \dfrac{1}{2 \sqrt{2} \sqrt{1-r^2}} \bigl( 2(c - r^2) + (1 - r^2) (1 + c) \bigr).
\]
Hence $M(c,r) \le \overline{M}(c,r)$, where $\overline{M}(c,r)$ is given by
\[
4 \sqrt{2} \sqrt{1 - r^2} \cdot \overline{M}(c, r) = 
\alpha_{\overline{M}}(r) c^2
+ \beta_{\overline{M}}(r) c
+ \gamma_{\overline{M}}(r),
\]
with
\begin{align*}
\alpha_{\overline{M}}(r) &= 2 \bigl( r^4 - 2 r^2 - 3 - 4 \sqrt{2} r \sqrt{1 - r^2} \bigr), \\
\beta_{\overline{M}}(r) &= 5r^4 + 4 r^2 + 2 \sqrt{2} r \sqrt{1 - r^2} (3 r^2 + 1) + 7, \\
\gamma_{\overline{M}}(r) &= - 3 r^4 - 8 r^2 + 3 + 2 \sqrt{2} \sqrt{1 - r^2}(r^3 + r - 2).
\end{align*}
Because $\alpha_{\overline{M}}(r) < 0$ for $0 \le r \le 1$ and the quadratic $\alpha_{\overline{M}}(r) c^2 + \beta_{\overline{M}}(r) c + \gamma_{\overline{M}}(r)$ in $c$ has negative discriminant when 
$0 \le r < 0.722$, we obtain $M(c, r) < 0$ for all $0 \le r \le \sqrt{1/2} \approx 0.707$.
\end{proof}

%%%
\begin{proof}[Proof of Lemma \ref{lemma::M(c,r)<0} when $A(c, r) \ge 0$ and $\sqrt{1/2} \le r < 1$]
Since $1+c \le 2$ and $B(c,r) > 0$, we have $\sqrt{(c-r^2)(1+c)}\,B(c,r) \le \sqrt{2}\sqrt{c-r^2}\,B(c,r)$. Thus it suffices to show that
\[
H(c, r) \coloneqq 2 - r \cdot A(c, r) - \sqrt{2} \sqrt{c - r^2} \cdot B(c, r) > 0.
\]
Set $u = \sqrt{c - r^2}$ and rewrite $H(c, r)$ in terms of $u$:
\begin{align*}
H(u) &= (4 r) \cdot u^4 + 2 \sqrt{2} (1 + r^2) \cdot u^3 \\
&\quad + (5 r^2 - 1) r \cdot u^2 - \sqrt{2} (1 - r^2) (3 + 2 r^2) \cdot u + r (r^4 - 2r^2 - 1) + 2 \\
&\eqqcolon h_4 \cdot u^4 + h_3 \cdot u^3 + h_2 \cdot u^2 - h_1 \cdot u + h_0.
\end{align*}
We then have the sum-of-squares decomposition
\[
H(u) =
\Bigl(
\sqrt{h_4} \cdot u^2 
+ \dfrac{h_3}{2 \sqrt{h_4}} \cdot u
-
\dfrac{h_1 \sqrt{h_4}}{2 h_3}
\Bigr)^2
+
\Bigl(
\widetilde{r} \cdot u - \dfrac{h_1}{4 \widetilde{r}}
\Bigr)^2
+ \Bigl( h_0 - \dfrac{h_1^2 h_4}{4 h_3^2} - \dfrac{h_1^2}{16 \widetilde{r}^2} \Bigr),
\]
where $\widetilde{r} \coloneqq \sqrt{h_2 - \dfrac{h_3^2}{4 h_4} + \dfrac{h_1 h_4}{h_3}}$.
Since $\widetilde{r}^2 = \dfrac{r^6 + r^4 + 7 r^2 - 1}{2 r (1 + r^2)}$, which is positive for $r > 0.4$, the quantity $\widetilde{r}$ is real.
Moreover, the constant term satisfies
\[
h_0 - \dfrac{h_1^2 h_4}{4 h_3^2} - \dfrac{h_1^2}{16 \widetilde{r}^2}
=
-r^5 - 2 r^3 +
\Bigl(
-\dfrac{3 r^2 + 4}{(r^2 + 1)^2} +
\dfrac{r^4 - 140 r^2 + 15}{2 (r^6 + r^4 + 7 r^2 - 1)} + \dfrac{21}{2}
\Bigr) r + 2,
\]
which is positive when $0.647 < \sqrt{1/2} \le r < 1$.
\end{proof}

%%%
\begin{proof}[Proof of Lemma \ref{lemma::M(c,r)<0} when $A(c, r) < 0$]
Since
\(
B(c, r) \cdot \sqrt{(c - r^2)(1 + c)} < \dfrac{B(c, r) \cdot (2c + 1 - r^2)}{2}
\),
it suffices to prove that $B(c, r) \cdot (2c + 1 - r^2) \le 2 (r A(c, r) + 2)$.
Set $H(c, r) \coloneqq 2 r \cdot A(c, r) + 4 - B(c, r) \cdot (2c + 1 - r^2)$ and rewrite it as a quadratic in $c$:
\[
H(c, r) = 4 (1 - r)^2 \cdot c^2 + \bigl(-2 r^4 + 6r^3 - 2r^2 + 2r - 4\bigr) \cdot c
+ (1 + r)^2 (1 + r^2).
\]
The discriminant with respect to $c$ is
$-4 r (1 - r)^2 \bigl(-r^5 + 4r^4 + 2r^3 + 8r^2 - r + 4\bigr) \le 0$,
so $H(c, r) \ge 0$, as required.
\end{proof}

We have proved Theorem~\ref{thmx::boundedness}. To simplify later arguments, particularly in Section~\ref{section::cylinder_cylinder}, we require further conditional bounds on \([X+iY,T]\in\partial_{\infty}\mathcal{X}_{(-\infty,+\infty)}\). We begin with the following lemma.

\begin{lemma}
\label{lemma::identity}
For every \([X+iY,T]\in C_x\), the following identities hold:
\begin{align*}
%\label{equation::first_identity}
\bigl(XT+Y(X^2+Y^2-1)\bigr)^2
&=\,
\bigl(X^2+Y^2-2xX\bigr)
\bigl(1-X^2-Y^2+2xX\bigr)^2,\\
%\label{equation::second_identity}
\bigl(X^2+Y^2+1\bigr)^2
-
\bigl(XT+Y(X^2+Y^2+1)\bigr)^2
&=\,
\bigl(1 - X^2 - Y^2 + 2 x X\bigr)
\bigl(1 + X^2 + Y^2 - 2 x X\bigr)^2.
\end{align*}
Adding these identities gives
\(
(1 - X^2 - Y^2 + 2 x X)(1 + 3 X^2 + 3 Y^2 - 6 x X)
\)
on the right-hand side.
\end{lemma}

\begin{proof}
We first expand the square on the left-hand side of the first identity:
\[
\bigl(XT+Y(X^2+Y^2-1)\bigr)^2
=
X^2\cdot T^2+2X(X^2+Y^2-1)\cdot YT
+Y^2(X^2+Y^2-1)^2.
\]
Using the formulas for \(YT\) and \(T^2\) from Remark \ref{remark::upperbound_XYT_1+x^2}, we obtain
\begin{align*}
\bigl(XT+Y(X^2+Y^2-1)\bigr)^2
={}&
X^2\Bigl[1-(X^2+Y^2)^2+\bigl(6(X^2+Y^2)-2\bigr)x^2-8Xx^3\Bigr]\\
&+2X(X^2+Y^2-1)\Bigl[X(X^2+Y^2)-\bigl(3(X^2+Y^2)-1\bigr)x+3Xx^2\Bigr]\\
&+Y^2(X^2+Y^2-1)^2.
\end{align*}
A direct expansion and simplification of the right-hand side gives the first identity.
Next, consider the quantity
\begin{align}
\label{equation::sum_of_identities}
&\, (X^2 + Y^2 + 1)^2
- (XT + Y(X^2+Y^2+1))^2
+ (XT + Y(X^2+Y^2-1))^2 \nonumber\\
=&\,
(X^2+Y^2+1)^2
- 4 Y^2(X^2+Y^2) - 4 X \cdot YT.
\end{align}
Again, using the formula for \(YT\) from Remark \ref{remark::upperbound_XYT_1+x^2}, this quantity is equal to
\[
(1 - X^2 - Y^2 + 2 x X)(1 + 3 X^2 + 3 Y^2 - 6 x X).
\]
We therefore obtain the second identity as follows:
\begin{align*}
&\, (1 - X^2 - Y^2 + 2xX)(1 + 3 X^2 + 3 Y^2 - 6 x X) - (X^2 + Y^2 - 2xX)(1 - X^2 - Y^2 + 2xX)^2 \\
={}&\, (1 - X^2 - Y^2 + 2xX)
\Bigl(1 + 3 X^2 + 3Y^2 - 6 x X - (X^2 + Y^2 - 2xX)(1 - X^2 - Y^2 + 2xX)\Bigr) \\
={}&\, (1 - X^2 - Y^2 + 2xX)(1 + X^2 + Y^2 - 2xX)^2.
\end{align*}
The sum of the two identities is given by (\ref{equation::sum_of_identities}).
\end{proof}

We now state the conditional bounds.

\begin{theorem}
\label{theorem::conditional_bounds}
For every \([X+iY,T]\in \partial_{\infty}\mathcal{X}_{(-\infty,+\infty)}\), if \(Y\ge 1\) and \((X,Y)\neq(0,1)\), then
\[
X^2+(Y-1)^2<\frac34
\qquad\text{and}\qquad
Y^2-Y+\frac{XT}{2}<0.
\]
\end{theorem}

\begin{proof}
By Remark \ref{remark::upperbound_XYT_1+x^2}, we have
\(
(X-x)^2+Y^2\le 1+x^2
\),
that is,
\(
X^2+Y^2-2xX\le 1
\).
If equality held, then \(T+2xY=0\) and \(E'_{(X,Y,T)}(x)=0\) would force \(X=0\), \(Y=1\), which contradicts the hypothesis.
Hence
\(
X^2+Y^2-2xX<1
\).
The first identity in Lemma~\ref{lemma::identity} then implies
\[
0\le X^2+Y^2-2xX<1
\quad
\text{and}
\quad
\left|XT+Y(X^2+Y^2-1)\right|\le \sqrt{\frac{4}{27}}<\frac12.
\]
Consider the quantity
\[
V\coloneqq
\left(X^2+(Y-1)^2\right)^2
+4Y\left(X^2+(Y-1)^2\right)
-4Y\left(XT+Y(X^2+Y^2-1)\right).
\]
We first note that \(V\) is exactly the left-hand side of the sum of the identities in Lemma~\ref{lemma::identity}. We also note that the right-hand side of the sum of the identities satisfies
\[
(1-X^2-Y^2+2xX)(1+3X^2+3Y^2-6xX)
=\frac43-\frac13(1-3X^2-3Y^2+6xX)^2
\le\frac43.
\]
Assume that \(X^2+(Y-1)^2\ge 3/4\). As \(Y>0\), we get
\[
\left(\frac34\right)^2+Y\left(\frac34\right)-2Y<V\le\frac43,
\]
which implies that \(Y<37/48<1\), a contradiction.
Hence, we must have
\(
X^2+(Y-1)^2<3/4.
\)
From \(0\le X^2+Y^2-2xX<1\) and the second identity in Lemma~\ref{lemma::identity}, we also get
\[
XT+Y(X^2+Y^2+1)<X^2+Y^2+1.
\]
Therefore, using \(Y\ge 1\), we obtain
\begin{align*}
2\left(Y^2-Y+\frac{XT}{2}\right)
&=2(Y^2-Y)+XT\\
&<2(Y^2-Y)+X^2+Y^2+1-Y(X^2+Y^2+1)\\
&=-(Y-1)\bigl(X^2+(Y-1)^2\bigr)\le 0,
\end{align*}
that is,
\(Y^2-Y+XT/2<0\).
\end{proof}

\subsection{Docking}
\label{subsection::docking}
The main technical difficulty, which we overcome in the next three sections, is to investigate the geometric relationship between a pair of capsules and to understand how deforming one capsule affects that relationship.
Specifically, we analyse whether the relative configuration, such as disjoint, tangential or intersecting, is preserved or altered under deformation.
Inspired by the interactions between proteins, we refer to this geometric relationship as the \emph{docking} of complex hyperbolic capsules. 

Fix $0 < \mathcal{A}_0 \le \pi/3$ and an integer $k \neq 0$. (In particular, one may take an integer $n \ge 3$ and set $\mathcal{A}_0 = \pi/n$.) Consider two capsules
\[
\Omega_{[-\cot\mathcal{A}_0,\, +\cot\mathcal{A}_0]}
\quad\text{and}\quad
T_{[(-2k)\cot(\mathcal{A}_0/2),\, 0]}\bigl( \Omega_{[-\cot\mathcal{A}_0,\, +\cot\mathcal{A}_0]} \bigr).
\]
To introduce a deformation of the second capsule, for each $\mathcal{A} \in (0,\pi]$ we define the Heisenberg translation
$T_{\mathcal{A}_0}(k,\mathcal{A}) = T(k,\mathcal{A}) \coloneqq T_{[u(k,\mathcal{A}) + i v(k,\mathcal{A}),\,0]}$,
where
\[
u(k,\mathcal{A}) =
u_{\mathcal{A}_0}(k,\mathcal{A}) \coloneqq \frac{-2k}{\sin\mathcal{A}_0}(\cos\mathcal{A}_0 - \cos\mathcal{A}), \qquad
v(k,\mathcal{A}) =
v_{\mathcal{A}_0}(k,\mathcal{A}) \coloneqq \frac{-2k}{\sin\mathcal{A}_0}\sin\mathcal{A}.
\]
In particular, $T(k,\pi)$ maps the first capsule onto the second capsule.
Note that the Heisenberg rotation \(R_\pi\) preserves \(\Omega_{[-\cot\mathcal{A}_0,+\cot\mathcal{A}_0]}\) and maps its image under \(T(k,\mathcal{A})\) to its image under \(T(-k,\mathcal{A})\).
We also extend $T(k,\mathcal{A})$ to $T(h,\mathcal{A})$ for real $h$, obtaining the following convexity property.

\begin{lemma}
\label{lemma::E_convexity}
Fix $\mathcal{A}_0 \in (0,\pi/3]$, $\mathcal{A} \in (0,\pi]$, $x \in \R$ and $[X_0+iY_0,T_0] \in \mathcal{N}$.
For $h \in \R$, let $[X_h+iY_h,T_h]$ be the image of $[X_0+iY_0,T_0]$ under $T(h,\mathcal{A})$.
Define $\mathcal{E}(h) = ((X_h - x)^2 + Y_h^2)^2 + (T_h + 2x Y_h)^2$.
Then $\mathcal{E}''(h) \ge 0$.
\end{lemma}

\begin{proof}
For convenience, set $u_{-1} = \dfrac{2 (\cos \mathcal{A}_0 - \cos \mathcal{A})}{\sin \mathcal{A}_0}$ and $v_{-1} = \dfrac{2 \sin \mathcal{A}}{\sin \mathcal{A}_0}$.
Define
\begin{align*}
E_1(h) \coloneqq&\, (X_h - x)^2 + Y_h^2 = (X_0 - x - h u_{-1})^2 + (Y_0 - h v_{-1})^2, \\
E_2(h) \coloneqq&\, T_0 + 2x Y_0 + 2h (u_{-1} Y_0 - v_{-1} X_0 - x v_{-1}).
\end{align*}
Then $\mathcal{E}(h) = E_1(h)^2 + E_2(h)^2$.
A direct computation gives
\[
\mathcal{E}''(h) = \frac{d^2}{dh^2}\bigl(E_1(h)^2 + E_2(h)^2\bigr)
= 2(E_1'(h))^2 + 4(u_{-1}^2 + v_{-1}^2)E_1(h) + 2(E_2'(h))^2 \ge 0
\]
using the fact that $E_1(h) \ge 0$.
\end{proof}

%% file: text/sphere_sphere.tex
\section{Sphere-sphere Docking}
\label{section::sphere_sphere}

This section examines the geometric relationships between the top and bottom surfaces of the pair of capsules under consideration. 
Precisely, consider the following pair of Cygan spheres:
\[
S_{[\sigma \cot \mathcal{A}_0, 0]}\left(\frac{1}{\sin \mathcal{A}_0}\right)
\quad
\text{and}
\quad
T(k, \mathcal{A})
\left(
S_{[\tau \cot \mathcal{A}_0, 0]}\left(\frac{1}{\sin \mathcal{A}_0}\right)
\right)
\]
for $\sigma, \tau \in \{+1, -1\}$.
We start with the following lemma.

\begin{lemma}
\label{lemma::points_on_image_sphere}
For $\sigma \in \{+1, -1\}$, $\mathcal{A} \in (0, \pi]$ and $k \neq 0$.
the ideal boundary of the Cygan sphere
\(
T(k,\mathcal{A})\left(
S_{[\sigma \cdot \cot \mathcal{A}_0, 0]}
\left(
\frac{1}{\sin \mathcal{A}_0}
\right)
\right)
\)
consists of points $[X+iY, T]$ given by
\begin{align*}
X \cdot \sin \mathcal{A}_0 &=
w \cdot \cos\left(-\frac{\alpha}{2}+\beta\right) + \sigma \cdot \cos \mathcal{A}_0 - 2k \cdot \left( \cos \mathcal{A}_0 - \cos \mathcal{A} \right), \\
Y \cdot \sin \mathcal{A}_0 &=
w \cdot \sin\left(-\frac{\alpha}{2}+\beta\right) - 2k \cdot \sin \mathcal{A}, \\
T \cdot \sin^2 \mathcal{A}_0 &=
\sin \alpha - 2\sigma \cdot w \cdot \cos \mathcal{A}_0 \cdot \sin\left(-\frac{\alpha}{2}+\beta\right)
\\
&- 4 k \cdot \left(
\left( w \cos\left(-\frac{\alpha}{2}+\beta\right) + \sigma \cdot \cos \mathcal{A}_0\right) \cdot \sin \mathcal{A} -
w \sin\left(-\frac{\alpha}{2}+\beta\right) \cdot \left( \cos \mathcal{A}_0 - \cos \mathcal{A} \right)
\right),
\end{align*}
where $\alpha \in [- \pi/2, + \pi/ 2]$, $\beta \in [0, \pi)$ and $w = \pm \sqrt{\cos(\alpha)}$.
\end{lemma}

\begin{proof}
Suppose that $q \in \partial_{\infty} S_{[\sigma \cdot \cot \mathcal{A}_0,\,0]} \left(\frac{1}{\sin \mathcal{A}_0}\right)$ is the image 
under $T_{[\sigma \cdot \cot \mathcal{A}_0, 0]}$
of some point $q' = q'(\alpha,\beta,w)$ in $\partial_{\infty} S_{[0,0]} \left(\frac{1}{\sin \mathcal{A}_0}\right)$,
where $\alpha \in [-\pi/2, +\pi/2]$, $\beta \in [0,\pi)$ and $w = \pm \sqrt{\cos(\alpha)}$.
Writing $q'$ in the Heisenberg group as $[x'+iy',t']$, we have
\[
x' = \frac{1}{\sin \mathcal{A}_0} \cdot w \cdot \cos\left(-\frac{\alpha}{2}+\beta\right),
\quad
y' = \frac{1}{\sin \mathcal{A}_0} \cdot w \cdot \sin\left(-\frac{\alpha}{2}+\beta\right),
\quad
t' = \frac{1}{\sin^2 \mathcal{A}_0} \sin(\alpha).
\]
Let $q = [x+iy, t]$.
Then
\begin{align*}
x &= \frac{1}{\sin \mathcal{A}_0} \cdot w \cdot \cos\left(-\frac{\alpha}{2}+\beta\right) + \sigma \cdot \cot \mathcal{A}_0,
\qquad
y = \frac{1}{\sin \mathcal{A}_0} \cdot w \cdot \sin\left(-\frac{\alpha}{2}+\beta\right), \\
t &= \frac{1}{\sin^2 \mathcal{A}_0} \cdot \sin \alpha
- 2 \sigma \cdot \cot \mathcal{A}_0 \cdot \frac{1}{\sin \mathcal{A}_0} \cdot w \cdot \sin\left(-\frac{\alpha}{2}+\beta\right).
\end{align*}
Now define $[X + iY, T] \coloneqq T(k,\mathcal{A}) (q) = [u(k,\mathcal{A}) + i v(k,\mathcal{A}), 0] \cdot [x + iy, t]$.
We obtain
\(
X = x + u(k,\mathcal{A})
\),
\(
Y = y + v(k,\mathcal{A})
\)
and
\(
T = t + 2 \left( x \cdot v(k,\mathcal{A}) - y \cdot u(k,\mathcal{A}) \right)
\),
as desired.
\end{proof}

\input{text/sphere_sphere/top_meets_bottom}

\input{text/sphere_sphere/top_meets_top}

%% file: text/sphere_sphere/top_meets_bottom.tex
\subsection{Top meets bottom}

\begin{proposition}
\label{proposition::[-cot,0]-vs-trans[+cot,0]}
For $\mathcal{A} \in (0, \pi]$ and an integer $k \neq 0$, consider the Cygan spheres
\[
S_1 \coloneqq
S_{[-\cot \mathcal{A}_0,\,0]} \left(\frac{1}{\sin \mathcal{A}_0}\right)
\qquad\text{and}
\qquad
S_2 \coloneqq
T(k,\mathcal{A}) \left(
S_{[+\cot \mathcal{A}_0,\,0]} \left(\frac{1}{\sin \mathcal{A}_0}\right) \right).
\]
Then the ideal boundaries
$\partial_{\infty} S_1$ and $\partial_{\infty} S_2$ intersect in a single point when $k = 1$
and are disjoint whenever $k \notin \{0,1\}$ and $\mathcal{A} \in (\mathcal{A}_0, \pi]$.
\end{proposition}

\begin{proof}
Suppose that $[X+iY,T] \in \partial_{\infty} S_2$ is given as in Lemma \ref{lemma::points_on_image_sphere}, with $\sigma = +1$.
Define $F$ by $8F / \sin^4 \mathcal{A}_0 = E_{(X,Y,T)}(-\cot \mathcal{A}_0)$.
Then, the point $[X + iY, T]$ lies on $\partial_{\infty} S_1$ if and only if $F = 0$.
We now compute the following quantities:
\begin{align*}
\left( \left(X + \cot \mathcal{A}_0\right)^2 + Y^2\right) \cdot \sin^2 \mathcal{A}_0
=&\,
\left( \cos \alpha + 4(1-k)^2 \cdot \cos^2 \mathcal{A}_0 + 4k^2 + 8k \cdot (1-k)\cdot \cos \mathcal{A}_0 \cdot \cos \mathcal{A}
\right)
\\
&+
4(1-k)\cdot w\cdot \cos \mathcal{A}_0 \cdot \cos\left(-\frac{\alpha}{2}+\beta\right)
\\
&+
4k\cdot w\cdot \cos\left(-\frac{\alpha}{2}+\beta+\mathcal{A}\right),
\\
\left(T - 2Y \cdot \cot \mathcal{A}_0\right) \cdot \sin^2 \mathcal{A}_0
=&\,
\sin \alpha
\\
&+ 4(k-1)\cdot w\cdot\cos \mathcal{A}_0 \cdot \sin\left(-\frac{\alpha}{2}+\beta\right)
\\
&- 4k \cdot w \cdot \sin\left(-\frac{\alpha}{2}+\beta+\mathcal{A}\right).
\end{align*}
Express their squares as
\(
\left(\left(X + \cot \mathcal{A}_0\right)^2 + Y^2\right)^2 \cdot \sin^4 \mathcal{A}_0 = J_1 + w \cdot K_1
\)
and
\(
\left(T - 2Y \cdot \cot \mathcal{A}_0\right)^2 \cdot \sin^4 \mathcal{A}_0
= J_2 + w \cdot K_2
\),
where
\begin{align*}
J_1 =&\,
\left( \cos \alpha + 4(1-k)^2 \cdot \cos^2 \mathcal{A}_0 + 4k^2 + 8k \cdot (1-k)\cdot \cos \mathcal{A}_0 \cdot \cos \mathcal{A}
\right)^2
\\
&+ 16 \cdot (1-k)^2 \cdot \cos \alpha \cdot \cos^2 \mathcal{A}_0 \cdot \cos^2\left(-\frac{\alpha}{2}+\beta\right)
+ 16 \cdot k^2 \cdot \cos \alpha \cdot \cos^2\left(-\frac{\alpha}{2}+\beta+\mathcal{A}\right)
\\
&- 32 \cdot k(k-1) \cdot \cos \alpha \cdot \cos \mathcal{A}_0 \cdot \cos\left(-\frac{\alpha}{2}+\beta\right) \cdot \cos\left(-\frac{\alpha}{2}+\beta+\mathcal{A}\right),
\\
J_2 =&\,
\sin^2 \alpha \\
&+ 16 \cdot (1-k)^2 \cdot \cos \alpha \cdot \cos^2 \mathcal{A}_0 \cdot \sin^2\left(-\frac{\alpha}{2}+\beta\right)
+ 16 \cdot k^2 \cdot \cos \alpha \cdot \sin^2 \left(-\frac{\alpha}{2}+\beta+\mathcal{A}\right)
\\
&- 32 \cdot k(k-1) \cdot \cos \alpha \cdot \cos \mathcal{A}_0 \cdot \sin\left(-\frac{\alpha}{2}+\beta\right) \cdot \sin\left(-\frac{\alpha}{2}+\beta+\mathcal{A}\right), \\
K_1 =&\,
2 \cdot
\left( \cos \alpha + 4(1-k)^2 \cdot \cos^2 \mathcal{A}_0 + 4k^2 + 8k \cdot (1-k)\cdot \cos \mathcal{A}_0 \cdot \cos \mathcal{A}
\right) \\
& \cdot
\left(4k\cdot \cos\left(-\frac{\alpha}{2}+\beta+\mathcal{A}\right) - 4(k-1) \cdot \cos \mathcal{A}_0 \cdot \cos\left(-\frac{\alpha}{2}+\beta\right)
\right),
\\
K_2 =&\,
8 (k-1) \cdot \cos \mathcal{A}_0 \cdot \sin \alpha \cdot \sin\left(-\frac{\alpha}{2}+\beta\right)
- 8 k \cdot \sin \alpha \cdot \sin\left(-\frac{\alpha}{2}+\beta+\mathcal{A}\right).
\end{align*}
Combining these, we obtain
$F = 2 P^2 + 3 P \cdot \cos \alpha + w \cdot B$, where
\begin{align*}
P =&\, k^2 + (1-k)^2 \cos^2 \mathcal{A}_0 + 2k(1-k) \cos \mathcal{A}_0 \cos \mathcal{A} \\
B =&\,
(1-k) \cdot \cos \mathcal{A}_0 \cdot \cos\left(\frac{\alpha}{2}+\beta\right)
+ 4P \cdot (1-k) \cdot \cos \mathcal{A}_0 \cdot \cos\left(-\frac{\alpha}{2}+\beta\right)
\\
&+ k \cdot \cos\left(\frac{\alpha}{2}+\beta+\mathcal{A}\right)
+ 4P \cdot k \cdot \cos\left(-\frac{\alpha}{2}+\beta+\mathcal{A}\right),
\\
=&\,
\Re \left(
\left(e^{i\left(\frac{\alpha}{2}+\beta\right)} + 4P \cdot e^{i \left(-\frac{\alpha}{2}+\beta\right)}\right)
\cdot
\left(
(1-k)\cdot \cos \mathcal{A}_0 + k \cdot e^{i \mathcal{A}}
\right)
\right).
\end{align*}
Therefore, we get
\begin{align*}
F \ge&\, 2 P^2 + 3P \cdot \cos \alpha - \sqrt{\cos \alpha}
\cdot
\left|
e^{i\left( \frac{\alpha}{2} + \beta \right)} + 4P \cdot e^{i \left(-\frac{\alpha}{2} + \beta\right)}
\right|
\cdot
\left|
(1-k) \cdot \cos \mathcal{A}_0 + k \cdot e^{i \mathcal{A}}
\right| \\
=&\, 2 P^2 + 3P \cdot \cos \alpha - \sqrt{\cos \alpha}
\cdot
\left|
e^{i \alpha} + 4P
\right|
\cdot
\left|
(1-k) \cdot \cos \mathcal{A}_0 + k \cdot e^{i \mathcal{A}}
\right| \\
=&\, 2 P^2 + 3P \cdot \cos \alpha - \sqrt{\cos \alpha}
\cdot \sqrt{16P^2 + 8P \cdot \cos \alpha + 1} \cdot \sqrt{P}
\eqqcolon L.
\end{align*}

\begin{claim}
\label{claim::P-quantity}
If $k = 1$, then $P = 1$.
If $k \not\in \{0, 1\}$ and $\mathcal{A} \in (\mathcal{A}_0,\pi)$, then $P > 1$.
\end{claim}

\begin{proof}[Proof of Claim \ref{claim::P-quantity}]
If $k = 1$, then $P = 1$ directly.
Assume that $k \not\in \{0, 1\}$ and $\mathcal{A} \in (\mathcal{A}_0, \pi)$.
Then $k(1-k) < 0$.
As $\mathcal{A}_0 = \pi / n$ with $ n \ge 3$, so $2k(1-k) \cdot \cos \mathcal{A}_0 < 0$.
Therefore, the function
$f(c) \coloneqq k^2 + (1-k)^2 \cdot \cos^2 \mathcal{A}_0 + 2k(1-k) \cdot \cos \mathcal{A}_0 \cdot c$ is strictly decrasing in $c$.
Since $\cos \mathcal{A} < \cos \mathcal{A}_0$,
\[
P = f(\cos \mathcal{A})
> f(\cos \mathcal{A}_0)
= k^2 + \left( (1-k)^2 + 2k (1-k)\right) \cdot \cos^2 \mathcal{A}_0 = 1 + (k^2 - 1) \cdot \sin^2 \mathcal{A}_0 \ge 1,
\]
Thus $P > 1$.
\end{proof}

\begin{claim}
\label{claim::L-quantity}
If $k = 1$, then $L \ge 0$.
If $k \not\in \{0, 1\}$ and $\mathcal{A} \in (\mathcal{A}_0, \pi)$, then $L > 0$.
\end{claim}

\begin{proof}[Proof of Claim \ref{claim::L-quantity}]
We known that $P \ge 1$ by Claim \ref{claim::P-quantity}.
Therefore, the quantity $L > 0$ if and only if
\[
2P^2 + 3P \cdot \cos \alpha
>
\sqrt{\cos \alpha} \cdot
\sqrt{16 P^2 + 8P \cdot \cos a + 1}
\cdot \sqrt{P}
\]
if and only if
\[
\left(2P^2 + 3P \cdot \cos \alpha\right)^2 > \cos \alpha \cdot \left( 16P^2 + 8P \cdot \cos \alpha + 1 \right) \cdot P
\]
if and only if $P (2P - \cos \alpha)^2 - \cos \alpha > 0$.
Similarly, we have $L \ge 0$ if and only if $P(2P - \cos \alpha)^2 - \cos \alpha \ge 0$.
One can observe that, for fixed $P \ge 1$, the function
\(
c \mapsto P(2P - c)^2 - c
\)
is deccrasing in $c \in [0, 1]$.
Hence $P(2P - \cos \alpha)^2 - \cos \alpha \ge P(2P - 1)^2 - 1$, as desired.
\end{proof}

We now examine the two cases.

\textbf{Case $k = 1$.}
Then $P = 1$ and $L \ge 0$.
The condition $F=0$ forces $L = 0$, which gives
\[
\left( 2 + 3 \cdot \cos \alpha \right)^2 = \cos \alpha \cdot (17 + 8\cdot \cos \alpha).
\]
Solving yields $\cos \alpha = 1$, hence $\alpha = 0$.
Substituting back, we obtain $F = 5(1 + w \cdot \cos(\beta + \mathcal{A}))$.
Thus $w = 1$ and $\cos(\beta + \mathcal{A}) = -1$, i.e., $\beta = \pi - \mathcal{A} \in [0, \pi)$.
Therefore the only intersection point is $(\alpha, \beta, w) = (0, \pi - \mathcal{A}, 1)$.

\textbf{Case $k \notin \{0,1\}$ and $\mathcal{A} \in (\mathcal{A}_0,\pi)$.}
Then $P > 1$ and $L > 0$ by the claims.
So $F \ge L > 0$.
Hence $\partial_{\infty} S_1 \cap \partial_{\infty} S_2 = \emptyset$.
\end{proof}

\begin{remark}
One may also examine the limiting case where $k = -1$ and $\mathcal{A} = \mathcal{A}_0$.
In this situation, we have $P = 1$ and $F = 2 + 3 \cos \alpha + w \left( \cos\left(\frac{\alpha}{2}+\beta-\mathcal{A}_0\right) + 4 \cos\left(-\frac{\alpha}{2}+\beta-\mathcal{A}_0\right)\right)$.
The expression $F$ vanishes for $(\alpha,\beta,w) = (0,\mathcal{A}_0,-1)$.
Consequently, the ideal boundaries $\partial_{\infty} S_1$ and $\partial_{\infty} S_2$ touch each other at the limit.
\end{remark}

\iffalse
By symmetry, we also obtain the following proposition.

\begin{proposition}
\label{proposition::[+cot,-]-vs-trans[-cot,0]}
For $\mathcal{A} \in (0, \pi)$ and integer $k \neq 0$, consider the Cygan spheres
\[
S_1 \coloneqq
S_{[+\cot \mathcal{A}_0,\,0]} \left(\frac{1}{\sin \mathcal{A}_0}\right)
\qquad\text{and}\qquad
S_2 \coloneqq
T(k,\mathcal{A}) \left(
S_{[-\cot \mathcal{A}_0,\,0]} \left(\frac{1}{\sin \mathcal{A}_0}\right) \right).
\]
Then the ideal boundaries $\partial_{\infty}S_1$ and $\partial_{\infty}S_2$ intersect in a single point when $k = -1$, and are disjoint whenever $k \notin \{0,-1\}$ and $\mathcal{A} \in (\mathcal{A}_0, \pi)$.
\end{proposition}

\begin{proof}
The result follows directly from Lemma \ref{proposition::[-cot,0]-vs-trans[+cot,0]} by applying the inverse transformation 
\[
T(k,\mathcal{A})^{-1} = T(-k,\mathcal{A})
\]
to both Cygan spheres, which swaps the roles of the two spheres.
\end{proof}
\fi

We conclude with the following consequences.

\begin{corollary}
\label{corollary::top-bottom-tangency}
For $\mathcal{A} \in (0,\pi]$, the isometric spheres
\[
S_{[-\cot \mathcal{A}_0,0]}\left(\frac{1}{\sin \mathcal{A}_0}\right)
\quad\text{and}\quad
T(-1,\mathcal{A})\left(S_{[+\cot \mathcal{A}_0,0]}\left(\frac{1}{\sin \mathcal{A}_0}\right)\right)
\]
always intersect in exactly one boundary point.
\end{corollary}

\begin{proof}
This follows from Propositions~\ref{proposition::[-cot,0]-vs-trans[+cot,0]} and~\ref{proposition::tangency_of_two_cygan_spheres}.
\end{proof}

\begin{corollary}
\label{corollary::A_times}
$\mathcal{A}^{\times} = \mathcal{A}_0$.
\end{corollary}

\begin{proof}
This also follows from Propositions~\ref{proposition::[-cot,0]-vs-trans[+cot,0]}.
\end{proof}

%% file: text/sphere_sphere/top_meets_top.tex
\subsection{Top meets top}

\begin{definition}
For every $\mathcal{A}_0 \in (0, \pi/3]$ and $\sigma \in \{\pm 1\}$, define $\mathcal{A}^\sigma_0 \in (0, \pi]$ to be the minimum angle such that
\[
\partial_{\infty}
S_{[\sigma \cdot \cot \mathcal{A}_0, 0]}\left(
\frac{1}{\sin \mathcal{A}_0}
\right)
\cap
T(-1,\mathcal{A})\left(
\partial_{\infty} S_{[\sigma \cdot \cot \mathcal{A}_0, 0]}\left(
\frac{1}{\sin \mathcal{A}_0}
\right)
\right)
= \emptyset
\]
for each $\mathcal{A} \in (\mathcal{A}^{\sigma}, \pi]$.
\end{definition}

\iffalse
We begin with the initial case \(\mathcal{A}=\pi\).

\begin{lemma}
\label{lemma::top_top_A=PI}
For every $\mathcal{A}_0 \in (0, \pi/3]$ and $\sigma \in \{\pm 1\}$, then
\[
B_{[\sigma \cot \mathcal{A}_0, 0]}\left(\dfrac{1}{\sin \mathcal{A}_0}\right)
\cap
T(-1,\pi)\left(
B_{[\sigma \cot \mathcal{A}_0, 0]}\left(\dfrac{1}{\sin \mathcal{A}_0}\right)
\right) = \emptyset.
\]
\end{lemma}

\begin{proof}
Since $\cos \mathcal{A}_0 \ge 1/2$, we have
$T(-1,\pi) = T_{[u',0]}$ with
$u' = 2(\cos \mathcal{A}_0 + 1) / \sin \mathcal{A}_0 > 2 / \sin \mathcal{A}_0$.
Hence the Cygan balls cannot intersect.
\end{proof}
\fi

The following proposition shows that \(\mathcal{A} > \mathcal{A}^{\sigma}_0\) is a sufficient condition to ensure that the top/bottom surface is disjoint from its image under \(T(k, \mathcal{A})\) for all \(k \in \mathbb{Z} \setminus \{0\}\).

\begin{proposition}
\label{proposition::[cot,0]-vs-trans[cot,0]}
For $\sigma \in \{\pm 1\}$, $\mathcal{A} \in (\mathcal{A}^\sigma_0, \pi]$ and every integer $k \neq 0$,
\[
\partial_{\infty}
S_{[\sigma \cdot \cot \mathcal{A}_0, 0]}\left(
\frac{1}{\sin \mathcal{A}_0}
\right)
\cap
T(k,\mathcal{A})\left(
\partial_{\infty} S_{[\sigma \cdot \cot \mathcal{A}_0, 0]}\left(
\frac{1}{\sin \mathcal{A}_0}
\right)
\right)
= \emptyset.
\]
\end{proposition}

\begin{proof}
By the definition of $\mathcal{A}^\sigma_0$ and applying $T(-1, \mathcal{A})$ to both top/bottom spheres, we get that
\begin{align*}
B_{[\sigma \cdot \cot \mathcal{A}_0, 0]}\left(
\frac{1}{\sin \mathcal{A}_0}
\right)
\cap
T(1,\mathcal{A})\left(
\partial_{\infty} S_{[\sigma \cdot \cot \mathcal{A}_0, 0]}\left(
\frac{1}{\sin \mathcal{A}_0}
\right)
\right)
&= \emptyset, \\
B_{[\sigma \cdot \cot \mathcal{A}_0, 0]}\left(
\frac{1}{\sin \mathcal{A}_0}
\right)
\cap
T(-1,\mathcal{A})\left(
\partial_{\infty} S_{[\sigma \cdot \cot \mathcal{A}_0, 0]}\left(
\frac{1}{\sin \mathcal{A}_0}
\right)
\right)
&= \emptyset.
\end{align*}
For $h \in \Z \setminus \{0\}$,
let
$[X+iY, T] \in T(h, \mathcal{A})\left(
\partial_{\infty} S_{[\sigma \cdot \cot \mathcal{A}_0, 0]}\left(
\frac{1}{\sin \mathcal{A}_0}
\right)
\right)$.
Define $F$ by $8F / \sin^4 \mathcal{A}_0 = E_{(X,Y,T)}(\sigma \cot \mathcal{A}_0)$.
The point $[X + iY, T]$ lies in $B_{[\sigma \cdot \cot \mathcal{A}_0, 0]}\left(
\frac{1}{\sin \mathcal{A}_0}\right)$ if and only if $F \le 0$.
We rewrite $F = F(h)$ as a function with respect to $h \in R$, which satisfies $F''(h) \ge 0$ by Lemma \ref{lemma::E_convexity}.
Since $F(0)=0$ and $F(\pm1)>0$ by hypothesis,
the convexity implies $F(h)>0$ for every real $h$ with $|h|\ge 1$.
In particular, we obtain $F(k)>0$ for the given integer $k\neq0$. Therefore the intersection is empty.
\end{proof}

Henceforth, we focus on \(S_{[\sigma \cot \mathcal{A}_0,0]}(1 / \sin \mathcal{A}_0)\) and its image under \(T(-1,\mathcal{A})\).

\begin{lemma}
\label{lemma::Aplus=Aminus}
For all \(\mathcal{A}_0 \in (0, \pi/3]\), \(\mathcal{A} \in (0, \pi]\) and \(\sigma \in \{\pm 1\}\), there exists an isometry \(Q\) (either holomorphic or anti‑holomorphic) such that
\begin{align*}
Q\bigl( S_{[\sigma \cot \mathcal{A}_0,\, 0]}(1/\sin \mathcal{A}_0) \bigr) &= S_{[0,\, 0]}(1), \\
Q\bigl( T(-1, \mathcal{A}) \cdot S_{[\sigma \cot \mathcal{A}_0,\, 0]}(1/\sin \mathcal{A}_0) \bigr) &= S_{[2 \sqrt{1 + \cos^2 \mathcal{A}_0 - 2 \cos \mathcal{A}_0 \cos \mathcal{A}},\; -8 \cos \mathcal{A}_0 \sin \mathcal{A}]}(1).
\end{align*}
Consequently, \(\mathcal{A}^{+1}_0 = \mathcal{A}^{-1}_0\).
\end{lemma}

\begin{proof}
Translate the centre of \(S_{[\sigma \cot \mathcal{A}_0, 0]}(1/\sin \mathcal{A}_0)\) to the origin via the Heisenberg translation \(T_{[-\sigma \cot \mathcal{A}_0, 0]}\).
This sends \(T(-1, \mathcal{A}) \cdot S_{[\sigma \cot \mathcal{A}_0, 0]}(1/\sin \mathcal{A}_0)\) to the sphere centred at
\begin{align*}
T_{[-\sigma \cot \mathcal{A}_0, 0]} \circ T(-1, \mathcal{A}) &\bigl( [\sigma \cot \mathcal{A}_0, 0] \bigr)
\\
&= [-\sigma \cot \mathcal{A}_0, 0]
\cdot \left[ \frac{2(\cos \mathcal{A}_0 - \cos \mathcal{A})}{\sin \mathcal{A}_0} + i \frac{2\sin \mathcal{A}}{\sin \mathcal{A}_0},\, 0 \right]
\cdot [\sigma \cot \mathcal{A}_0, 0] \\
&= \left[ \frac{2(\cos \mathcal{A}_0 - \cos \mathcal{A})}{\sin \mathcal{A}_0} + i \frac{2\sin \mathcal{A}}{\sin \mathcal{A}_0},\; \frac{8 \sigma \cos \mathcal{A}_0 \sin \mathcal{A}}{\sin^2 \mathcal{A}_0} \right].
\end{align*}
Apply the Heisenberg dilatation \(D_{\sin \mathcal{A}_0}\) to both spheres. They become
\[
S_{[0,0]}(1) \quad\text{and}\quad S_{[2(\cos \mathcal{A}_0 - \cos \mathcal{A}) + 2i \sin \mathcal{A},\; 8 \sigma \cos \mathcal{A}_0 \sin \mathcal{A}]}(1).
\]
Now rotate by \(R_{\theta}\) with \(\theta = -\arg\bigl( 2(\cos \mathcal{A}_0 - \cos \mathcal{A}) + 2i \sin \mathcal{A} \bigr)\). The second sphere becomes
\[
S_{[2\sqrt{(\cos \mathcal{A}_0 - \cos \mathcal{A})^2 + \sin^2 \mathcal{A}},\; 8 \sigma \cos \mathcal{A}_0 \sin \mathcal{A}]}(1).
\]
Notice that \(2\sqrt{(\cos \mathcal{A}_0 - \cos \mathcal{A})^2 + \sin^2 \mathcal{A}} = 2\sqrt{1 + \cos^2 \mathcal{A}_0 - 2\cos \mathcal{A}_0 \cos \mathcal{A}}\).
If \(\sigma = +1\), apply the anti‑holomorphic isometry \([z,t] \mapsto [\overline{z}, -t]\) and the second sphere then becomes
\[
S_{[2\sqrt{1 + \cos^2 \mathcal{A}_0 - 2\cos \mathcal{A}_0 \cos \mathcal{A}},\; -8 \cos \mathcal{A}_0 \sin \mathcal{A}]}(1).
\]
Thus the required isometry \(Q\) exists, proving the lemma.
\end{proof}

Thus we obtain the following simpler expression for \(\mathcal{A}^{\pm 1}_0\).

\begin{proposition}
\label{proposition::express_Asigma}
For \(\mathcal A_0\in(0,\pi/3]\) and \(\sigma=\pm1\), \(\mathcal A_0^\sigma\) is equal to the unique solution \(\mathcal A=\mathcal A_*\) of the equation
\[
\frac{|z+1|^2}{4}=1+3\left(\frac{-\Re z-1}{4}\right)^{2/3},
\]
where
\(
z:=8\cos\mathcal A_0\,e^{i\mathcal A}-4\cos^2\mathcal A_0-5
\),
which always satisfies \(-\Re z-1>0\). Moreover, for every \(\mathcal A\in(0,\mathcal A_0^\sigma]\), the ideal spheres
\[
S_1:=\partial_\infty S_{[\sigma\cot\mathcal A_0,0]}\left(\frac{1}{\sin\mathcal A_0}\right)
\quad\text{and}\quad
S_2:=T(-1,\mathcal A)\left(\partial_\infty S_{[\sigma\cot\mathcal A_0,0]}\left(\frac{1}{\sin\mathcal A_0}\right)\right)
\]
intersect.
\end{proposition}

\begin{proof}
Fix $\mathcal{A}_0 \in (0, \pi/3]$ and $\sigma = \pm 1$.
We split the proof into three steps.

\vspace{1em}
\noindent
\textbf{Step 1:} We show that, for every $\mathcal{A} \in (0, \pi]$, the ideal spheres $S_1$ and $S_2$ are disjoint if and only if $\min\limits_{\alpha \in [-\pi/2,+\pi/2]} E_{\mathcal{A}} (\alpha) > 0$, where
\(
E_{\mathcal{A}}(\alpha) \coloneqq \Bigl( \bigl\lvert z+1-e^{-i \alpha}\bigr\rvert - 2 \sqrt{(-\Re z - 1) \cos \alpha} \Bigr)^2 - 1
\).

By Lemma~\ref{lemma::Aplus=Aminus}, we need to determine those \(\mathcal{A}\) for which the spheres
\[
S_{[0,0]}(1)
\quad\text{and}\quad
S_{[2 \sqrt{1+\cos^2 \mathcal{A}_0-2 \cos \mathcal{A}_0 \cos \mathcal{A}},\; -8 \cos \mathcal{A}_0 \sin \mathcal{A}]}(1)
\]
have disjoint ideal boundaries.
Parametrize a point \(q \in \partial_{\infty} S_{[0,0]}(1)\) by geographic coordinates \((\alpha,\beta,w)\) with \(\alpha \in [-\pi/2,\pi/2]\), \(\beta \in [0,\pi)\) and \(w = \pm \sqrt{\cos \alpha}\).
Its standard lift is
\[
\begin{pmatrix}
-\dfrac{1}{2} e^{-i\alpha} \\[4pt]
w \, e^{i(-\alpha/2 + \beta)} \\[4pt]
1
\end{pmatrix}.
\]
The centre \(c_2\) of the second sphere has the standard lift
\[
\begin{pmatrix}
4 \cos \mathcal{A}_0 \, e^{-i\mathcal{A}} - \cos(2\mathcal{A}_0) - 3 \\[4pt]
2 \sqrt{1 + \cos^2 \mathcal{A}_0 - 2 \cos \mathcal{A}_0 \cos \mathcal{A}} \\[4pt]
1
\end{pmatrix}.
\]
Note that
\(d_{\Cyg}(q,c_2)^4 = \bigl| 2\langle \mathbf{q}, \mathbf{c}_2\rangle \bigr|^2\).
Set \(J + K R w \coloneqq \bigl( |2\langle \mathbf{q}, \mathbf{c}_2\rangle|^2 - 1 \bigr)/8\), where
\begin{align*}
R =&\, \sqrt{1 + \cos^2 \mathcal{A}_0 - 2 \cos \mathcal{A}_0 \cos \mathcal{A}}
= |1 - \cos \mathcal{A}_0 \, e^{i\mathcal{A}}|,
\\
J =&\, 3\cos \alpha - 4\cos \mathcal{A}\cos \mathcal{A}_0 \bigl( \cos \alpha + 2\cos^2 \mathcal{A}_0 + 2 \bigr) \\
&\qquad - 2\cos \mathcal{A}_0 \cos(\alpha+\mathcal{A}) + 3(\cos \alpha + 4)\cos^2 \mathcal{A}_0 + 2\cos^4 \mathcal{A}_0 + 2, \\[4pt]
K =&\, -\cos\Bigl(\frac{\alpha}{2}+\beta\Bigr) + 8\cos \mathcal{A}_0 \cos\Bigl(-\frac{\alpha}{2}+\beta-\mathcal{A}\Bigr)
- 4\cos\Bigl(-\frac{\alpha}{2}+\beta\Bigr)\bigl(1 + \cos^2 \mathcal{A}_0\bigr).
\end{align*}
Recall that \(z = 8 \cos \mathcal{A}_0 \, e^{i\mathcal{A}} - 4\cos^2 \mathcal{A}_0 - 5\).  With this choice, \(J\) and \(K\) simplify to
\[
J = \frac{|z|^2-1}{8} - (1 - 3\cos \alpha)R^2 + 2\cos \mathcal{A}_0 \sin \alpha \sin \mathcal{A},
\quad
K = \Re\Bigl[ e^{i(\alpha/2 - \beta)} \bigl( z + 1 - e^{-i\alpha} \bigr) \Bigr].
\]
Notice that \(J\) does not depend on \(\beta\) or \(w\).
We obtain the tight lower-bound
\[
J + K R w \ge J - R \sqrt{\cos \alpha}\; \bigl| z + 1 - e^{-i\alpha} \bigr|.
\]
Therefore,
\begin{align*}
\min_{q \in \partial_{\infty} S_{[0,0]}(1)} \bigl( d_{\Cyg}(q,c_2)^4 - 1 \bigr)
&= \min_{\alpha,\beta,w} 8(J + K R w) \\
&= \min_{\alpha \in [-\pi/2,\pi/2]} 8\Bigl( J - R \sqrt{\cos \alpha}\; \bigl| z + 1 - e^{-i\alpha} \bigr| \Bigr) \\
&= \min_{\alpha \in [-\pi/2,\pi/2]} E_{\mathcal{A}}(\alpha),
\end{align*}
where the last equality follows from expanding the definitions.

\vspace{1em}
\noindent
\textbf{Step 2:} We show that, for every \(\mathcal{A}\in(0,\pi]\), then
\[
\min_{\alpha \in [-\pi/2,+\pi/2]} E_{\mathcal{A}}(\alpha)>0
\quad
\text{if and only if}
\quad
\frac{|z+1|^2}{4}>1+3\left(\frac{-\Re z-1}{4}\right)^{2/3}.
\]

We observe that
\(
|z+1-e^{-i\alpha}|^2-4(-\Re z-1)\cos\alpha
=|z+1+e^{i\alpha}|^2\ge0
\).
Thus \(E_{\mathcal{A}}(\alpha)>0\) if and only if
\(
|z+1-e^{-i\alpha}|^2>\left(2\sqrt{(-\Re z-1)\cos\alpha}+1\right)^2
\).
This inequality is further equivalent to
\[
|z+1|^2-2(-\Re z-1)\cos\alpha+2\Im z\sin\alpha
-4\sqrt{(-\Re z-1)\cos\alpha}>0.
\]
Since \(\Im z\ge0\), for a fixed value of \(\cos\alpha\), the left-hand side is no larger when \(\alpha\le0\) than when \(\alpha\ge0\). Therefore, setting
\(
c:=\sqrt{\cos\alpha}\in[0,1]
\),
we obtain that
\(
\min\{E_{\mathcal{A}}(\alpha),E_{\mathcal{A}}(-\alpha)\}>0
\)
if and only if
\[
H(c)=H_{\mathcal{A}_0,\mathcal{A}}(c):=
|z+1|^2-2(-\Re z-1)c^2-2\Im z\sqrt{1-c^4}
-4c\sqrt{-\Re z-1}>0.
\]
The critical point \(c_*\) at which \(H'(c_*)=0\) satisfies
\begin{equation}
\label{equation::critical_c_star}
\Im z=
\left(
\frac{-\Re z-1}{c_*^2}
+
\frac{\sqrt{-\Re z-1}}{c_*^3}
\right)
\sqrt{1-c_*^4}.
\end{equation}
Since the right-hand side is strictly decreasing from \(+\infty\) to \(0\) as \(c_*\) goes from \(0\) to \(1\), \(H(c)\) has a unique minimum, attained at the unique \(c_*\in(0,1)\). Substituting \eqref{equation::critical_c_star} into \(H(c_*)\) gives
\[
H(c_*)=
\frac{1}{c_*^6}
\sqrt{-\Re z-1}
\left(\sqrt{-\Re z-1}-2c_*^3\right)
\left[
\left(c_*\sqrt{-\Re z-1}+1\right)^2
+c_*^4
\right].
\]
Hence the minimum \(H(c_*)\) is positive if and only if
\[
c_*<\left(\frac{-\Re z-1}{4}\right)^{1/6}.
\]
Substituting this upper-bound for \(c_*\) into \eqref{equation::critical_c_star}, we obtain the desired equivalence.

\vspace{1em}
\noindent
\textbf{Step 3:} We show that there is a unique $\mathcal{A}_* \in (0, \pi)$ such that
\[
\frac{|z+1|^2}{4}
\begin{cases}
< 1+3\left(\dfrac{-\Re z-1}{4}\right)^{2/3},
& 0<\mathcal A<\mathcal A_*,\\[2mm]
= 1+3\left(\dfrac{-\Re z-1}{4}\right)^{2/3},
& \mathcal A=\mathcal A_*,\\[2mm]
> 1+3\left(\dfrac{-\Re z-1}{4}\right)^{2/3},
& \mathcal A_*<\mathcal A\le\pi.
\end{cases}
\]

Set
\(
x=x(\mathcal A):=\left(1+\cos^2\mathcal A_0-2\cos\mathcal A_0\cos\mathcal A\right)^{1/3}
\)
for every \(\mathcal A\in(0,\pi]\). Consequently, the condition
\(
\dfrac{|z+1|^2}{4}>1+3\left(\dfrac{-\Re z-1}{4}\right)^{2/3}
\)
is equivalent to
\[
F(x):=8(1+\cos^2\mathcal A_0)x^3-3x^2-1-4\sin^4\mathcal A_0>0.
\]
Since
\(
F'(x)=6x\left[4(1+\cos^2\mathcal A_0)x-1\right]
\),
the function \(F\) first decreases and then increases on \(x>0\). As \(F(0)<0\) and \(\lim_{x\to+\infty}F(x)=+\infty\), \(F\) has exactly one positive root. Moreover, \(x\) is strictly increasing in \(\mathcal A\), and
\[
F(x(0))=F\left((1-\cos\mathcal A_0)^{2/3}\right)<0,
\qquad
F(x(\pi))=F\left((1+\cos\mathcal A_0)^{2/3}\right)>0.
\]
This proves the proposition.
\end{proof}

We conclude with the following consequence.

\begin{corollary}
\label{corollary::A_sigma}
For every \(\mathcal{A}_0\in(0,\pi/3]\), the benchmarks \(\mathcal{A}^{+1}\) and \(\mathcal{A}^{-1}\) coincide, which are strictly less than \(\pi\). Moreover, for each \(\sigma\in\{+1,-1\}\) and every \(\mathcal{A}\in(0,\pi]\), the ideal spheres
\[
\partial_\infty S_{[\sigma\cot\mathcal{A}_0,0]}\left(\frac{1}{\sin\mathcal{A}_0}\right)
\quad\text{and}\quad
T(-1,\mathcal{A})\left(\partial_\infty S_{[\sigma\cot\mathcal{A}_0,0]}\left(\frac{1}{\sin\mathcal{A}_0}\right)\right)
\]
are disjoint if and only if \(\mathcal{A}>\mathcal{A}^{\pm1}\).
\end{corollary}

\begin{proof}
By the definition of \(\mathcal{A}_0^\sigma\), together with Proposition~\ref{proposition::[cot,0]-vs-trans[cot,0]}, we have \(\mathcal{A}^\sigma=\mathcal{A}_0^\sigma\) for \(\sigma\in\{+1,-1\}\). Hence \(\mathcal{A}^{+1}=\mathcal{A}^{-1}\), since \(\mathcal{A}_0^{+1}=\mathcal{A}_0^{-1}\) by Lemma~\ref{lemma::Aplus=Aminus}. The remaining assertions follow from Proposition~\ref{proposition::express_Asigma}.
\end{proof}

%% file: text/sphere_cylinder.tex
\section{Sphere-cylinder docking}
\label{section::sphere_cylinder}

This section examines the geometric relationship between $S_{[\cot \mathcal{A}_0,0]}(1/\sin \mathcal{A}_0)$ and the image of $\mathcal{X}_{(-\cot \mathcal{A}_0,+\cot \mathcal{A}_0)}$ under $T(k,\mathcal{A})$.

\input{text/sphere_cylinder/convex}

\input{text/sphere_cylinder/base}

\input{text/sphere_cylinder/technicalities}

%% file: text/sphere_cylinder/convex.tex
\subsection{Convexity reduction}
For any point $[X+iY,T] \in T(k,\mathcal{A})\bigl(\mathcal{X}_{(-\cot\mathcal{A}_0,\,+\cot\mathcal{A}_0)}\bigr)$, define
\(
E \coloneqq E_{(X,Y,T)}(\cot \mathcal{A}_0)
\),
which is positive exactly when the point $[X+iY,T]$ lies outside the closed Cygan ball bounded by 
\(
S_{[\cot\mathcal{A}_0,0]}(1/{\sin\mathcal{A}_0})
\).
By Lemma \ref{lemma::E_convexity}, for a fixed initial point $q_0 = [X_0+iY_0,T_0]$, the function
\[
h \;\mapsto\; E(h) = d_{\Cyg}\bigl(T(h,\mathcal{A})(q_0),\,[\cot\mathcal{A}_0,0]\bigr)^4 - \bigl(1+\cot^2\mathcal{A}_0\bigr)^2
\]
is convex on $\R$. Convexity therefore reduces checking $E(k)>0$ for all integers $|k|\ge 2$ to verifying it for $|k|=1$.
The following proposition shows that this reduction applies to a much larger class of initial points, not only those in the cylinder.

\begin{proposition}
\label{proposition::sphere_cylinder_convexity}
Fix $\mathcal{A}_0 \in (0,\pi/3]$ and $\mathcal{A} \in (\mathcal{A}_0,\pi]$.
Let $q_0 = [X'+iY',T'] \in \mathcal{N}$ satisfy
$|X'| \le 1$, $|Y'| \le 2$ and $|Y' + X'T'/2| \le 1$.
For $k \in \Z$, set $q_k = T(k,\mathcal{A})(q_0)$ and
\[
E(k) = 
d_{\Cyg}\bigl(q_k,\,[\cot\mathcal{A}_0,0]\bigr)^4 - \bigl(1+\cot^2\mathcal{A}_0\bigr)^2.
\]
If $E(\pm 1) > 0$, then $E(k) > 0$ for every $k$ with $|k| \ge 2$.
\end{proposition}

Define
\[
\begin{aligned}
E_1(h) &\coloneqq \bigl( X' - \cot\mathcal{A}_0 - h\, u_{-1} \bigr)^2 + \bigl( Y' - h\, v_{-1} \bigr)^2, \\
E_2(h) &\coloneqq T' + 2\cot\mathcal{A}_0\, Y' + 2h\, \bigl( u_{-1} Y' - v_{-1} X' - v_{-1}\cot\mathcal{A}_0 \bigr),
\end{aligned}
\]
with $u_{-1} = u(-1,\mathcal{A})$ and $v_{-1} = v(-1,\mathcal{A})$.  
Then $E(h) = E_1(h)^2 + E_2(h)^2 - (1 + \cot^2\mathcal{A}_0)^2$.
The proof of Proposition~\ref{proposition::sphere_cylinder_convexity} relies on the following two lemmata.

\begin{lemma}
\label{lemma::E'_1(2)}
The function $E_1$ satisfies $E_1'(2) > 0$ and $E_1'(-2) < 0$.
\end{lemma}

\begin{lemma}
\label{lemma::E_1_et_E'}
If $E_1(2) \le 1 + \cot^2\mathcal{A}_0$, then $E'(1) \ge 0$.  
If $E_1(-2) \le 1 + \cot^2\mathcal{A}_0$, then $E'(-1) \le 0$.
\end{lemma}

\begin{proof}[Proof of Proposition~\ref{proposition::sphere_cylinder_convexity}]
Assume $E(\pm 1) > 0$.  By Lemma~\ref{lemma::E_convexity}, the function $h \mapsto E(h)$ is convex.
We first show that $E(k) > 0$ for all integers $k \ge 2$.
By convexity, for any $n \ge 2$,
\[
E(n) \ge E(1) + (n-1)E'(1).
\]
If $E'(1) \ge 0$, then $E(n) \ge E(1) > 0$ for all $n \ge 2$ and we are done.
If $E'(1) < 0$, then by Lemma~\ref{lemma::E_1_et_E'} we obtain
$E_1(2) > 1 + \cot^2\mathcal{A}_0$.  
Since $E_1$ is strictly convex (because $E_1'' = 2(u_{-1}^2+v_{-1}^2) > 0$), for any $n \ge 2$,
\[
E_1(n) \ge E_1(2) + (n-2)E_1'(2).
\]
Lemma~\ref{lemma::E'_1(2)} yields $E_1'(2) > 0$, so $E_1(n) \ge E_1(2) > 1 + \cot^2\mathcal{A}_0$.
Consequently, $E(n) = E_1(n)^2 + E_2(n)^2 - (1+\cot^2\mathcal{A}_0)^2 > 0$ for all $n \ge 2$.
The case $k \le -2$ follows by symmetry.
\end{proof}

For $\sigma = \pm 1$, we set $E^{(\sigma)}(h) \coloneqq E(\sigma h) = E_{\sigma,1}^2(h)+E_{\sigma,2}^2(h) - (1+\cot^2\mathcal{A}_0)^2$ with $h \ge 0$, where
\begin{align*}
E_{\sigma,1}(h) \coloneqq&\; (X'-\cot\mathcal{A}_0-\sigma h u_{-1})^2 + (Y' - \sigma h v_{-1})^2,\\
E_{\sigma,2}(h) \coloneqq&\; T' + 2 Y' \cot \mathcal{A}_0 + 2 \sigma h (u_{-1} Y' - v_{-1} X' - v_{-1} \cot \mathcal{A}_0).
\end{align*}
Lemma~\ref{lemma::E'_1(2)} and Lemma~\ref{lemma::E_1_et_E'} are therefore consequences of Proposition \ref{proposition::E1(2)_derivative} and Proposition \ref{proposition::E^(sigma)(1)_derivative}, respectively.

\begin{proposition}
\label{proposition::E1(2)_derivative}
Let \(\mathcal{A}_0\), \(\mathcal{A}\) and \(q_0=[X'+iY',T']\) be as in Proposition~\ref{proposition::sphere_cylinder_convexity}.
Let \(\sigma \in \{\pm 1\}\). Then \(E'_{\sigma,1}(1)>0\) for every \(\mathcal{A}_0 \in (0,\pi/4]\), whereas \(E'_{\sigma,1}(2)>0\) holds unconditionally.
\end{proposition}

\begin{proof}
Using \(u_{-1}^2+v_{-1}^2=4+4u_{-1}\cot\mathcal{A}_0\) together with \(|X'|\le1\) and \(|Y'|\le2\), we obtain
\[
E'_{\sigma,1}(h) \ge 2\bigl[u_{-1}\bigl((4h+\sigma)\cot\mathcal{A}_0-1\bigr)+4h-2v_{-1}\bigr]
\]
for all \(h\ge0\). For \(h=1,2\) and \(\sigma=\pm1\), the right-hand side is a function of the two real variables \(\mathcal{A}_0\) and \(\mathcal{A}\). Hence the desired results follow readily.
\end{proof}

\begin{proposition}
\label{proposition::E^(sigma)(1)_derivative}
Let $\mathcal{A}_0$, $\mathcal{A}$ and $q_0=[X'+iY',T']$ be as in Proposition~\ref{proposition::sphere_cylinder_convexity}.
Let $\sigma \in \{ \pm 1 \}$.
Suppose that $E_{\sigma,1}(2) \le 1 + \cot^2 \mathcal{A}_0$. Then $(E^{(\sigma)})'(1) > 0$.
\end{proposition}

\begin{proof}
The hypothesis $E_{\sigma,1}(2) \le 1+\cot^2 \mathcal{A}_0$ implies that $(X',Y')$ lies in the closed disk with center $(\cot \mathcal{A}_0 + 2 \sigma u_{-1}, 2 \sigma v_{-1})$ and radius $\sqrt{1+\cot^2 \mathcal{A}_0} = 1 / \sin \mathcal{A}_0$.
Assume that $v_{-1} \le 2$.
Then $\sin \mathcal{A} \le \sin \mathcal{A}_0$, which forces $\mathcal{A} \ge \pi - \mathcal{A}_0$.
Hence $u_{-1} \ge 4 \cot \mathcal{A}_0$ and therefore $|\cot \mathcal{A}_0 + 2 \sigma u_{-1}| \ge 7 \cot \mathcal{A}_0$.
Since $|X' - (\cot \mathcal{A}_0 + 2 \sigma u_{-1})| \le 1/\sin \mathcal{A}_0$, we obtain
$|X'| \ge |\cot \mathcal{A}_0 + 2 \sigma u_{-1}| - 1/\sin \mathcal{A}_0 \ge 7 \cot \mathcal{A}_0 - 1/\sin \mathcal{A}_0 \ge 5/\sqrt{3} > 1$,
a contradiction. Hence we conclude that
\begin{equation}
\label{equation::convex-(3)}
v_{-1} > 2.
\end{equation}
This further implies that
\[
(2 v_{-1} - 2)^2 \le (2 v_{-1} - |Y'|)^2 \le (2 v_{-1} - \sigma Y')^2 \le 1 + \cot^2 \mathcal{A}_0 - (X' - \cot \mathcal{A}_0 - 2 \sigma u_{-1})^2.
\]
We therefore obtain that
\begin{align}
\label{equation::convex-(4.1)}
(2 v_1 - 2)^2 \le&\, 1 + \cot^2 \mathcal{A}_0,\\
\label{equation::convex-(4.2)}
X' \ge&\, \cot \mathcal{A}_0 + 2 \sigma u_{-1} - \sqrt{1 + \cot^2 \mathcal{A}_0 - (2 v_{-1} - 2)^2},\\
\label{equation::convex-(4.3)}
\cot \mathcal{A}_0 >&\, \sqrt{3}.
\end{align}

If $\sigma = +1$, then $\cot \mathcal{A}_0 + 2 \sigma u_{-1} > 0$. Suppose that $\sigma = -1$ and assume that $\cot \mathcal{A}_0 - 2 u_{-1} \le 0$.
Then one observes (cf. Lemma~\ref{lemma::fct2variables-20260926}~(\RNum{1})) that
\begin{align*}
&\text{dist}_{\R^2}\bigl( [-1,1]\times[-2,2], (\cot \mathcal{A}_0 - 2 u_{-1}, -2 v_{-1}) \bigr)^2 \\
=& \max\{0,|\cot \mathcal{A}_0 - 2 u_{-1}|-1\}^2 + (2 v_{-1} - 2)^2 
> 1 + \cot^2 \mathcal{A}_0.
\end{align*}
This contradicts the fact that $(X',Y')$ lies in the closed disk centered at $(\cot \mathcal{A}_0 - 2u_{-1}, -2v_{-1})$ with radius $\sqrt{1+\cot^2(\mathcal{A}_0)}$.
Hence we conclude that
\begin{equation}
\label{equation::convex-(5)}
\cot \mathcal{A}_0 + 2 \sigma u_{-1} > 0.
\end{equation}

We further claim that
\begin{equation}
\label{equation::convex-(6)}
(\cot \mathcal{A}_0 + 2 \sigma u_{-1})^2 + (2 v_{-1} - 2)^2 > 4 + \cot^2 \mathcal{A}_0.
\end{equation}
This is an inequality in two real variables $(\mathcal{A}_0, \mathcal{A}) \in (0, \pi/3] \times (\mathcal{A}_0, \pi]$.
Indeed, it holds when $\sigma = 1$ under the condition $v_{-1} > 2$ from (\ref{equation::convex-(3)}) and it holds when $\sigma = -1$ under the condition $(2 v_{-1} - 2)^2 \le 1 + \cot^2 \mathcal{A}_0$ from (\ref{equation::convex-(4.1)}).

By (\ref{equation::convex-(4.2)}) and (\ref{equation::convex-(6)}), one easily observes that
\begin{align}
X'
&\ge \cot \mathcal{A}_0 + 2 \sigma u_{-1} - \sqrt{1 + \cot^2 \mathcal{A}_0 - (2 v_{-1} - 2)^2} \nonumber \\
&= \dfrac{(\cot \mathcal{A}_0 + 2 \sigma u_{-1})^2 + (2 v_{-1} - 2)^2 - (1 + \cot^2 \mathcal{A}_0)}{\cot \mathcal{A}_0 + 2 \sigma u_{-1} + \sqrt{1 + \cot^2 \mathcal{A}_0 - (2 v_{-1} - 2)^2}} \nonumber \\
&\ge \dfrac{3}{\cot \mathcal{A}_0 + 2 \sigma u_{-1} + \sqrt{1 + \cot^2 \mathcal{A}_0 - (2 v_{-1} - 2)^2}} > 0.
\label{equation::convex-(7.1)}
\end{align}
Multiplying by $\cot \mathcal{A}_0 + \sigma u_{-1}$ (which is positive by (\ref{equation::convex-(5)})) and using $1 + \cot^2 \mathcal{A}_0 \ge (2 v_{-1} - 2)^2$ from (\ref{equation::convex-(4.1)}) together with $2 v_{-1} - 2 > 0$ from (\ref{equation::convex-(3)}), we obtain
\begin{equation}
\label{equation::convex-(7.2)}
(\cot \mathcal{A}_0 + \sigma u_{-1}) X' > \dfrac{3 (\cot \mathcal{A}_0 + \sigma u_{-1})}{\cot \mathcal{A}_0 + 2 \sigma u_{-1} + \sqrt{1 + \cot^2 \mathcal{A}_0}}
\ge 1.
\end{equation}
The last inequality is given by the following:
the middle term is $\ge 1$ if and only if $2 \cot \mathcal{A}_0 + \sigma u_{-1} \ge \sqrt{1 + \cot^2 \mathcal{A}_0}$.
If $\sigma = +1$, then $2 \cot \mathcal{A}_0 + u_{-1} \ge 2 \cot \mathcal{A}_0 > \sqrt{1 + \cot^2 \mathcal{A}_0}$.
If $\sigma = -1$, then $u_{-1} < \cot \mathcal{A}_0 / 2$ by (\ref{equation::convex-(5)}), which gives $2 \cot \mathcal{A}_0 - u_{-1} > \frac{3}{2} \cot \mathcal{A}_0$.
We already have $\cot \mathcal{A}_0 > \sqrt{3}$ from (\ref{equation::convex-(4.3)}), so $\mathcal{A}_0 \in (0,\pi/6)$ and $\frac{3}{2} \cot \mathcal{A}_0 > \sqrt{1 + \cot^2 \mathcal{A}_0}$. Hence $(\cot \mathcal{A}_0 + \sigma u_{-1}) X' > 1$ in both cases.

Applying $Y' \le 2$ and the lower-bound for $X'$ from (\ref{equation::convex-(4.2)}) yields
\[
u_{-1} Y' - v_{-1} X' - v_{-1} \cot \mathcal{A}_0 
\le 2 u_{-1} - v_{-1} \Bigl(
2 \cot \mathcal{A}_0
+ 2 \sigma u_{-1} - \sqrt{1 + \cot^2 \mathcal{A}_0 - (2 v_{-1} - 2)^2}
\Bigr).
\]
The right-hand side is at most $-6$ under the conditions
$\mathcal{A} \in (\mathcal{A}_0,\pi - \mathcal{A}_0]$ from (\ref{equation::convex-(3)})
and $(2 v_{-1} - 2)^2 \le 1 + \cot^2 \mathcal{A}_0$ from (\ref{equation::convex-(4.1)}).
So
\begin{equation}
\label{equation::convex-(8)}
u_{-1} Y' - v_{-1} X' - v_{-1} \cot \mathcal{A}_0 \le -6.
\end{equation}

From $|Y'+X'T'/2| \le 1$ we obtain
\[
\sigma E_{\sigma,2}(1) \le
2 \Bigl(-\dfrac{1}{X'} + \cot \mathcal{A}_0 + \sigma u_{-1}\Bigr) (\sigma Y')
+ \dfrac{2}{X'} - 2 v_{-1} (X' + \cot \mathcal{A}_0),
\]
where the right-hand side is a linear expression in $\sigma Y'$ whose leading coefficient is positive by (\ref{equation::convex-(7.2)}).
Hence $\sigma E_{\sigma,2}(1)$ is maximized when $\sigma Y' = 2$, giving
\begin{equation}
\label{equation::convex-(9)}
\sigma E_{\sigma,2}(1) \le -4 \sqrt{v_{-1}} + 4 (\cot \mathcal{A}_0 + \sigma u_{-1}) - 2 v_{-1} \cot \mathcal{A}_0
\le -4 \sqrt{2}.
\end{equation}
The last inequality is given by the following:
when $\sigma = -1$, the middle side is automatically at most $-4\sqrt{2}$ (cf. Lemma~\ref{lemma::fct2variables-20260926}~(\RNum{3})).
When $\sigma = +1$, it is again at most $-4\sqrt{2}$ (cf. Lemma~\ref{lemma::fct2variables-20260926}~(\RNum{2})), provided that  
\[
\cot \mathcal{A}_0 + 2 u_{-1} - \sqrt{1 + \cot^2 \mathcal{A}_0 - (2 v_{-1} - 2)^2} \le 1
\]
by (\ref{equation::convex-(4.2)}) and $X' \le 1$.

Finally, we investigate the derivative $dE^{(\sigma)}/dh$ at $h = 1$.
By Proposition \ref{proposition::E1(2)_derivative} and (\ref{equation::convex-(4.3)}),
$E'_{\sigma,1}(1) > 0$ always holds.
Since $E'_{\sigma,2}(h) = 2\sigma \bigl( u_{-1} Y' - v_{-1} X' - v_{-1} \cot \mathcal{A}_0 \bigr)$, using (\ref{equation::convex-(8)}) and (\ref{equation::convex-(9)}), we get $E_{\sigma,2}(1) \cdot E'_{\sigma,2}(h) \ge 48 \sqrt{2}$.
Therefore $(E^{(\sigma)})'(1) \ge 96 \sqrt{2} > 0$.
\end{proof}

%% file: text/sphere_cylinder/base.tex
\subsection{Base cases}

The geometric relationship between
\[
S_{[+\cot \mathcal{A}_0, 0]}(1/\sin \mathcal{A}_0)
\quad\text{and}\quad
T(\pm 1, \mathcal{A})
\left(
\mathcal{X}_{(-\cot \mathcal{A}_0, +\cot \mathcal{A}_0)}
\right)
\]
is equivalent to studying
\[
\mathcal{X}_{(-\cot \mathcal{A}_0, +\cot \mathcal{A}_0)}
\quad\text{and}\quad
S(\mathcal{A}_0, \mathcal{A}, k) \coloneqq T(k, \mathcal{A})\left( S_{[+\cot \mathcal{A}_0, 0]}(1/\sin \mathcal{A}_0) \right),
\]
with $k = \pm 1$.
We begin with the initial case \(\mathcal{A}=\pi\).

\begin{lemma}
For every $\mathcal{A}_0 \in (0, \pi/3]$ and $k = \pm 1$, then
\[
\overline{\partial_{\infty} \mathcal{X}_{(-\cot \mathcal{A}_0, +\cot \mathcal{A_0})}}
\cap
\partial_{\infty} S(\mathcal{A}_0, \pi, k) = \emptyset.
\]
\end{lemma}

\begin{proof}
Every point \([X+iY,T]\in \partial_{\infty} S(\mathcal{A}_0,\pi,k)\) satisfies
\[
\left|X-\left(-\frac{2k(\cos \mathcal{A}_0+1)}{\sin \mathcal{A}_0}+\cot \mathcal{A}_0\right)\right|
\le \frac{1}{\sin \mathcal{A}_0}.
\]
Hence \(|X|>1\). By Theorem~\ref{thmx::boundedness}, it cannot lie on the ideal cylinder.
\end{proof}

In general, as \(\mathcal{A}\) decreases from \(\pi\) to \(0\), the first intersection occurs as a point of tangency between \(S(\mathcal{A}_0,\mathcal{A},k)\) and either the top or the bottom slice of \(\partial_{\infty}\mathcal{X}_{(-\cot \mathcal{A}_0,+\cot \mathcal{A}_0)}\).
Thus, we present the following result.

\begin{theorem}
\label{theorem::sphere_cylinder_base}
For all $\mathcal{A}_0 \in (0, \pi/3]$, $\mathcal{A} \in (\mathcal{A}_0, \pi]$, $x \in (-\cot \mathcal{A}_0,+\cot\mathcal{A}_0)$ and $k = \pm 1$, the ideal spheres $\partial_{\infty} S_{[x,0]}(\sqrt{1+x^2})$ and $\partial_{\infty} S(\mathcal{A}_0,\mathcal{A},k)$ has no point of tangency $[X+iY,T]$ such that $dE_{(X,Y,T)}(x) / dx = 0$.
\end{theorem}

\begin{corollary}
\label{corollary::A_dagger}
\(\mathcal{A}^{\dagger,\sigma} \le \max\{\mathcal{A}_0, \mathcal{A}^{\pm 1}\} \) for \(\sigma = \pm 1\).
\end{corollary}

\begin{proof}
This derives from Proposition \ref{proposition::sphere_cylinder_convexity} and
Theorem \ref{theorem::sphere_cylinder_base}.
\end{proof}

We prove Theorem \ref{theorem::sphere_cylinder_base} in the remainder of this subsection.
Assume that $[Z,T]=[X+iY,T]$ is a point of tangency of $\partial_{\infty} S_{[x,0]}(\sqrt{1+x^2})$ and $\partial_{\infty} S(\mathcal{A}_0, \mathcal{A}, k)$ such that $dE/dx = 0$.
Set
\[
G_1(Z,T) \coloneqq
\left|Z - \cot \mathcal{A}_0 - (u+iv)\right|^4 + Q_1^2,
\quad
G_2(Z,T) \coloneqq \left|Z - x\right|^4 + Q_2^2,
\]
where
\[
Q_1 = T - 2 v \cot \mathcal{A}_0 + 2\left[\left(\cot\mathcal{A}_0+u\right) Y - v X\right],
\quad
Q_2 = T + 2 x Y.
\]
Thus, the spheres $\partial_{\infty} S_{[x,0]}(\sqrt{1+x^2})$ and $\partial_{\infty} S(\mathcal{A}_0, \mathcal{A}, k)$ are given by $G_1(Z,T) = 1/\sin^4(\mathcal{A}_0)$ and $G_2(Z,T) = (1+x^2)^2$.
Moreover, there exists some $\lambda \neq 0$ such that $\nabla G_1 = \lambda \nabla G_2$.
We compute the gradients explicitly as follows.
\begin{align*}
\nabla G_1 =&\,
\left[
4 \left|Z - \cot \mathcal{A}_0 - (u+iv)\right|^2
\cdot \left[Z - \cot \mathcal{A}_0 - (u+iv)\right]
+ 4 i \cdot \left(\cot \mathcal{A}_0 + u + iv\right) \cdot Q_1, 2 Q_1
\right], \\
\nabla G_2 =&\,
\left[
4 \left|Z - x\right|^2 \cdot \left(Z - x\right) + 4 i \cdot x \cdot Q_2, 2 Q_2
\right].
\end{align*}
Thus, we obtain $Q_1 = \lambda Q_2$ and
\begin{equation}
\label{equation::lambda_multiply_horizontal}
\left(
\left|
Z - \cot \mathcal{A}_0 - (u+iv)
\right|^2
- i Q_1
\right)
\left(
Z - \cot \mathcal{A}_0 - (u+iv)
\right)
=
\lambda \cdot
\left(
\left|Z - x\right|^2 - i Q_2
\right)
\left(Z - x\right).
\end{equation}
Moreover, we have the following identity:
\begin{equation}
\label{equation::difference_Q2_Q1}
Q_2 - Q_1 = 2 v (\cot \mathcal{A}_0 + x)
+ 2 \Im
\left\{
\left(\cot\mathcal{A}_0 - x + (u + iv)
\right)
\cdot
\overline{
Z - \cot\mathcal{A}_0 - (u + iv)
}
\right\}.
\end{equation}
We first exclude several special cases.

\begin{lemma}
\(\mathcal{A}\neq\pi\).
\end{lemma}

\begin{proof}
Suppose \(\mathcal{A}=\pi\). Then
\(
|(\cot\mathcal{A}_0-x+u+iv)\sin\mathcal{A}_0|>2
\).
Yet
\[
|\cot\mathcal{A}_0-x+u+iv|
\le |Z-x|+|Z-(\cot\mathcal{A}_0+u+iv)|
\le \frac1{\sin\mathcal{A}_0}+\sqrt{1+x^2}
<\frac2{\sin\mathcal{A}_0},
\]
which gives the opposite inequality after multiplying by \(\sin\mathcal{A}_0\), a contradiction.
\end{proof}

\begin{lemma}
Neither \(Q_1\) nor \(Q_2\) vanishes.
\end{lemma}

\begin{proof}
If one vanished, both would, giving \(|Z-x|=\sqrt{1+x^2}\). The vanishing of the derivative \(\partial_x\bigl(G_2-(1+x^2)^2\bigr)\) then forces \(X=0\). Comparing horizontal components in \(\nabla G_1=\lambda\nabla G_2\) gives
\[
\frac{4}{\sin^2\mathcal A_0}(-\cot\mathcal A_0-u,\,Y-v)
=
4(1+x^2)(-x,\,Y).
\]
Hence
\(
\begin{vmatrix}
-\cot\mathcal A_0-u & -x\\
Y-v & Y
\end{vmatrix}
=0
\),
so \(0=Q_2-Q_1=2v(\cot\mathcal A_0+x)\), a contradiction.
\end{proof}

\begin{lemma}
Neither \(Z-\cot\mathcal A_0-(u+iv)\) nor \(Z-x\) vanishes.
\end{lemma}

\begin{proof}
If either vanished, both would vanish, forcing \(v=0\), a contradiction.
\end{proof}

Therefore, we may define angles \(\theta_1, \theta_2 \in (-\pi/2, +\pi/2) \setminus \{0\}\) by
\begin{align*}
\left|Z-\cot\mathcal A_0-(u+iv)\right|^2
&= \frac{\cos\theta_1}{\sin^2\mathcal A_0},
&
Q_1 &= \frac{\sin\theta_1}{\sin^2\mathcal A_0}, \\[2mm]
\left|Z-x\right|^2
&= (1+x^2)\cos\theta_2,
&
Q_2 &= (1+x^2)\sin\theta_2.
\end{align*}
Substituting these into \ref{equation::lambda_multiply_horizontal} and subtracting \(Z - \cot\mathcal{A}_0 - (u+iv)\) yield
\begin{align}
\label{equation::Z-x}
Z - x =&\, 
e^{i(\theta_2 - \theta_1)}
\dfrac{\sin \theta_2}{\sin \theta_1}
\big(
Z - \cot \mathcal{A}_0 - (u+iv)
\big),
\\
\label{equation::c-x+u+iv}
\cot\mathcal{A}_0 - x + (u+iv) =&\, e^{i \theta_2}
\dfrac{\sin(\theta_2-\theta_1)}{\sin \theta_1}
\big(
Z - \cot \mathcal{A}_0 - (u+iv)
\big).
\end{align}
Set \(\phi = |\theta_1|\) and \(\psi = |\theta_2|\).

\begin{lemma}
The absolute angles \(\phi\) and \(\psi\) satisfy \(0<\psi<\phi<\pi/2\).
\end{lemma}

\begin{proof}
By \ref{equation::Z-x} and \ref{equation::c-x+u+iv},
\[
(1+x^2)\cos\psi=(1+x^2)\cos\theta_2
=\frac{\sin^2\theta_2}{\sin^2\theta_1}\frac{\cos\theta_1}{\sin^2\mathcal A_0}.
\]
Consequently,
\[
1>(1+x^2)\sin^2\mathcal A_0
=\frac{\cos\theta_1}{\sin^2\theta_1}\frac{\sin^2\theta_2}{\cos\theta_2}.
\]
This inequality yields \(0<\psi<\phi<\pi/2\).
\end{proof}

\begin{lemma}
The angles
$\theta_1$ and $\theta_2$ have opposite signs.
\end{lemma}

\begin{proof}
Assume \(\operatorname{sgn}(\theta_1)=\operatorname{sgn}(\theta_2)\). Then
\[
\sin\mathcal A_0\sqrt{1+x^2}
+\left|\cot\mathcal A_0-x+u+iv\right|\sin\mathcal A_0
=
\frac{\sqrt{\cos\phi}}{\sin\phi}
\left(
\sin(\phi-\psi)+\frac{\sin\psi}{\sqrt{\cos\psi}}
\right).
\]
Since
\(
\left(\dfrac{\sin t}{\sqrt{\cos t}}\right)'\ge 1
\),
we have
\(
\dfrac{\sin\phi}{\sqrt{\cos\phi}}-\dfrac{\sin\psi}{\sqrt{\cos\psi}}
=
\int\limits_\psi^\phi
\left(\dfrac{\sin t}{\sqrt{\cos t}}\right)'dt
\ge \phi - \psi
\ge \sin(\phi-\psi)
\).
Hence the right-hand side above is at most \(1\). On the other hand, since \(\mathcal A>\mathcal A_0\),
\[
|\cot\mathcal A_0-x+u+iv|\sin\mathcal A_0
>
2\cos\mathcal A_0-(\cot\mathcal A_0+x)\sin\mathcal A_0
\ge
1-\sin\mathcal A_0\sqrt{1+x^2},
\]
which is a contradiction.
\end{proof}

We suppose that \(\theta_1 = \epsilon \phi\) and \(\theta_2 = -\epsilon \psi\) with \(\epsilon \in \{\pm 1\}\).
Define the following functions of \((\phi,\psi)\):
\begin{align*}
B(\phi,\psi) \coloneqq&\,
\dfrac{\cos \phi \sin^2 \psi}{\cos \psi \sin^2 \phi},\\
K(\phi,\psi) \coloneqq&\,
\dfrac{\cos \phi \sin^2(\phi+\psi)}{\sin^2\phi},\\
H(\phi,\psi) \coloneqq&\,
\sin\phi + B(\phi,\psi) \sin \psi + \dfrac{2 \cos\phi \sin(\phi+\psi) \sin\psi}{\sin \phi},\\
J(\phi,\psi) \coloneqq&\, \sin\psi \cot(\phi+\psi).
\end{align*}
We also set \(\delta_1 = (\cot \mathcal{A}_0 - x + u + iv) \sin\mathcal{A}_0\) and \(\delta_2 = (\cot \mathcal{A}_0 + x) \sin \mathcal{A}_0\).
We first notice that \(B(\phi,\psi) = (1+x^2) \sin^2 \mathcal{A}_0 \in (0, 1)\), \(K(\phi,\psi) = |\delta_1|^2\) and \(H(\phi,\psi) > 0\).
Moreover, the difference \ref{equation::difference_Q2_Q1} implies that \(2 \delta_2 v \sin \mathcal{A}_0 = -\epsilon H(\phi,\psi)\).
Therefore, we conclude \(\epsilon = k\) and \(H(\phi,\psi) = 4 \delta_2 \sin \mathcal{A}\).

We now use the derivative hypothesis, which gives
\[
0 = \dfrac{1}{4} \dfrac{\partial}{\partial x}\left(G_2 - (1+x^2)^2\right)
= 
- \Re\left[
(Z - x)(|Z - x|^2 + i Q_2)
\right]
- x(1+x^2).
\]
This is equivalent to \(-x = \Re((Z-x) e^{i \theta_2})\).
The equations \ref{equation::Z-x} and \ref{equation::c-x+u+iv} further imply that \((Z - x) e^{i \theta_2} = \delta_1 (J(\phi,\psi) - ik \sin \psi) / \sin\mathcal{A}_0\).
Using the fact that \(1 - 2 \delta_2 \cos \mathcal{A}_0 + \delta_2^2 = B(\phi,\psi)\), we conclude that
\[
\delta_2^2 = 1 - B(\phi,\psi) + H(\phi,\psi) \sin \psi - 2 J(\phi,\psi) \cdot \delta_2 \Re(\delta_1),
\quad
(\delta_2 \Re(\delta_1))^2 + \dfrac{H(\phi,\psi)^2}{4} = K(\phi,\psi) \delta_2^2.
\]
Fix \((\phi,\psi)\) and consider the variable \(V \coloneqq \delta_2 \Re(\delta_1)\).
We thus obtain a quadratic polynomial in \(V\):
\begin{equation}
\label{equation::quadratic_polynomial_in_V}
V^2 + 2 K(\phi,\psi) J(\phi,\psi) V + \dfrac{H(\phi,\psi)^2}{4}
- K(\phi,\psi) (1 - B(\phi,\psi) + H(\phi,\psi) \sin \psi) = 0.
\end{equation}
For each real root \(V\), we also get \(\delta_2^2 = 1 - B(\phi,\psi) + H(\phi,\psi) \sin \psi - 2 J(\phi,\psi) \cdot V\).
When the value of \(\delta_2^2\) obtained in the above way is non-negative,
we investigate the quantity \(K + \delta_2^2 + 2 \min\{V, 1 - B\}\).

\begin{lemma}
\label{lemma::quantity_ge_4}
The quantity $K + \delta_2^2 + 2 \min\{V, 1 - B\}$ is at least $4$.
\end{lemma}

\begin{proof}
When $k = 1$, we have $u = -2 \cot \mathcal{A}_0 + 2 \cos \mathcal{A} / \sin \mathcal{A}_0$.
Therefore, we get
\(
4 =
\left|
\delta_1 + \delta_2
\right|^2 =
K(\phi,\psi) + \delta_2^2 + 2 V.
\)
Besides, we have $V - (1-B) = 2 \delta_2 (\cos\mathcal{A} - \cos\mathcal{A}_0) < 0$.
Therefore, we obtain $K + \delta_2^2 + 2 \min\{V, 1 - B\} = 4$.

When $k = -1$, we first have $V - (1 - B) = 2 \delta_2 (\cos\mathcal{A}_0 - \cos\mathcal{A}) > 0$.
Besides, we get $\left|\delta_1 - \delta_2 - 2(1-B)/\delta
_2\right|^2 = 4$.
Expanding this result, we obtain that
\[
K(\phi,\psi) + \delta_2^2 + 2(1 - B) - 4 = \dfrac{2}{\delta_2^2}
\big(
V - (1 - B)
\big)
\cdot
\big(
\delta_2^2 + 2(1 - B)
\big)
> 0.
\]
Hence, the quantity in our consideration is at least $4$.
\end{proof}

\begin{lemma}
\label{lemma::quantity_less_4}
The quantity $K + \delta_2^2 + 2 \min\{V, 1 - B\}$ is less than $4$.
\end{lemma}

\begin{proof}
Fix $\tau = \pm 1$.
For every $(\phi,\psi) \in (0, \pi/2)$, we consider the root 
\[
V_{\tau} = (1/2)(-2K(\phi,\psi) J(\phi,\psi) + \tau \sqrt{\text{disc}(p)}),
\]
where $p(V)$ is the quadratic polynomial \ref{equation::quadratic_polynomial_in_V} in $V$.
Take \(\widehat{\delta}_{\tau} = 1 - B(\phi,\psi) + H(\phi,\psi) \sin \psi - 2 J(\phi,\psi) \cdot V_{\tau}\),
which is equal to $\delta_2^2$ when $V_{\tau}$ is real and $\widehat{\delta}_{\tau}$ is non-negative.
We therefore observe that the quantity 
$f_{\tau}(\phi,\psi)=K(\phi,\psi)+\widehat{\delta}_{\tau}+2\min\{V_{\tau},1-B(\phi,\psi)\}$
is less than $4$ (cf. Lemma \ref{lemma::fct2variables-20261012}).
\end{proof}

We now turn to the proof of Theorem \ref{theorem::sphere_cylinder_base}.

\begin{proof}
Assume that \([Z,T]\) is a desired point of tangency. Lemmas \ref{lemma::quantity_ge_4} and \ref{lemma::quantity_less_4} then yield a contradiction.
\end{proof}

%% file: text/sphere_cylinder/technicalities.tex
\subsection{Technicalities}

We collect the technical ingredients used in the previous proofs in this subsection, which can be studied on its own, without any knowledge of complex hyperbolic geometry.

\begin{lemma}
\label{lemma::fct2variables-20260926}
Suppose \(\mathcal{A}_0 \in (0, \pi/3]\) and \(\mathcal{A} \in (\mathcal{A}_0, \pi]\).
Set \(u = 2 (\cos \mathcal{A}_0 - \cos \mathcal{A}) / \sin \mathcal{A}_0\) and \(v = 2 \sin \mathcal{A} / \sin \mathcal{A}_0\).
Then the following (conditional) inequalities in \((\mathcal{A}_0, \mathcal{A})\) hold.
\begin{enumerate}[label=(\roman*)]
\item If \(\cot \mathcal{A}_0 - 2 u \le 0\), then
\(
\max\{0,|\cot \mathcal{A}_0 - 2 u|-1\}^2 + (2 v - 2)^2 
> 1 + \cot^2 \mathcal{A}_0
\).

\item If \(\cot \mathcal{A}_0 + 2 u - \sqrt{1 + \cot^2 \mathcal{A}_0 - (2 v - 2)^2} \le 1\), then
\[
-4 \sqrt{v} + 4 (\cot \mathcal{A}_0 + u) - 2 v \cot \mathcal{A}_0 < -4 \sqrt{2}.
\]

\item The following always holds:
\(
-4 \sqrt{v} + 4 (\cot \mathcal{A}_0 - u) - 2 v \cot \mathcal{A}_0 < -4 \sqrt{2}
\).
\end{enumerate}
\end{lemma}

\begin{figure}[t]
\centering
\begin{minipage}{0.32\textwidth}
 \centering
 \includegraphics[width=\linewidth]{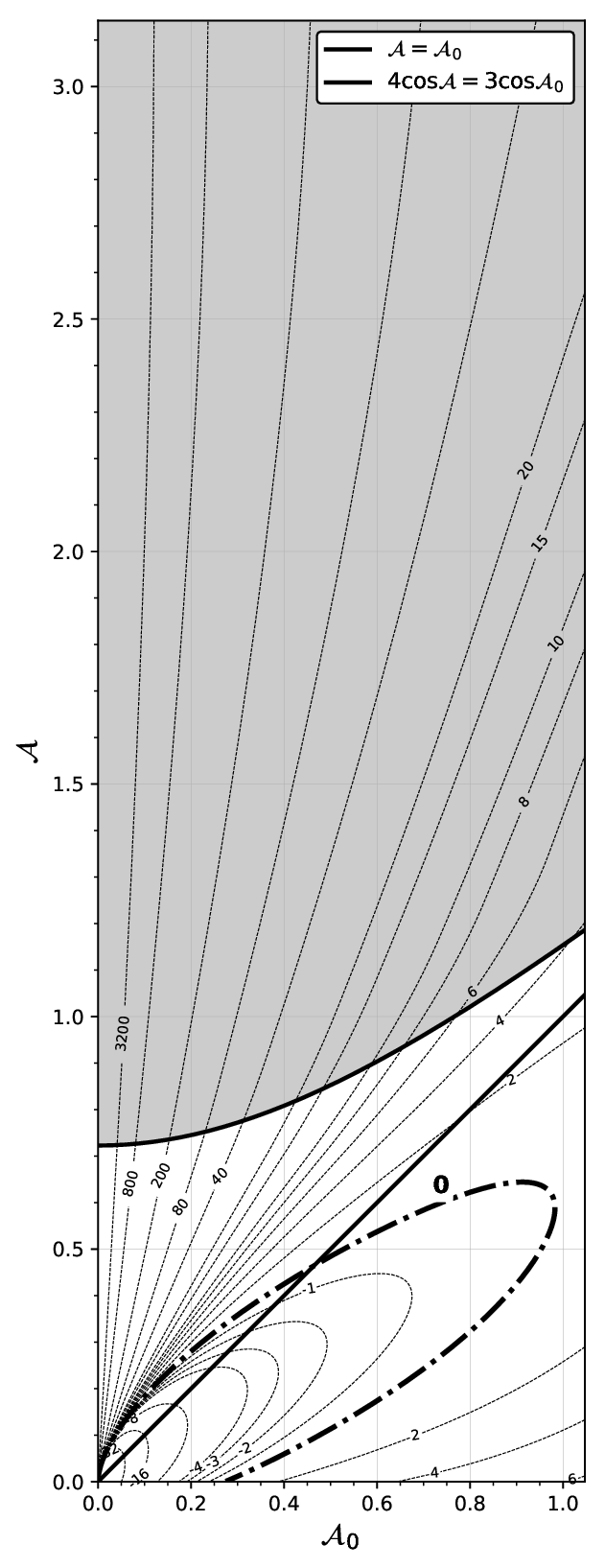}
\end{minipage}
\hfill
\begin{minipage}{0.32\textwidth}
 \centering
 \includegraphics[width=\linewidth]{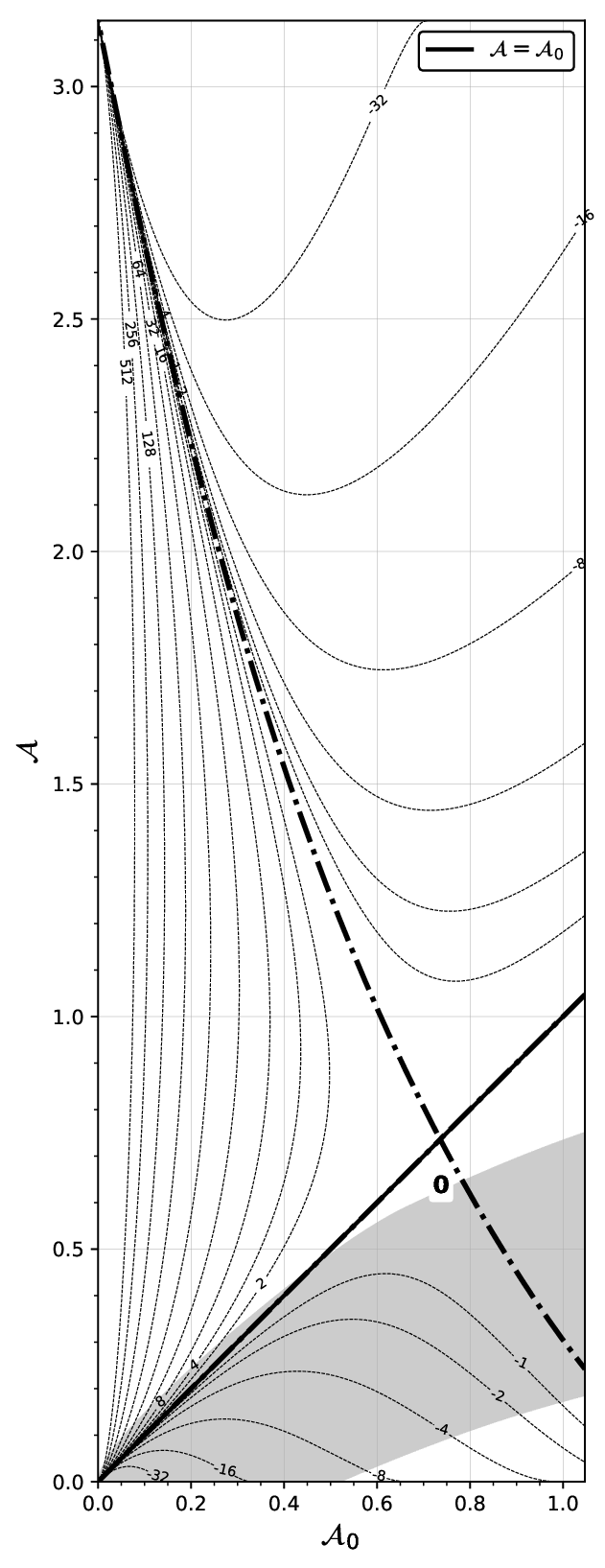}
\end{minipage}
\hfill
\begin{minipage}{0.32\textwidth}
 \centering
 \includegraphics[width=\linewidth]{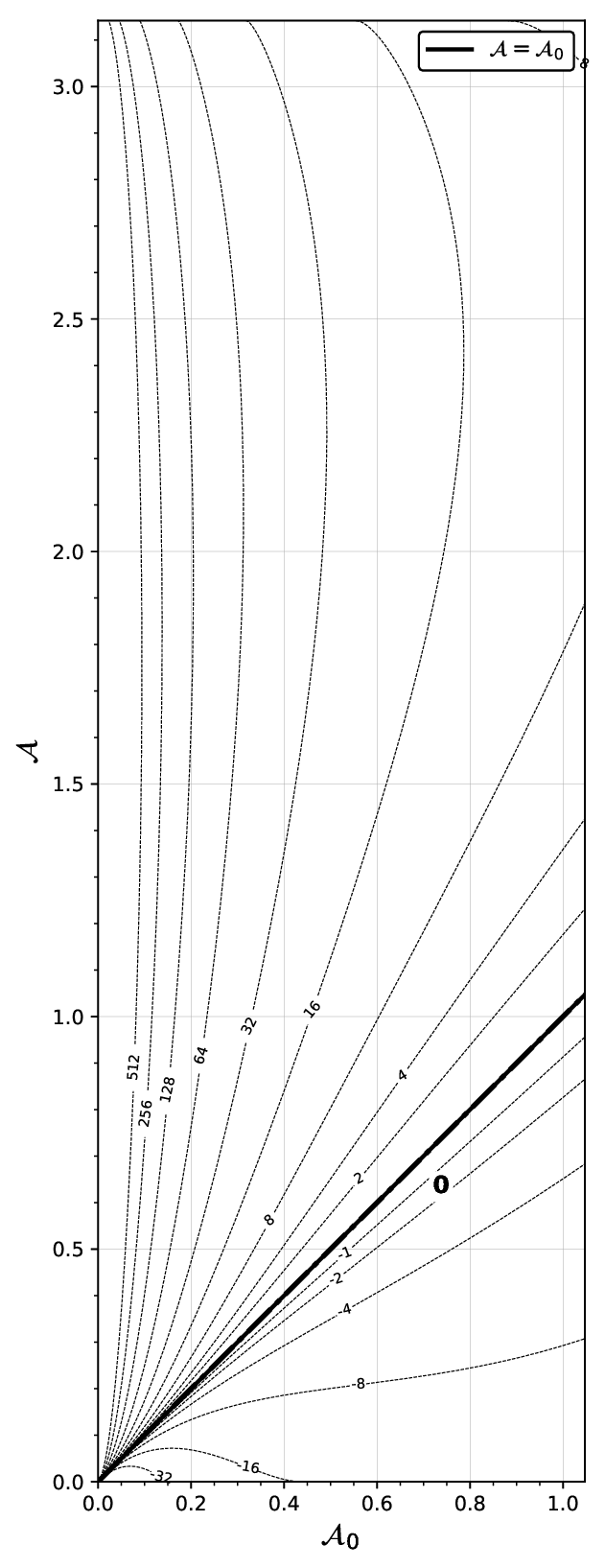}
\end{minipage}

\caption[]{
The left panel displays the contour map of the function
\(
\bigl(\max\{0,\,|\cot \mathcal{A}_0 - 2 u| - 1\}\bigr)^2
+ (2 v - 2)^2 - (1 + \cot^2 \mathcal{A}_0)
\)
in the $(\mathcal{A}_0, \mathcal{A})$-plane, with
$\mathcal{A}_0 \in (0, \pi/3]$ and $\mathcal{A} \in (0, \pi]$.
The reference curves $\mathcal{A} = \mathcal{A}_0$ and $4 \cos \mathcal{A} = 3 \cos \mathcal{A}_0$ are shown as thick solid curves. The grey region above the latter curve corresponds to $\cot \mathcal{A}_0 - 2 u \le 0$.
The zero contour is given as a thick dotted curve.
The middle panel displays the contour map of the function
\(
4 \sqrt{v} - 4(\cot \mathcal{A}_0 + u) + 2 v \cot \mathcal{A}_0 - 4 \sqrt{2}
\).
The zero contour consists of two branches: one is shown as the thick dotted curve, and the other coincides with $\mathcal{A} = \mathcal{A}_0$.
The grey region corresponds to
\(
\cot \mathcal{A}_0 + 2 u - \sqrt{1 + \cot^2 \mathcal{A}_0 - (2 v - 2)^2} \le 1.
\)
The right panel shows the contour map of the function
\(
4 \sqrt{v} - 4(\cot \mathcal{A}_0 - u) + 2 v \cot \mathcal{A}_0 - 4 \sqrt{2}
\),
whose zero contour coincides with \(\mathcal{A} = \mathcal{A}_0\).
}

\label{figure::sphere_cylinder_convexity}
\end{figure}

\begin{proof}
The reader may first examine the contour maps shown in Figure \ref{figure::sphere_cylinder_convexity}.
\begin{enumerate}[label=(\roman*)]
\item The hypothesis is equivalent to \(4 \cos \mathcal{A} \le 3 \cos \mathcal{A}_0\).
We consider the Euclidean vectors
\[
V_1 \coloneqq (\max\{4 \cos \mathcal{A}, 3 \cos \mathcal{A}_0 - \sin \mathcal{A}_0\}, 2 \sin \mathcal{A}_0),
\quad
V_2 \coloneqq (4 \cos \mathcal{A}, 4 \sin \mathcal{A}).
\]
The hypothesis implies that \(\| V_1 \|^2 \le 9 \cos^2 \mathcal{A}_0 + 4 \sin^2 \mathcal{A}_0 < 9\). We also have \(\|V_2\| = 4\).
Therefore, we get
\[
\max\{0, |\cot \mathcal{A}_0 - 2 u| - 1\}^2 + (2v - 2)^2 =
\dfrac{\|V_2 - V_1\|^2}{\sin^2 \mathcal{A}_0}
\ge \dfrac{\left(\|V_2\| - \|V_1\|\right)^2}{\sin^2 \mathcal{A}_0} > \dfrac{1}{\sin^2 \mathcal{A}_0},
\]
as desired.

\item Set \(D \coloneqq 1 + \cot^2 \mathcal{A}_0 - (2 v - 2)^2\).
The hypothesis implies that
\[
2 u \le 1 + \sqrt{D} - \cot \mathcal{A}_0 \le 1 + \sqrt{1+\cot^2\mathcal{A}_0} - \cot \mathcal{A}_0 < 2.
\]
So \(0 < u < 1\).
Using \(u^2 + v^2 = 4 + 4 u \cot \mathcal{A}_0\) and \(\cot \mathcal{A}_0 > 1/4\), we get \(v > 2\).
Consequently, \(0 \le D < \cot^2 \mathcal{A}_0 - 3\), i.e., \(\cot \mathcal{A}_0 > \sqrt{3} > 1\).
We conclude that
\[
0 < \cot \mathcal{A}_0 - 1 < \cot \mathcal{A}_0 + 2 u - 1 \le \sqrt{D} < \sqrt{\cot^2 \mathcal{A}_0 - 3}.
\]
This further implies that \(\cot \mathcal{A}_0 > 2\) and \(v > 2 + u\).
Therefore, we get
\[
\sqrt{v} + \dfrac{\cot \mathcal{A}_0}{2}(v - 2) - u
> \sqrt{2} + \left(\dfrac{\cot \mathcal{A}_0}{2} - 1\right) u > \sqrt{2},
\]
as desired.

\item Rewrite the desired inequality as
\(
\sqrt{v} + u + \left( \dfrac{v}{2} - 1\right) \cot \mathcal{A}_0 > \sqrt{2}
\).
If \(v \ge 2\), then this is immediate.
If \(v < 2\), then \(\sin \mathcal{A} < \sin \mathcal{A}_0\). Thus \(u > 4 \cot \mathcal{A}_0\).
Consequently, we get
\[
\sqrt{v} + u + \left( \dfrac{v}{2} - 1 \right) \cot \mathcal{A}_0 \ge u - \cot \mathcal{A}_0 > 3 \cot \mathcal{A}_0 \ge \sqrt{3} > \sqrt{2}.
\]
\end{enumerate}
\end{proof}

The following lemma, however, will be proved using a computer-assisted proof that is rigorous and reproducible. The main technique in our computation is interval arithmetic, which is used to compute upper-bounds for functions of two real variables.

\begin{lemma}
\label{lemma::fct2variables-20261012}
Fix \(\tau\in\{\pm1\}\).
For \((\phi,\psi)\in (0,\pi/2)^2\),
define the quantities depending on \((\phi,\psi)\):
\[
\begin{aligned}
B&:=\frac{\cos\phi\sin^2\psi}{\cos\psi\sin^2\phi},&
K&:=\frac{\cos\phi\sin^2(\phi+\psi)}{\sin^2\phi},\\
H&:=\sin\phi+B\sin\psi+\frac{2\cos\phi\sin(\phi+\psi)\sin\psi}{\sin\phi},&
J&:=\sin\psi\cot(\phi+\psi).
\end{aligned}
\]
Let
\(
p(V):=V^2+2KJV+\dfrac{H^2}{4}-K(1-B+H\sin\psi)
\)
be a quadratic polynomial in $V$.
Put \(\Delta:=\operatorname{disc}(p)\),
\[
V_\tau:=-KJ+\tau\frac{\sqrt{|\Delta|}}{2},\qquad
\widehat{\delta}_\tau:=1-B+H\sin\psi-2JV_\tau.
\]
Define
\(
f_\tau:=K+\widehat{\delta}_\tau+2\min\{V_\tau,1-B\}
\).
If \(\Delta\ge0\), \(\widehat{\delta}_\tau\ge0\) and $\psi < \phi$, then
\(
f_\tau<4
\).
\end{lemma}

\begin{figure}[t]
\centering
\begin{minipage}{0.48\textwidth}
\centering
\includegraphics[width=\linewidth]{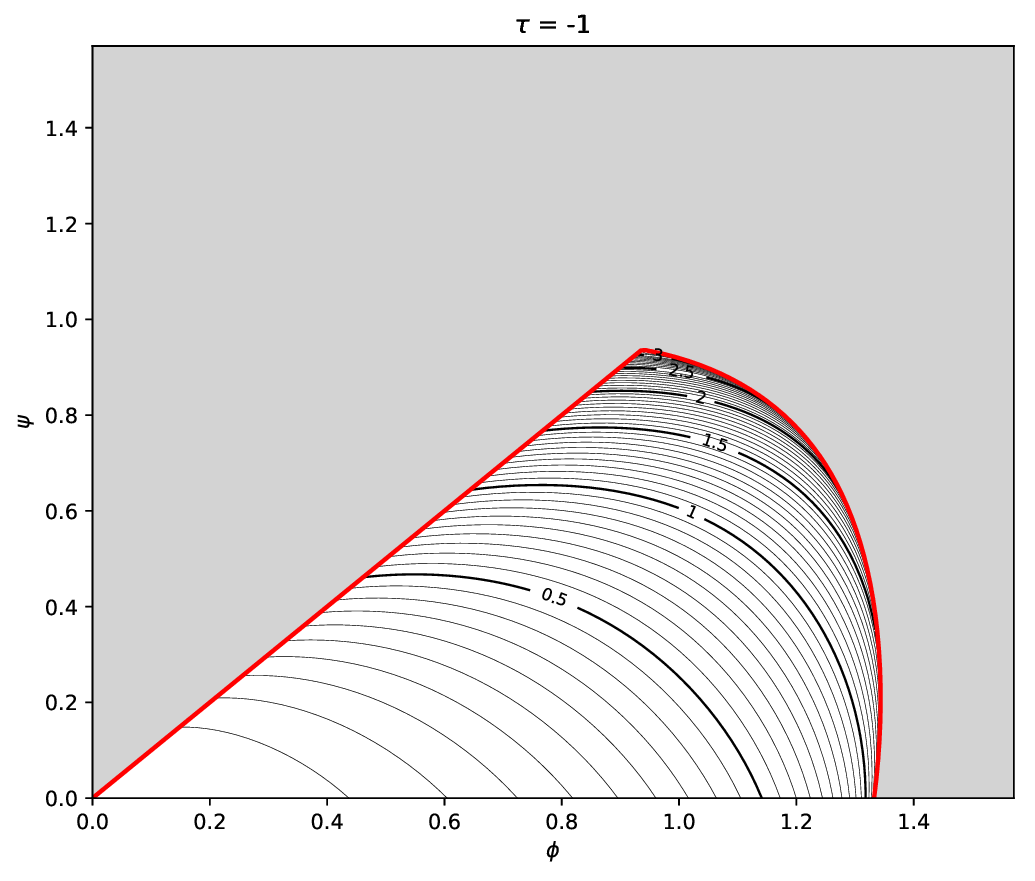}
\end{minipage}
\hfill
\begin{minipage}{0.48\textwidth}
\centering
\includegraphics[width=\linewidth]{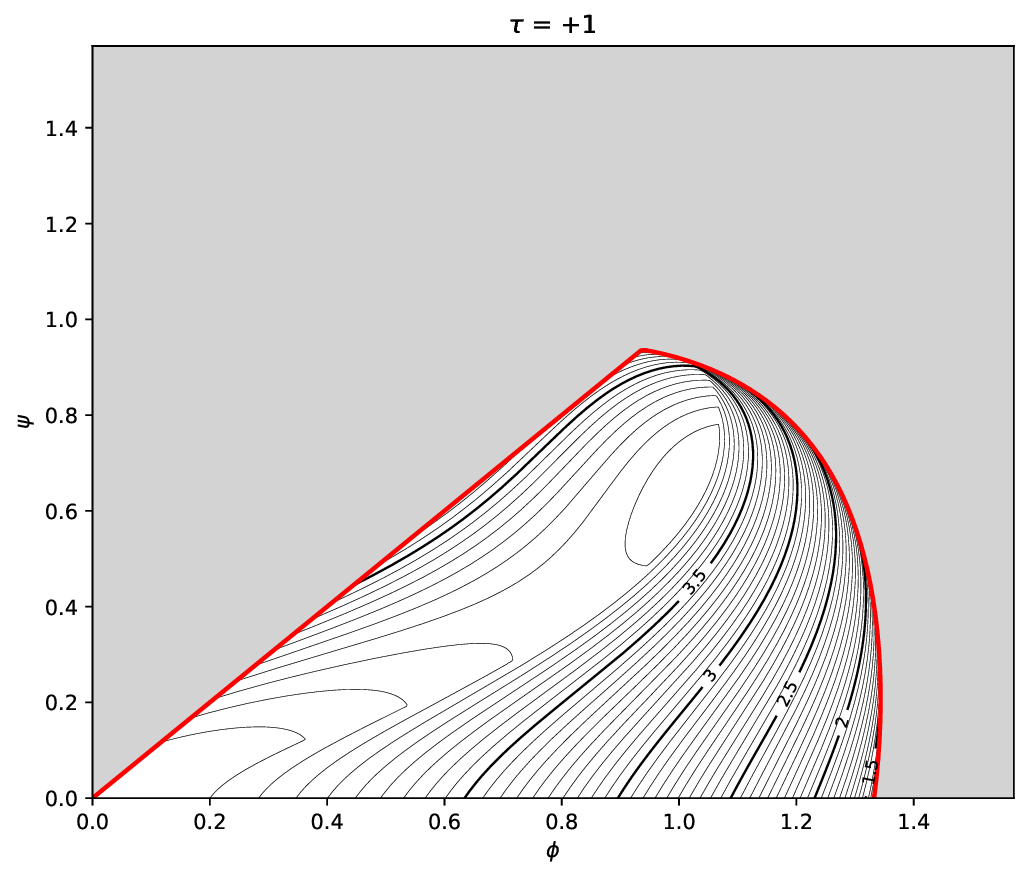}
\end{minipage}
\caption[]{%
Contour plots of \(f_\tau\) as a function of \((\phi,\psi)\) for \(\tau=\pm1\), with \(\phi,\psi\in(0,\pi/2)\). Grey regions indicate where \(\Delta<0\), \(\widehat{\delta}_{\tau}<0\) or \(\psi>\phi\). The figures show that \(f_\tau<4\).
}
\label{figure::sphere_cylinder_base}
\end{figure}

\begin{proof}
The reader may first examine the contour maps shown in Figure \ref{figure::sphere_cylinder_base}.
We split the proof into three cases.

\vspace{1em}

\noindent \textbf{Case 1: \(0 < \psi < \phi < 1/10\).}

Since \(0 \le J \le 1\), we get
\begin{align*}
f_{\tau} =&\, K + \widehat{\delta_{\tau}} + 2 \min\{ V_{\tau}, 1 - B \} \\
\le&\,
K + \widehat{\delta_{\tau}} + 2\left[ J V_{\tau} + (1 - J) (1 - B) \right]
=
K + H \sin \psi + (3 - 2J) (1 - B) \eqqcolon U.
\end{align*}
It suffices to show that \(U < 4\).
Set \(u \coloneqq \tan\left(\dfrac{\phi+\psi}{2}\right)\) and \(z \coloneqq \dfrac{\tan(\psi / 2)}{u}\), which satisfy \(u \in (0, 1/8)\) and \(z \in (0, 1/2)\).
Substituting the half-angle formulas gives
\[
4 - U = 
\dfrac{2 u^2 \left[
(1 - 2z)^2 + u^2 p_1(z) + u^4 p_2(z) + u^6 p_3(z) + u^8 p_4(z)
\right]}{
(1 + u^2) (1-z)^2 (1 - u^2 z^2) (1 + u^2 z)^2 (1 + u^2 z^2)
}
\eqqcolon \dfrac{2 u^2 P(u, z)}{Q(u, z)},
\]
with
\begin{align*}
p_1(z) &= -z^2 (1 + z^2) (4z^2 - 10z + 3), \quad
&p_2(z) &= -z^2 (2 z^5 - 10 z ^3 + z^2 - 8z + 3), \\
p_3(z) &= -z^3 (1 + z^2) (z^3 - 8z + 2), \quad
&p_4(z) &= z^5 (2 z^2 - z + 2).
\end{align*}
When \(z \le 3/8\), we have \(p_1(z) \ge -1\), \(p_2(z) \ge -1\), \(p_3(z) \ge -1\) and \(p_4(z) \ge 0\), hence \(P \ge (1 - 3/4)^2 - u^2 - u^4 - u^6 > 0\).
When \(3/8 \le z < 1/2\), we have
\(p_1(z) \ge 0\), \(p_2(z) \ge 0\), \(p_3(z) \ge 0\) and \(p_4(z) \ge 0\), hence \(P \ge (1 - 2z)^2 > 0\).
Thus we always have $U < 4$.

\vspace{1em}

\noindent \textbf{Case 2: \(\cos \phi \le 1/8\).}

We first get $0 \le \cos \phi / \sin^2 \phi \le (1/8) / (1 - 1/64) < 1/7$.
Using the identity $K(J^2 + \sin^2 \psi) = B \cos \psi$, we rewrite the discriminant as
\begin{align*}
\dfrac{\Delta}{4} =&\,
K^2 J^2 - \left(\dfrac{H^2}{4} - K\left(1 - B + H \sin \psi\right)\right)
= K \left(1 - B\left(1 - \cos \psi\right) \right)
- \left( \dfrac{H}{2} - K \sin \psi \right)^2.
\end{align*}
Since
\begin{align*}
\dfrac{H}{2} - K \sin \psi
=&\,
\dfrac{\sin(\phi + \psi)}{2 \cos \psi} \left(
1 + (1 - 2 \cos \psi) \dfrac{\cos \phi \sin(\phi+\psi) \sin \psi}{\sin^2 \phi}
\right)
\ge \dfrac{\sin(\phi+\psi)}{2}\left(1 - \dfrac{\cos \phi}{\sin^2 \phi}\right)
\\
>&\, \dfrac{3}{7} \sin(\phi+\psi)
\end{align*}
and $B(1 - \cos \psi) > 0$,
we get
\(
\dfrac{\Delta}{4}
< K - \left(\dfrac{3}{7} \sin(\phi+\psi)\right)^2
< \dfrac{-2}{49} \sin^2(\phi+\psi) < 0
\).

\vspace{1em}

\noindent
\textbf{Case 3: $\phi \ge 1/10$ and $\cos \phi > 1/8$.}

Since \(\sin(1/10)>1/11\) and \(1 - \sin(\arccos(1/8)) > 1/128\), it suffices to establish, under the hypotheses of the lemma, the stronger estimate
\[
f_\tau<\frac{3999}{1000}=3.999
\qquad\text{whenever}\qquad
\dfrac{1}{11} \le \sin\phi \le \dfrac{127}{128}.
\]
We verify this estimate using rigorous interval arithmetic.

Set \(x \coloneqq \sin\phi\) and \(y \coloneqq \sin\psi\). Starting from the rectangle
\[
\left[\dfrac{1}{11}, \dfrac{127}{128}\right] \times \left[0, \dfrac{127}{128}\right],
\]
we perform the verification separately for each \(\tau\in\{-1,+1\}\). Each unresolved rectangle is bisected at the midpoint of its longer side. This process continues until every resulting rectangle is either proved to contain no admissible point or assigned a certified upper-bound for \(f_\tau\) strictly below \(3999/1000\).

All rectangle endpoints and subdivision points are rational numbers, represented exactly by the \textit{Fraction} type in \textit{Python}. Function evaluations are performed using \textit{Arb}, through the \textit{python-flint} library, with midpoint precision set to \(160\) bits. The variables \(x,y\) and the derived quantities
\[
\cos\phi,\ \cos\psi,\ B,\ K,\ H,\ J,\ \Delta,\ V_{\tau}, f_{\tau}
\]
are represented by interval enclosures.
We emphasize that all these quantities are well-defined even on the boundary, i.e., they are defined for all \((x,y) \in [1/11, 127/128] \times [0, 127/128]\).
\textit{Arb} accounts for both input uncertainty and rounding error, so these enclosures contain the exact values at every relevant point of the rectangle.
In particular, irrational square roots are rigorously enclosed in intervals that may be slightly wider than the exact mathematical range because of outward rounding.

A rectangle \([a,b]\times[e,f]\) is excluded if \(e\ge b\), since then \(y\ge x\) throughout the rectangle, or if interval arithmetic proves \(\Delta<0\) at every point satisfying \(0<y<x<1\).

We use two complementary upper-bound estimates. The first evaluates the two algebraic branches whose minimum is \(f_\tau\) and takes the smaller of their certified upper-bounds. Near the origin, this evaluation can suffer from substantial interval overestimation. For rectangles on which
\(
0<\phi+\psi\le\pi/2
\)
is certified, since $0\le J\le 1$, we also use the auxiliary upper-bound
\[
f_\tau\le U
=
4-\frac{2u^2P(u,z)}{Q(u,z)}
\]
presented in Case 1.
This expression is evaluated only when the interval enclosure of \(Q(u,z)\) is strictly positive. If the available tests are inconclusive, the rectangle is subdivided. All comparisons of certified upper-bounds with \(3999/1000\) are performed using exact rational arithmetic.

The implementation is available on GitHub: \url{https://github.com/AHdoc/ch-triangles/blob/main/sphere_cylinder_docking.py}.

The computations terminate with no unresolved rectangles. They produce \(173\) boxes for \(\tau=-1\) and \(48{,}322\) boxes for \(\tau=+1\), with corresponding certified upper-bounds approximately
\[
3.996250067103
\qquad\text{and}\qquad
3.998999682346.
\]
In both cases, the exact rational bounds are verified to be strictly less than \(3999/1000\). Together with the analytic estimates in Case 1 and Case 2, this completes the proof of Lemma \ref{lemma::fct2variables-20261012}.
\end{proof}

%% file: text/cylinder_cylinder.tex
\section{Cylinder-cylinder docking}
\label{section::cylinder_cylinder}

In this section, we study the geometric relationship between the infinite cylinder $\mathcal{X}_{(-\infty,+\infty)}$
and the image of 
\(\mathcal{X}_{(-\cot \mathcal{A}_0, +\cot \mathcal{A}_0)}\) under \(T(k,\mathcal{A})\). Since  
\(
T(k,\pi)=T_{[k\cdot u',0]}
\),
where
\(
u'=2(\cos\mathcal{A}_0+1)/\sin\mathcal{A}_0>2
\),
we first obtain that, for \(k\neq 0\), the cylinder \(\mathcal{X}_{(-\cot\mathcal{A}_0,\,+\cot\mathcal{A}_0)}\) is disjoint from the its image under $T(k, \pi)$.
We then prove Theorem \ref{thmx::kick_a_leg}.

\input{text/cylinder_cylinder/second}

\input{text/cylinder_cylinder/first}

\input{text/cylinder_cylinder/A=A0}

%% file: text/cylinder_cylinder/second.tex
\subsection{Second translation falls off}

\begin{proposition}
\label{proposition::second_translation}
For $\mathcal{A}_0 \in (0, \pi/3]$, $\mathcal{A} \in (\mathcal{A}_0, \pi]$ and an integer $k$ with $|k| \ge 2$, the region
\[
D \coloneqq \left\{
[X+iY, T] \in \mathcal{N} ~\middle|~ |X| \le 1,\ |Y| \le 2
\right\}
\]
and its image under $T(k, \mathcal{A})$ do not intersect.
\end{proposition}

\begin{proof}
The image $T(k, \mathcal{A})(D)$ consists of points
\[
\bigl[ X + u(k,\mathcal{A}) + i\bigl(Y + v(k,\mathcal{A})\bigr),\;
T + 2\left( X \cdot v(k,\mathcal{A}) - Y \cdot u(k,\mathcal{A}) \right) \bigr]
\]
with $[X+iY, T] \in D$.
Assume that such a point also lies in $D$.
Then we have $|u(k,\mathcal{A})| \le 2$ and $|v(k,\mathcal{A})| \le 4$.
We will show that they cannot hold simultaneously.

Suppose that $|v(k,\mathcal{A})| \le 4$.
It implies $\dfrac{\sin \mathcal{A}}{\sin \mathcal{A}_0} \le \dfrac{4}{2|k|} \le 1$.
Hence $\pi - \mathcal{A}_0 \le \mathcal{A} < \pi$.
The absolute value $|u(k,\mathcal{A})|$ is strictly increasing for $\pi - \mathcal{A}_0 \le \mathcal{A} \le \pi$.
At $\mathcal{A} = \pi - \mathcal{A}_0$, it attains its minimum
\[
|u(k,\pi - \mathcal{A}_0)| = 2|k|\,\frac{2\cos \mathcal{A}_0}{\sin \mathcal{A}_0}
\ge 8\cot \mathcal{A}_0 \ge 8\cot\frac{\pi}{3} > 4.
\]
Hence $|u(k,\mathcal{A})| \le 2$ cannot hold.
\end{proof}

%% file: text/cylinder_cylinder/first.tex
\subsection{Image cylinders under the first translation}

For convenience, we refer to \(T(-1,\mathcal{A})\) as the first translation.
This subsection proves the followng proposition.

\begin{proposition}
\label{proposition::cylinder-cylinder-base-case}
For $\mathcal{A}_0 \in (0, \pi/3]$, $\mathcal{A} \in (\mathcal{A}_0, \pi]$, then
\[
\partial_{\infty}
\mathcal{X}_{(-\infty,+\infty)}
\cap
T(-1,\mathcal{A})\left(
\partial_{\infty}
\mathcal{X}_{(-\cot \mathcal{A}_0,+\cot \mathcal{A}_0)}
\right)
= \emptyset.
\]
\end{proposition}

\begin{proof}
Recall that \(T(-1,\mathcal{A})\) is the Heisenberg translation \(T_{[u+iv,0]}\), where
\[
u = \frac{2}{\sin \mathcal{A}_0}(\cos \mathcal{A}_0 - \cos \mathcal{A})
\quad
\text{and}
\quad
v = \frac{2}{\sin \mathcal{A}_0}\sin \mathcal{A}.
\]
Assume for contradiction that \([X+iY,T]=T(-1,\mathcal{A})([X'+iY',T'])\) is a point lying in the intersection (this is the only assumption we make in the proof of Proposition~\ref{proposition::cylinder-cylinder-base-case}).
Suppose that, by Proposition~\ref{proposition::cylinder_parameterisation}, the point \([X'+iY',T']\) is parameterised by \((x,\alpha,\epsilon)\) with \(|x|<\cot\mathcal{A}_0\),
i.e.,
\begin{align*}
R =&\, \sqrt{(1+x^2)\cos\alpha-x^2}, \\
X' =&\, \epsilon R \sin \alpha + x(1 - \cos\alpha),
\quad
Y' = \epsilon R \cos \alpha + x \sin \alpha,
\quad
T' = (1 - x^2) \sin \alpha - 2x \epsilon R \cos \alpha.
\end{align*}
By Lemma \ref{lemma::cubic_polynomial_E}, the cubic polynomial \(E_{(X',Y',T')}\) has a double root at \(x\), i.e.,
\[
E_{(X',Y',T')}(x)=E'_{(X',Y',T')}(x)=0.
\]
By Theorem \ref{thmx::boundedness}, we also have
\[
|X'|<\frac45,\quad |X|<\frac45,\quad |Y'|\le\sqrt3,\quad |Y|\le\sqrt3,\quad
|Y'+X'T'/2|\le1,\quad |Y+XT/2|\le1.
\]
The translation implies that
\begin{align}
(X-X',Y-Y',T-T')
&=(u,v,2(X'Y-Y'X)), \nonumber\\
(X-X')^2+(Y-Y')^2
&=4+4(X-X')\cot\mathcal{A}_0. \label{equation::circular_equation_X_Y}
\end{align}
We first exclude the case \(\mathcal{A}=\pi\).

\begin{lemma}
\label{lemma::cylinder-cylinder-AneqPI}
\(\mathcal{A}\neq\pi\).
\end{lemma}

\begin{proof}[Proof of Lemma \ref{lemma::cylinder-cylinder-AneqPI}]
Assume that \(\mathcal{A}=\pi\). Since \(\mathcal{A}_0\le\pi/3\), we get
\(u=2\cot(\mathcal{A}_0/2)\ge 2\sqrt{3}\), \(v=0\).
By Theorem~\ref{thmx::boundedness},
\(
X=X'+u\in[2\sqrt{3}-1,\,2\sqrt{3}+1]
\)
and hence
\(
[X+iY,T]\notin\partial_{\infty}\mathcal{X}_{(-\infty,+\infty)}
\),
which leads to a contradiction.
\end{proof}

From now on, we suppose that \(\mathcal{A}<\pi\). Thus \(X>X'\) and \(Y>Y'\). Before continuing our proof of Proposition~\ref{proposition::cylinder-cylinder-base-case}, we list the following results.

\begin{lemma}
\label{lemma::cylinder-cylinder-bounds_on_Y_Yp}
\(Y-Y'>2\), \(Y>2-\sqrt{3}>0\) and \(Y'<\sqrt{3}-2<-1/4\).
\end{lemma}

\begin{proof}[Proof of Lemma \ref{lemma::cylinder-cylinder-bounds_on_Y_Yp}]
As \(0<X-X'<8/5<2<4\cot\mathcal{A}_0\), we get \(Y-Y'>2\) by \eqref{equation::circular_equation_X_Y}. As \(|Y|<\sqrt{3}\), we further get \(Y>2-\sqrt{3}\) and \(Y'<\sqrt{3}-2\).
\end{proof}

\begin{lemma}
\label{lemma::cylinder-cylinder-X_positive}
\(X>0\).
\end{lemma}

\begin{proof}[Proof of Lemma \ref{lemma::cylinder-cylinder-X_positive}]
Assume that \(X\le 0\). Then \(X'<0\). Therefore, since \(|x|<\cot\mathcal{A}_0\), we get
\[
X'^2+Y'^2+2X'\cot\mathcal{A}_0
=R^2+2X'(x+\cot\mathcal{A}_0)<R^2\le 1.
\]
Substituting
\(
X-X'=-X'\left(1-\frac{X}{X'}\right)
\)
and
\(
1-Y'+\frac{Y'+1}{X'}X
=2-(Y'+1)\left(1-\frac{X}{X'}\right)
\),
equation (\ref{equation::circular_equation_X_Y}) is equivalent to
\begin{align}
(Y-Y')^2 -&\, \left(1-Y'+\frac{Y'+1}{X'}X\right)^2 \nonumber \\
=&\,
\left(1-\frac{X}{X'}\right)
\left(4(Y'+1-X'\cot\mathcal{A}_0)
-\bigl(X'^2+(Y'+1)^2\bigr)\left(1-\frac{X}{X'}\right)\right). \label{equation::equation::circular_equation_X_Y_version2}
\end{align}
Since \(X'^2+Y'^2+2X'\cot\mathcal{A}_0<1\), we get
\(
4(Y'+1-X'\cot\mathcal{A}_0)>2\bigl(X'^2+(Y'+1)^2\bigr)
\).
Therefore, the right-hand side of (\ref{equation::equation::circular_equation_X_Y_version2}) is at least
\[
\left(1-\frac{X}{X'}\right)
\left(1+\frac{X}{X'}\right)
\bigl(X'^2+(Y'+1)^2\bigr)>0.
\]
We also recall that \(Y-Y'>0\), while
\[
1-Y'+\frac{Y'+1}{X'}X
=
\left(1-\frac{X}{X'}\right)(1-Y')+2\frac{X}{X'}>0.
\]
Therefore, we get
\(
Y-Y'>1-Y'+\dfrac{Y'+1}{X'}X
\),
i.e.,
\(
Y>1+\dfrac{Y'+1}{X'}X
\).
Using $T = T' + 2(X'Y-Y'X)$ and $X'T'/2 \ge -Y' - 1$, we get
\begin{align*}
Y + \dfrac{XT}{2} =&\,
Y + X\left(
\dfrac{T'}{2} + X'Y - Y'X
\right)
=
Y (1 + X X')
+ \dfrac{XT'}{2} - Y' X^2 \\
>&\,
\left(1 + \dfrac{Y'+1}{X'}X\right)
(1 + X X')
-
\dfrac{Y'+1}{X'}X
- Y' X^2
= 1 + X(X+X') \ge 1,
\end{align*}
which is a contradiction.
\end{proof}

\begin{lemma}
\label{lemma::cylinder-cylinder-Y_g_1}
\(Y>1\).
\end{lemma}

\begin{proof}[Proof of Lemma \ref{lemma::cylinder-cylinder-Y_g_1}]
We split the proof into two cases.

Assume that $X' \le 0$.
Then $X'^2 + Y'^2 + 2 X' \cot \mathcal{A}_0 \le 1$. Therefore, we get
\begin{align*}
\sqrt{(X - \cot \mathcal{A}_0)^2 + Y^2}
\ge&\,
\sqrt{(X - X' - 2 \cot \mathcal{A}_0)^2 + (Y - Y')^2} - \sqrt{(X'+\cot \mathcal{A}_0)^2 + Y'^2} \\
=&\, 2 \sqrt{1 + \cot^2 \mathcal{A}_0} - \sqrt{(X'+\cot \mathcal{A}_0)^2 + Y'^2} \\
\ge&\, 2 \sqrt{1 + \cot^2 \mathcal{A}_0} - \sqrt{1 + \cot^2 \mathcal{A}_0} = \sqrt{1 + \cot^2 \mathcal{A}_0}.
\end{align*}
Consequently, we get $Y^2 \ge 1 + \cot^2 \mathcal{A}_0 - (X - \cot \mathcal{A}_0)^2 = 1 + X(2 \cot \mathcal{A}_0 - X) > 1$.

Assume that $X' > 0$.
If $Y' > -1$ then $Y > Y' + 2 > 1$.
If $Y' \le -1$, then $Y'+X'T'/2 \ge -1$ implies that $T'/2 \ge 0$.
Therefore, we get
\[
Y + \dfrac{XT}{2} =
\left(Y' + \dfrac{X'T'}{2}\right) + (Y - Y') (1 + X' X) + (X - X')\left(\dfrac{T'}{2} - Y'X\right)
> -1 + 2 \cdot 1 = 1,
\]
which is a contradiction.
\end{proof}

By Theorem~\ref{theorem::conditional_bounds}, we further have
\[
X^2+(Y-1)^2<\frac34
\qquad\text{and}\qquad
Y^2-Y+\frac{XT}{2}<0.
\]
We will later use the following identity repeatedly to show that \(Y^2-Y+XT/2\ge 0\) in all cases, which yields a contradiction:
\begin{align}
4\left(Y^2-Y+\frac{XT}{2}\right)
={}&
3(Y-1)^2
+\Bigl(2(Y'+1)+4X'X\Bigr)(Y-1) \nonumber\\
&+(-4Y'-1)X^2+\left(6X'+4\left(\frac{T'}{2}+\cot\mathcal{A}_0\right)\right)X \nonumber\\
&+4(Y'+1)-(Y'+1)^2-X'^2-4X'\cot\mathcal{A}_0.
\label{equation::Y2-Y+XT/2}
\end{align}

\begin{lemma}
\label{lemma::cylinder-cylinder-T'/2+cotA0}
If $x \ge 0$, then $\dfrac{T'}{2} + \cot \mathcal{A}_0 > 0$.
\end{lemma}

\begin{proof}[Proof of Lemma \ref{lemma::cylinder-cylinder-T'/2+cotA0}]
We first notice that
\(
1 + 2x^2 \ge 
(1 - R^2) (1 + 2 x^2 + R^2) = (1 + x^2)^2 \sin^2 \alpha
\).
By Lemma \ref{lemma::cylinder-cylinder-bounds_on_Y_Yp}, we have $Y' < -1/4$. Therefore, we get
\begin{align*}
\dfrac{T'}{2} + \cot \mathcal{A}_0 =&\,
\dfrac{1}{2} \Bigl(
\left(1+x^2\right) \sin \alpha - 2 x Y'
\Bigr) + \cot \mathcal{A}_0 \\
\ge&\,
\dfrac{1}{2}
\left(
-\sqrt{1 + 2 x^2} - 2 x \cdot \left(-\dfrac{1}{4}\right)
\right)
+ \cot \mathcal{A}_0
=
\dfrac{x}{4} - \dfrac{\sqrt{1+2x^2}}{2} + \cot \mathcal{A}_0 > 0,
\end{align*}
where the last inequality follows from $0 \le x < \cot \mathcal{A}_0$ and
\[
\left( 2 \cot \mathcal{A}_0 + \dfrac{x}{2} \right)^2
-
\left(1 + 2 x^2\right)
=
4 \cot^2 \mathcal{A}_0 - 1 + 2x \left( \cot \mathcal{A}_0 - x \right) + \dfrac{x^2}{4}
> 0.
\]
Hence $T'/2 + \cot \mathcal{A}_0 > 0$.
\end{proof}

Now we return to the proof of Proposition~\ref{proposition::cylinder-cylinder-base-case}. The rest of the proof is split into five cases according to the signs of \(X'\), \(Y'+1\) and \(\sin\alpha\), with each case yielding the contradiction \(Y^2-Y+XT/2\ge 0\). This will complete the proof of Proposition~\ref{proposition::cylinder-cylinder-base-case}.

\vspace{1em}
\noindent\textbf{Case 1: $X' \ge 0$.}

If $Y' < -1$, then, since $Y'+X'T'/2 \ge -1$, we have $X' > 0$ and $T' > 0$. Therefore,
\[
Y^2 - Y + \dfrac{XT}{2} = Y(Y - 1) + \dfrac{X}{2}\left[
T' + 2 \left( X'Y - Y'X \right)
\right] > 0,
\]
which is a contradiction.
From now on, assume that $Y' \ge -1$ without loss of generality.
Our further argument for Case 1 relies on the following result.

\begin{claim}
\label{claim::Case-1_Claim-1}
$T'/2 + \cot \mathcal{A}_0 \ge -X'$.
\end{claim}

\begin{proof}[Proof of Claim \ref{claim::Case-1_Claim-1}]
For $x \ge 0$, this claim follows from Lemma \ref{lemma::cylinder-cylinder-T'/2+cotA0}.
Now suppose that $x < 0$. If $\sin \alpha > 0$, then, since
\[
T' \sin \alpha + 2 x X' \cos \alpha = (1 - \cos \alpha) (1 + R^2),
\]
we get $T' > 0$, so the claim holds.
If $\sin \alpha = 0$, then $(X', Y', T') = (0, -1, 2x)$, and hence the claim follows from $x + \cot \mathcal{A}_0 > 0$.
It remains to consider $\sin \alpha < 0$.
First, $X' \ge 0$ implies that $\epsilon R \in [-1, -x(1 - \cos \alpha) / \sin \alpha]$.
We note that
\[
\dfrac{T'}{2} + X'
= \dfrac{(1-x^2) \sin \alpha}{2} + x (1 - \cos \alpha) + (\epsilon R)\cdot (\sin \alpha - x \cos \alpha),
\]
which is affine in $\epsilon R$.
Its values at the endpoints are
\begin{align*}
\left.
\left(\dfrac{T'}{2} + X'\right)
\right|_{\epsilon R = -1}
=&\,
x - \dfrac{(1 + x^2) \sin \alpha}{2} \ge x, \\
\left.
\left(\dfrac{T'}{2} + X'\right)
\right|_{\epsilon R = -x(1 - \cos \alpha) / \sin \alpha}
=&\,
\dfrac{\sin \alpha}{2} \left( 1 - x^2 \tan^2 \dfrac{\alpha}{2}\right) \ge - \dfrac{1}{2}.
\end{align*}
It follows that $T'/2+X' \ge \min\{x,-1/2\} \ge - \cot \mathcal{A}_0$, proving the claim.
\end{proof}

We return to the proof of Case 1.
We have proved that $X > X'$, $Y-1 > Y'+1 \ge 0$, $-4Y' - 1 > 0$ and, by Claim \ref{claim::Case-1_Claim-1}, $6X' + 4(T'/2 + \cot \mathcal{A}_0) \ge 6X' - 4X' = 2X' \ge 0$.
Now we consider $Y^2 - Y + XT/2$ using the identity \eqref{equation::Y2-Y+XT/2} and get
\begin{align*}
4\left(Y^2-Y+\dfrac{XT}{2}\right)
\ge&\,
3(Y'+1)^2 + \Bigl(
2(Y' + 1) + 4 X'^2
\Bigr) (Y' + 1) \\
&\, 
+ (-4Y'-1) X'^2
+ \left(
6X' + 4 \left(\dfrac{T'}{2} + \cot \mathcal{A}_0\right)
\right) X' \\
&\, + 4(Y'+1) - (Y'+1)^2 - X'^2 - 4 X' \cot \mathcal{A}_0 \\
=&\,
4(Y'+1)^2 + 4(Y'+1) + 8 X'^2 + 4 \dfrac{X'T'}{2} \\
=&\,
4 \left(
2 X'^2 + (Y' + 1)^2 + \left(1 + Y' + \dfrac{X'T'}{2}\right)
\right) \ge 0,
\end{align*}
yielding the desired contradiction.

\vspace{1em}
\noindent\textbf{Case 2: $X' < 0$ and $Y' \le -1$.}

Since $X'^2 + Y'^2 - 2 x X' = (X' - x)^2 + Y'^2 - x^2 = R^2$, we get $2 x X' > 0$ and thus $x < 0$.
Meanwhile, since $Y' \sin \alpha - X' \cos \alpha = x(1 - \cos \alpha)$, we get $Y' \sin \alpha < 0$ and thus $\sin \alpha > 0$.
Applying Theorem \ref{theorem::conditional_bounds} to the reflected point $(-X', -Y', T') \in C_{-x}$ gives $X'^2 + (Y'+1)^2 < 3/4$.
Our further argument for Case 2 relies on the following results.

\begin{claim}
\label{claim::Case-2_Claim-1}
$X^2 + Y^2 - 2 X \cot \mathcal{A}_0 - 1 > 0$.
\end{claim}

\begin{proof}[Proof of Claim \ref{claim::Case-2_Claim-1}]
Indeed, we have $X'^2 + Y'^2 + 2 X' \cot \mathcal{A}_0 = R^2 + 2 X'(x + \cot \mathcal{A}_0) < R^2 \le 1$.
Therefore,
\begin{align*}
\sqrt{(X - \cot \mathcal{A}_0)^2 + Y^2}
\ge&\,
\sqrt{(X - X' - 2 \cot \mathcal{A}_0)^2 + (Y - Y')^2} - \sqrt{(X' + \cot \mathcal{A}_0)^2 + Y'^2} \\
>&\, \sqrt{1 + \cot^2 \mathcal{A}_0}.
\end{align*}
Thus $X^2 + Y^2 - 2 X \cot \mathcal{A}_0 > 1$.
\end{proof}

\begin{claim}
\label{claim::Case-2_Claim-2}
$2(1 - X'^2 - Y'^2 - 2 X' \cot \mathcal{A}_0) - X'^2 - (Y'+1)^2 > 0$.
\end{claim}

\begin{proof}[Proof of Claim \ref{claim::Case-2_Claim-2}]
Indeed, the left-hand side is rewritten as
\[
(1 + \epsilon R) \cdot
\Bigl(
1 + \epsilon R
- 2 (Y' + 1)
+ 2 (1 - \epsilon R) (1 - \cos \alpha)
\Bigr)
- 4 X' (x + \cot \mathcal{A}_0).
\]
Since $|\epsilon R| \le 1$, $Y' + 1 \le 0$, $X' < 0$, and $x + \cot \mathcal{A}_0 > 0$, this quantity is positive.
\end{proof}

\begin{claim}
\label{claim::Case-2_Claim-3}
$T' + X' + (1 - Y') \cot \mathcal{A}_0 > 0$.
\end{claim}

\begin{proof}[Proof of Claim \ref{claim::Case-2_Claim-3}]
Indeed, the left-hand side is equal to
\[
(1 + \epsilon R) (\sin \alpha - x \cos \alpha) + (x + \cot \mathcal{A}_0) (1 - Y'),
\]
which is positive since $|\epsilon R| \le 1$, $x < 0$, $\sin \alpha > 0$, $x + \cot \mathcal{A}_0 > 0$, and $1 - Y' \ge 2$.
\end{proof}

We return to the proof of Case 2. Expanding and regrouping the right-hand side of \eqref{equation::Y2-Y+XT/2} gives
\begin{align*}
4 \left(Y^2 - Y + \dfrac{XT}{2}\right)
=&\,
- 3 Y' X^2 + 4 X' X Y + (Y' + 4) Y^2 \\
&\,
+ (2 Y' - 4) Y + 2 Y'^2 + Y' + 2 + 2 X'^2 \\
&\,
+ \Bigl(
2\left(
1 - X'^2 - Y'^2 - 2 X' \cot \mathcal{A}_0
\right)
- X'^2 - (Y'+1)^2
\Bigr) \\
&\,
+ 2 X \cdot \Bigl(
T' + X' + (1 - Y') \cot \mathcal{A}_0
\Bigr) \\
&\,
+
(-Y' - 1) \cdot
\Bigl(
X^2 + Y^2 - 2 X \cot \mathcal{A}_0 - 1
\Bigr).
\end{align*}
The last three terms are positive by Claim \ref{claim::Case-2_Claim-1}, Claim \ref{claim::Case-2_Claim-2} and Claim \ref{claim::Case-2_Claim-3}.
We further complete two squares and obtain
\begin{align*}
4\left(Y^2 - Y + \dfrac{XT}{2}\right)
>&\, -3 Y' \cdot \left(X - \dfrac{2 X' Y}{3 Y'}\right)^2
+ 2 \cdot \left(Y + Y' + \dfrac{2 X'^2}{3 Y'}\right)^2 \\
&\, +
\dfrac{3 - 3(Y'+1)^2 - 4 X'^2}{-3Y'}
\left( (Y-1)^2 + \dfrac{2X'^2}{-3Y'} \right).
\end{align*}
Since $3 - 3(Y'+1)^2 - 4 X'^2 > 0$, we get the desired contradiction $Y^2 - Y + XT/2 > 0$.

\vspace{1em}
\noindent\textbf{Case 3: $X' < 0$, $Y' > -1$ and $\sin \alpha > 0$.}

We begin with the following result.

\begin{claim}
\label{claim::Case-3_Claim-1}
$T'/2 + \cot \mathcal{A}_0 > -X'/2$.
\end{claim}

\begin{proof}[Proof of Claim \ref{claim::Case-3_Claim-1}]
To prove this claim, we consider the following quantity:
\begin{align*}
\dfrac{-X'}{\sin \alpha}
=&\,
-\epsilon R - x\dfrac{1 - \cos \alpha}{\sin \alpha}
= -\epsilon \sqrt{\cos \alpha - (1 - \cos \alpha)x^2} - x \sqrt{\dfrac{1 - \cos \alpha}{1 + \cos \alpha}} \\
\le&\,
\sqrt{\cos \alpha} + |x| \cdot \sqrt{\dfrac{1 - \cos \alpha}{1 + \cos \alpha}}
\le
\dfrac{1}{2} \left(
\left(1 + \cos \alpha\right)
+
\left(x^2 + \dfrac{1 - \cos \alpha}{1 + \cos \alpha}\right)
\right)
\le 1 + \dfrac{x^2}{2} \le 1 + x^2.
\end{align*}
Since $-1 < Y' < 0$ and $|x| < \cot \mathcal{A}_0$, we get $\cot \mathcal{A}_0 - x Y' > 0$.
Therefore,
\[
T'/2+\cot \mathcal{A}_0
=
\dfrac{1+x^2}{2} \sin \alpha
+ \cot \mathcal{A}_0 - x Y'
> - \dfrac{X'}{2},
\]
as desired.
\end{proof}

We return to the proof of Case 3.
Substituting $T'/2+\cot \mathcal{A}_0 > -X'/2$ into the identity \eqref{equation::Y2-Y+XT/2}, we obtain
\begin{align*}
4\left(Y^2-Y+\frac{XT}{2}\right)
>{}&
3(Y-1)^2
+\Bigl(2(Y'+1)+4X'X\Bigr)(Y-1)
+(-4Y'-1)X^2+4X'X \\
&+4(Y'+1)-(Y'+1)^2-X'^2-4X'\cot\mathcal{A}_0 \\
={}&
3 \left(
(Y - 1) + \dfrac{2 X' X}{3}
\right)^2
+ \dfrac{9 - 4 X'^2}{3}
\left(
X + \dfrac{6 X'}{9 - 4 X'^2}
\right)^2 \\
&\,
- X' \left(
4 \cot \mathcal{A}_0 + X' + \dfrac{12 X'}{9 - 4 X'^2} \right)
\\
&\,
+ (Y' + 1) \cdot
\Bigl(
2 (Y - 1) - 4 X^2 + 4 - (Y' + 1)
\Bigr).
\end{align*}
Since $Y - 1 > Y' + 1 > 0$ and $X \le 1$, the last term is positive.
By $|X'| < 4/5$, the third term is bounded below by $-X' (4 \cot \mathcal{A}_0 - 1844/805) > 0$.
Thus, we get the desired contradiction $Y^2 - Y + XT/2 > 0$.

\vspace{1em}
\noindent\textbf{Case 4: $X' < 0$, $Y' > -1$ and $\sin \alpha < 0$.}

Since $0 < Y' \sin \alpha = X' \cos \alpha + x(1 - \cos \alpha)$, we have $x > 0$; thus, by Lemma \ref{lemma::cylinder-cylinder-T'/2+cotA0}, we also have $T'/2 + \cot \mathcal{A}_0 > 0$.
Since $T' \sin \alpha = (1 - \cos \alpha) (1+R^2) - 2 x X' \cos \alpha > 0$, we have $T' < 0$.
Since
\begin{align*}
0 =&\, E'_{(X',Y',T')}(x)
= -12 X' x^2 + 4(3(X'^2+Y'^2)-1) x + 4(Y'T'-X'(X'^2+Y'^2)) \\
=&\,
\left(
-12 X' x^2 + 4 Y'T' - 4 X'(X'^2 + Y'^2)
\right) +
4 \left(
3 \left(X'^2+Y'^2\right) - 1
\right) x,
\end{align*}
where the first term is positive, we have $X'^2+Y'^2 < 1/3$.
Consequently,
\[
-1/\sqrt{3} < X' < 0,
\quad
Y'+1 > 1 - 1/\sqrt{3} > 1/3 > - X'/\sqrt{3} > 0.
\]
Recall that the right-hand side of \eqref{equation::Y2-Y+XT/2} is a quadratic in $Y - 1$, which is strictly increasing for $Y - 1 \ge Y' + 1$.
Therefore,
\begin{align*}
4\left(Y^2 - Y + \dfrac{XT}{2}\right)
>&\, 
3(Y'+1)^2
+\Bigl(2(Y'+1)+4X'X\Bigr)(Y'+1) \\
&+(-4Y'-1)X^2+6X'X \\
&+4(Y'+1)-(Y'+1)^2-X'^2-4X'\cot\mathcal{A}_0 \\
={}&
4 \left(
(Y'+1) + \dfrac{X'X}{2}
\right)^2
+ 4 (Y' + 1)(1 - X^2) \\
&\, + (3 - X'^2) X^2 + 6 X' X - X'^2 - 4 X' \cot \mathcal{A}_0 \\
>&\,
4 \left(\dfrac{-X'}{\sqrt{3}}\right) (1 - X^2)
+ (3 - X'^2) X^2 + 6 X' X - X'^2 - \dfrac{4}{\sqrt{3}} X' \\
={}&
3 X^2 - X'^2 (X^2 + 1) + X' \left(
6X - \dfrac{8}{\sqrt{3}} + \dfrac{4 X^2}{\sqrt{3}}
\right).
\end{align*}
For fixed $0 < X < 1$, the last expression is concave in $X' \in (-1/\sqrt{3}, 0)$.
Its endpoint values are $3X^2 > 0$ and
\[
3 X^2 - \dfrac{1}{3}(X^2 + 1) - \dfrac{1}{\sqrt{3}} \left(6X - \dfrac{8}{\sqrt{3}} + \dfrac{4X^2}{\sqrt{3}}\right)
= \dfrac{4}{3} X^2 - 2 \sqrt{3} X + \dfrac{7}{3} > 0.
\]
Hence, we get the desired contradiction $Y^2 - Y + XT/2 > 0$.

\vspace{1em}
\noindent\textbf{Case 5: $X' < 0$, $Y' > -1$ and $\sin \alpha = 0$.}

However, this gives $X' = 0$, which is a contradiction.

\vspace{1em}

This completes the proof of Proposition \ref{proposition::cylinder-cylinder-base-case}.
\end{proof}

%% file: text/cylinder_cylinder/A=A0.tex
\subsection{Limiting case \texorpdfstring{$\mathcal{A} = \mathcal{A}_0$}{A = A0}}

Set $\mathcal{X}' \coloneqq \partial_{\infty} \mathcal{X}_{(-\infty,+\infty)}$ and $\mathcal{X}'' \coloneqq T_{[2i,0]}\bigl( \mathcal{X}' \bigr)$.

\begin{proposition}
\label{proposition::intersection_X'_X''}
The sets \(\mathcal{X}'\) and \(\mathcal{X}''\) intersect tangentially along the vertical line
\[
L_{(0,1)} \coloneqq \{ [i, T] \mid T \in \R \}.
\]
\end{proposition}

Recall that the wall \(W \coloneqq \{ [X+iY, T] \mid g(X, Y, T) = 0 \}\), with \(g(X, Y, T) \coloneqq Y + X T / 2 - 1\), contains \(L_{(0,1)}\). We will show that \(W\) separates \(\mathcal{X}'\) and \(\mathcal{X}''\), i.e., \(g(\mathcal{X}') \le 0\) and \(g(\mathcal{X}'') \ge 0\). We will also show that \(\mathcal{X}' \cap W = \mathcal{X}'' \cap W = L_{(0,1)}\).

\begin{proof}[Proof of Proposition \ref{proposition::intersection_X'_X''}]
For \([X+iY,T] \in \mathcal{X}'\), Theorem~\ref{thmx::boundedness} and Lemma~\ref{lemma::M(c,r)<0} give \(g(X,Y,T) \in [-2,0]\), and \(g(X,Y,T) \in \{-2,0\}\) only if \(R=1\). When \(R=1\) (i.e., \(\alpha=0\)), the coordinates reduce to \((X,Y,T)=(0,\epsilon,-2x\epsilon)\), so \(g(X,Y,T)=\epsilon-1\). Hence \([X+iY,T]\in W\) if and only if \(\epsilon=1\).

Every point in \(\mathcal{X}''\) is given by \([X+i(Y+2),T+4X]\) with \([X+iY,T]\in\mathcal{X}'\). Hence
\[
g(X,Y+2,T+4X)
= Y+2+\frac{X(T+4X)}{2}-1
= g(X,Y,T)+2+2X^2
\ge g(X,Y,T)+2.
\]
Thus \(g(X,Y+2,T+4X)\ge 0\).
If \(g(X,Y+2,T+4X)=0\), then \(R=1\) (i.e., \(\alpha=0\)) and \((X,Y+2,T+4X)=(0,\epsilon+2,-2x\epsilon)\), so \(g(X,Y+2,T+4X)=\epsilon+1\). Therefore, the point \([X+i(Y+2),T+4X]\) lies in \(W\) if and only if \(\epsilon=-1\). This completes the proof.
\end{proof}

We now prove Theorem~\ref{thmx::kick_a_leg}.

\begin{proof}[Proof of Theorem~\ref{thmx::kick_a_leg}]
For \(|k|\ge 2\), Proposition~\ref{proposition::second_translation} together with Theorem~\ref{thmx::boundedness} implies that the cylinder \(\mathcal{X}_{(-\cot\mathcal{A}_0,+\cot\mathcal{A}_0)}\) and its image under \(T(k,\mathcal{A})\) have disjoint ideal boundaries.  
If \(k=1\), then applying \(R_{\pi}\) to both \(\mathcal{X}_{(-\cot\mathcal{A}_0,+\cot\mathcal{A}_0)}\) and \(T(1,\mathcal{A})\bigl(\mathcal{X}_{(-\cot\mathcal{A}_0,+\cot\mathcal{A}_0)}\bigr)\) reduces the problem to the case \(k=-1\).  
Thus it remains only to consider \(k=-1\), which is handled by Proposition~\ref{proposition::cylinder-cylinder-base-case}.  
The limiting case is described in Proposition~\ref{proposition::intersection_X'_X''}.
\end{proof}

%% file: text/triangle.tex
\section{Complex hyperbolic \texorpdfstring{$(n,\infty,\infty)$}{(n,∞,∞)}-triangle groups}
\label{section::triangle}

\input{text/triangle/parameterisation}

\input{text/triangle/type_change}

%% file: text/triangle/parameterisation.tex
\subsection{Parameterisation}

For $n \ge 3$ and $\mathcal{A} \in (0,\pi]$, we consider the representation $\rho'_{\mathcal{A}} : T_{n,\infty,\infty} \to \PU(H_2)$ defined by $\rho'_{\mathcal{A}}(\sigma_i) = I'_i$, where
\begin{align*}
I'_1 &=
\begin{bmatrix}
-1 & 0 & 0 \\
0 & 1 & 0 \\
0 & 0 & -1
\end{bmatrix},
\quad
I'_2 =
\begin{bmatrix}
-1 & -2 & 2 \\
0  &  1 & -2 \\
0  &  0 & -1
\end{bmatrix}, \\
I'_3 &=
\begin{bmatrix}
-1 & 0 & 0 \\
2 - 2 \cos\left(\frac{\pi}{n}\right) e^{-i \mathcal{A}} & 1 & 0 \\
2 + 2 \cos\left(\frac{\pi}{n}\right) \Bigl( \cos\left(\frac{\pi}{n}\right) - 2 \cos\mathcal{A} \Bigr) & 2 - 2 \cos\left(\frac{\pi}{n}\right) e^{i \mathcal{A}} & -1
\end{bmatrix}.
\end{align*}
This is a complex hyperbolic triangle representation of type \((n,\infty,\infty)\) with angular invariant \(\mathcal{A}\).
Set $A' \coloneqq I'_1 I'_2$ and $B' \coloneqq I'_2 I'_3$.
Set $\mathcal{A}_0 \coloneqq \pi/n$.
Set $I'_{j,k} \coloneqq I(A'^k B'^j A'^{-k}) = S_{c_{j,k}}(r_{j,k})$ for $j = 1,\ldots,n-1$ and $k \in \Z$.
The aim of this subsection is to prove the following refinement.

\begin{proposition}
\label{proposition::nice_Q_on_I'jk}
There exists an isometry $Q \in \PU(2,1)$ such that $Q(q_{\infty}) = q_{\infty}$ and
\[
Q \left( I'_{j,k} \right) = T_{\mathcal{A}_0}(k,\mathcal{A})
\left(
S_{[-\cot(\pi j / n),0]}(1/\sin(\pi j/n))
\right).
\]
\end{proposition}

\begin{corollary}
\label{corollary::nice_representation}
For $n \ge 3$ and $\mathcal{A} \in (0, \pi]$, there exists a complex hyperbolic representation $\rho_{\mathcal{A}}: T_{n,\infty,\infty} \rightarrow \PU(2,1)$ that maps $\sigma_i$ to $I_i$ and satisfies
\[
I_{j,k} \coloneqq I(A^k B^j A^{-k}) = T_{\mathcal{A}_0}(k, \mathcal{A}) \bigl( S_{[-\cot(\pi j/n),0]} (1/\sin(\pi j/n)) \bigr)
\]
for $j=1,\ldots,n-1$ and $k \in \Z$, where $A \coloneqq I_1 I_2$, $B \coloneqq I_2 I_3$ and $\mathcal{A}_0 = \pi/n$.
\end{corollary}

\begin{proof}
Define $\rho_{\mathcal{A}}(\sigma_i) = Q \rho_{\mathcal{A}}'(\sigma_i) Q^{-1}$.
This corollary follows from Proposition \ref{proposition::nice_Q_on_I'jk}.
\end{proof}

\begin{proof}[Proof of Proposition \ref{proposition::nice_Q_on_I'jk}]
We assume that $\mathcal{A} \in (0, \pi)$.
Set $t \coloneqq \tan(\mathcal{A}/2)$.
The isometric sphere $I'_{j,0}$ is equal to the Cygan sphere $S_{c_{j,0}}(r_{j,0})$, where
\[
c_{j,0} =
\left[
\dfrac{(t+i) + (t-i) \cdot \dfrac{\sin\left( \pi (j-1) / n\right)}{\sin\left( \pi j / n \right)}}{(t+i) + (t-i) \cdot \cos \left(\pi / n\right)}, \,
\dfrac{t \cdot
\dfrac{\sin \left( \pi (j-1) / n \right)}{\sin \left( \pi j / n \right)}}{t^2 \cos^4 \left(\pi / (2n)\right) + \sin^4 \left(\pi / (2n)\right)}
\right]
\]
and
\[
r_{j,0} =
\dfrac{1}{2}
\cdot
\dfrac{\sqrt{t^2+1}\, \sin(\pi / n)}{\sqrt{t^2 \, \cos^4(\pi / (2n)) + \sin^4(\pi/(2n))}}
\cdot
\dfrac{1}{\sin(\pi j / n)}.
\]
Set $\theta \coloneqq 2\pi j/n$, which maps the angles $2 \pi j/n$, for $j = 1,2,\ldots,n-1$, to $\theta \in (0, 2\pi)$.
Set $x \coloneqq -\cot(\pi j/n)$, which maps $2\pi j/n$ to the real parameter $x \in \mathbb{R}$.
Note that $\sin(\pi(j-1)/n) = \sin(\theta/2 - \pi/n)$. We therefore get
\[
\dfrac{\sin(\pi (j-1)/n)}{\sin(\pi j/n)} = \cos \mathcal{A}_0 + x \cdot \sin \mathcal{A}_0.
\]
Consider the Cygan sphere $S_{c_{x,0}^{\natural}}(r_{x,0}^{\natural})$, where
\begin{align*}
r_{x,0}^{\natural} =&
\dfrac{1}{2}
\cdot
\dfrac{\sqrt{t^2+1}\, \sin \mathcal{A}_0}{\sqrt{t^2 \, \cos^4(\mathcal{A}_0/2) + \sin^4(\mathcal{A}_0/2)}}
\cdot \sqrt{1+x^2}, \\
c_{x,0}^{\natural} =&
\left[
\dfrac{(t+i) + (t-i) \cdot (\cos \mathcal{A}_0 + x \sin \mathcal{A}_0)}{(t + i) + (t - i) \cdot \cos \mathcal{A}_0},
\dfrac{t \cdot (\cos \mathcal{A}_0 + x \cdot \sin \mathcal{A}_0)}{t^2 \cdot \cos^4 (\mathcal{A}_0/2) + \sin^4 (\mathcal{A}_0/2)}
\right].
\end{align*}
Therefore, we get $S_{c_{-\cot(\pi j/n),0}^{\natural}}(r_{-\cot(\pi j/n),0}^{\natural}) = S_{c_{j,0}}(r_{j,0})$ and 
\[
c_{0,0}^{\natural} = \left[1, \dfrac{t \cdot \cos \mathcal{A}_0}{t^2 \cdot \cos^4 (\mathcal{A}_0/2) + \sin^4(\mathcal{A}_0 / 2)}\right].
\]
As $c_{j,k} = A^k(c_{j,0}) = T_{[-2k,0]}(c_{j,0})$, we thus write down $c_{x,k}^{\natural}\coloneqq T_{[-2k,0]}(c_{x,0}^{\natural})$:
\[
c_{x,k}^{\natural}
=
\left[
(1-2k)+
\dfrac{(t-i) \cdot x \cdot \sin \mathcal{A}_0}{(t+i)+(t-i)\cdot \cos \mathcal{A}_0},
\,
\dfrac{t\left(\cos\mathcal{A}_0 + (1 - 2k) \cdot x \cdot \sin \mathcal{A}_0\right)}{t^2 \cdot \cos^4 (\mathcal{A}_0/2) + \sin^4(\mathcal{A}_0 / 2)}
\right].
\]
Applying the Heisenberg translation $T_{-c_{0,0}^{\natural}}$ to $I'_{j,k}$, we get
\[
T_{-c_{0,0}^{\natural}}(c_{x,k}^{\natural}) =
\left[
-2k + \dfrac{1}{2}\cdot
\dfrac{(t-i) \cdot x \cdot \sin \mathcal{A}_0}{t \cdot \cos^2(\mathcal{A}_0/2) + i \cdot \sin^2(\mathcal{A}_0/2)},
\,
-2k \cdot
\dfrac{t \cdot x \cdot \sin \mathcal{A}_0}{t^2 \cdot \cos^4(\mathcal{A}_0/2) + \sin^4(\mathcal{A}_0/2)}
\right].
\]
Let $R_{\phi}$ and $D_{\lambda}$ be the Heisenberg rotation and the Heisenberg dilatation such that
\[
e^{i \phi} =
\dfrac{t+i}{\sqrt{t^2+1}} \cdot
\dfrac{t \cdot \cos^2(\mathcal{A}_0/2) + i \cdot \sin^2(\mathcal{A}_0/2)}{\sqrt{t^2 \cdot \cos^4(\mathcal{A}_0/2) + \sin^4(\mathcal{A}_0/2)}},
\quad
\lambda = \dfrac{2}{\sin \mathcal{A}_0} \cdot
\sqrt{\dfrac{t^2 \cdot \cos^4(\mathcal{A}_0/2) + \sin^4(\mathcal{A}_0/2)}{t^2+1}}.
\]
Hence, the image of the centre $\widetilde{c_{x,k}^{\natural}} \coloneqq D_{\lambda} \circ R_{\phi} \circ T_{-c_{0,0}^{\natural}}(c_{x,k}^{\natural})$ is given by
\begin{align*}
\widetilde{c_{x,k}^{\natural}}
=&
\left[
x - \dfrac{4k}{\sin \mathcal{A}_0} \cdot \dfrac{t \cdot \cos^2(\mathcal{A}_0/2) + i \cdot \sin^2(\mathcal{A}_0/2)}{t - i}, \,
- \dfrac{8k}{\sin \mathcal{A}_0} \cdot
\dfrac{t x}{t^2 + 1}
\right]
\\
=&
T_{\left[-\dfrac{4k}{\sin \mathcal{A}_0} \cdot \dfrac{t \cdot \cos^2(\mathcal{A}_0/2) + i \cdot \sin^2(\mathcal{A}_0/2)}{t - i}, \, 0\right]} (\widetilde{c_{x,0}^{\natural}})
= T_{\mathcal{A}_0}(k, \mathcal{A}) (\widetilde{c_{x,0}^{\natural}}),
\end{align*}
where $\widetilde{c_{x,0}^{\natural}} = [x, 0]$.
The radius of the image Cygan sphere centred at $[x,0]$ is given by $\lambda \cdot r_{x,0}^{\natural} = \sqrt{1+x^2}$, as desired.
For $\mathcal{A} = \pi$ one takes the limit.
\end{proof}

%% file: text/triangle/type_change.tex
\subsection{Type change for isometries}
\label{subsection::type_change}

Set \(W_A = I_1 I_3 I_2 I_3\) and \(W_B = I_1 I_2 I_3\). Their traces, as functions of \(\mathcal{A}_0 = \pi/n\) and \(\mathcal{A}\), are given by
\[
\trace (W_A) = 3 + 16 \cos \mathcal{A}_0 \left( \cos \mathcal{A}_0 - \cos \mathcal{A} \right),
\quad
\trace (W_B) =
8 \cos \mathcal{A}_0 e^{i \mathcal{A}} - 4 \cos^2 \mathcal{A}_0 - 5.
\]
By the trace formula (cf. \cite[Theorem 6.2.4]{Goldman1999}), \(W_A\) is loxodromic if and only if \(\mathcal{A} \in (\mathcal{A}_0, \pi]\)
and it is parabolic only when \(\mathcal{A} = \mathcal{A}_0\).

For the element \(W_B\), the trace formula yields a cubic polynomial in \(\cos \mathcal{A}\).
When \(n \in \{3, \ldots, 7\}\), this cubic polynomial has only one real root, which is larger than \(1\). Hence \(W_B\) is always loxodromic.
When \(n \ge 8\), there exist three real roots \(0 < \lambda_1 < \lambda_2 < 1 < \lambda_3\).
Therefore, if \(\mathcal{A} > \arccos(\lambda_1)\), then \(W_B\) is loxodromic.

Recall that \(\mathcal{A}^{\pm 1}\) denotes the angle at which \(I(W_B)\) and \(I(W_B^{-1})\) become tangent.
Using Proposition \ref{proposition::express_Asigma}, we compute \(\mathcal{A}^{\pm 1}\) numerically for $n \le 15$.
The values, together with \(\mathcal{A}_0\) and \(\arccos(\lambda_1)\), are shown in Table \ref{table::benchmarks_for_triangle_group}.
Corollary \ref{colx::triangle_groups_(8,inf,inf)} then follows from Theorem \ref{thmx::triangle} and Table \ref{table::benchmarks_for_triangle_group}.
This constitutes a rigorous numerical argument, since there is a clear margin between the numerically evaluated value of \(\mathcal{A}^{\pm}\) and the other two values, \(\mathcal{A}_0\) and \(\arccos(\lambda_1)\), obtained from analytic computations.

\begin{table}[htbp]
\centering
\begin{tabular}{@{\hspace{10pt}}c c c c@{\hspace{10pt}}}
$n$ & $\mathcal{A}_0 = \pi / n$ & $\arccos(\lambda_1)$ & $\mathcal{A}^{\pm 1}$ \\
\hline
 3 & $\bf{1.047197551197}$ & / & $0.750514423173$ \\
 4 & $\bf{0.785398163397}$ & / & $0.518242126592$ \\
 5 & $\bf{0.628318530718}$ & / & $0.432244470292$ \\
 6 & $\bf{0.523598775598}$ & / & $0.392558092725$ \\
 7 & $\bf{0.448798950513}$ & / & $0.371298040301$ \\
 8 & $\bf{0.392699081699}$ & $0.356158368427$ & $0.358639988696$ \\
 9 & $0.349065850399$ & $0.342220072318$ & $\bf{0.350496736280}$ \\
10 & $0.314159265359$ & $0.333940483622$ & $\bf{0.344943169668}$ \\
11 & $0.285599332145$ & $0.328434335921$ & $\bf{0.340980907479}$ \\
12 & $0.261799387799$ & $0.324541202952$ & $\bf{0.338051145143}$ \\
13 & $0.241660973353$ & $0.321669281679$ & $\bf{0.335821306451}$ \\
14 & $0.224399475256$ & $0.319481754856$ & $\bf{0.334083271480}$ \\
15 & $0.209439510239$ & $0.317772748336$ & $\bf{0.332701272912}$ \\
\hline
\end{tabular}
\caption{For \(3 \le n \le 15\), the approximate values of \(\mathcal{A}_0\), \(\arccos(\lambda_1)\), and \(\mathcal{A}^{\pm 1}\) are shown. The largest value in each row is shown in bold.}
\label{table::benchmarks_for_triangle_group}
\end{table}